\documentclass{amsart}
\usepackage{amssymb,mathrsfs,enumitem}
\usepackage{hyperref}
\numberwithin{equation}{section}
\newtheorem{maintheorem}{Theorem}

\newtheorem{classificationclaim}{Claim}

\newtheorem{mainclaim}{Claim}

\theoremstyle{plain}

\newtheorem{lemma}{Lemma}[section]
\newtheorem{proposition}{Proposition}[section]

\theoremstyle{definition}

\newtheorem{problem}{Problem}
\newtheorem{example}{Example}[section]
\theoremstyle{remark}

\title[Regulating periods and Hausdorff measure]
{Regulating periods and Hausdorff measure
of Weierstrass-type functions}
\author[X. Wu]{Xinxing Wu}
\address{School of Mathematics and Statistics, Guizhou University of Finance and
Economics, Guiyang, Guizhou 550025, China}
\email{wuxinxing5201314@163.com}
\author[X. Zhang]{Xu Zhang}
\address{Department of Mathematics,
Shandong University, Weihai, Shandong, 264209, China}
\email{xu\_zhang\_sdu@mail.sdu.edu.cn}
\makeatletter
\@ifundefined{subjclassname@2020}{%
  \@namedef{subjclassname@2020}{\textup{2020} Mathematics Subject Classification}%
}{}
\makeatother
\hypersetup{pdfauthor={Xinxing Wu and Xu Zhang}}
\date{}
\begin{document}
\begin{abstract}
We study regulating periods and Hausdorff measure for
Weierstrass-type functions of the form
\[
 W^{\phi}_{\lambda,b}(x)=\sum_{n=0}^{\infty}\lambda^{n}\phi(b^{n}x),
 \quad x\in\mathbb{R},
\]
where $b\in(1,\infty)$, $\lambda\in(b^{-1},1)$, and
$\phi:\mathbb{R}\rightarrow\mathbb{R}$ is a $\mathbb{Z}$-periodic
Lipschitz function. We prove the following results:
\begin{enumerate}[label=\textup{(\arabic*)},leftmargin=*,itemsep=3pt,topsep=3pt]
\item For $\phi(x)=\cos(2\pi x)$ and
$b\in(1,\infty)\setminus\mathbb{Z}$, the function
$W^{\phi}_{\lambda,b}$ has a nonzero $\mathscr{C}^{1}$-regulating period
if and only if $b$ is a Pisot number and $\lambda b\rho(b)<1$,
where $\rho(b)$ is the largest modulus of its other algebraic conjugates.
Moreover, for any $k\in\{2,3,\ldots\}\cup\{\infty\}$, the only
$\mathscr{C}^{k}$-regulating period of $W^{\phi}_{\lambda,b}$ is $0$.
\item For any integer $b\geq2$ and $\lambda\in(b^{-1/4},1)$,
there exist $\mathbb{Z}$-periodic real-valued trigonometric polynomials
$p_{1},\ldots,p_{d}$ such that, for Lebesgue-a.e. $\mathbf{t}=(t_{1},\ldots,t_{d})
\in\mathbb{R}^{d}$, the graph of the restriction
of $W^{\phi_{\mathbf{t}}}_{\lambda,b}$ to any nondegenerate bounded interval has
positive and finite $(2+\log_{b}\lambda)$-dimensional Hausdorff measure,
where $\phi_{\mathbf{t}}=\sum_{j=1}^{d}t_{j}p_{j}$.
\end{enumerate}
These results answer Problems~(1) and~(2) posed by Ren and Shen
\cite{RS21}.
\end{abstract}
\maketitle

\section{Introduction}\label{sec:introduction}

Consider the Weierstrass-type function
\begin{equation}\label{eq:general-series}
 W^{\phi}_{\lambda,b}(x)=\sum_{n=0}^{\infty}\lambda^{n}\phi(b^{n}x),
 \quad x\in\mathbb{R},
\end{equation}
where $b\in(1,\infty)$, $\lambda\in(b^{-1},1)$, and
$\phi:\mathbb{R}\rightarrow\mathbb{R}$ is a $\mathbb{Z}$-periodic
Lipschitz function.
Weierstrass \cite{Weierstrass1886} proved that, for
$\phi(x)=\cos(2\pi x)$, the function $W^{\phi}_{\lambda,b}$ is continuous
and nowhere differentiable when $b$ is an odd integer and
$\lambda b>1+\frac{3\pi}{2}$.
Hardy \cite{Hardy16} proved that this function
is nowhere differentiable for any real $b\in(1,\infty)$ and
$\lambda\in [b^{-1}, 1)$.
In this paper, we answer two questions of Ren and Shen \cite{RS21}
concerning regulating periods of the classical Weierstrass function
and the Hausdorff measure of graphs of Weierstrass-type functions.

For dimension, the H\"{o}lder continuity of $W^{\phi}_{\lambda,b}$ with exponent $-\log_{b}\lambda$ implies that its graph over any nondegenerate bounded interval has Hausdorff dimension at most $2+\log_{b}\lambda$ (\cite{BU37}).
Besicovitch and Ursell \cite{BU37} constructed modified Weierstrass series with rapidly growing frequencies whose graphs attain the corresponding upper bound.
Mauldin and Williams
\cite{MW86}
proved that, for $\phi(x)=\cos(2\pi x)$ and
$\lambda=b^{-\alpha}$ with fixed
$\alpha\in(0,1)$, the Hausdorff dimension is at least
$2-\alpha-\frac{C}{\log b}$ for all sufficiently large real
$b$, where $C>0$ may depend on
$\alpha$ but is independent of $b$.
Przytycki and Urba\'nski \cite{PU89} showed that, for $\phi(x)=\cos(2\pi x)$, the graph has Hausdorff dimension strictly greater than $1$ for any real $b>1$ and any $\lambda\in(b^{-1},1)$.
Hunt \cite{Hunt98} proved that, for any real $b>1$ and any $\lambda\in(b^{-1},1)$, the graph of $\sum_{n=0}^{\infty}\lambda^{n}\cos(2\pi(b^{n}x+\theta_{n}))$ has Hausdorff dimension $2+\log_{b}\lambda$ almost surely when the $\theta_{n}$ are independent and uniformly distributed on $[0,1]$.
For integer $b\geq2$ and
$\phi(x)=\cos(2\pi x)$,
Bara\'nski, B\'ar\'any, and Romanowska
\cite[Theorem~B]{BBR14}
showed that the graph has Hausdorff dimension
$2+\log_{b}\lambda$ for any $\lambda\in(\lambda_{b},1)$,
where $\lambda_{b}\in(b^{-1},1)$ is explicitly determined.
Shen \cite{Shen18}
established this formula for any integer $b\geq2$
and any $\lambda\in(b^{-1},1)$.
For $\phi(x)=\operatorname{dist}(x,\mathbb{Z})$
and $b=2$, B\'ar\'any, Hochman, and Rapaport
\cite{BHR19}
obtained the same dimension formula for any
$\lambda\in(\frac{1}{2},1)$.
Falconer \cite[Section~8.2]{Falconer85} and Bishop and Peres
\cite[Chapter~5]{BP17} give accounts of the regularity and dimension
problems for these functions and related trigonometric series.
\par

Kaplan, Mallet-Paret, and Yorke \cite{KMPY84} proved that,
for real $b>1$,
$\lambda\in(b^{-1},1)$, and
a nonconstant real-valued $\mathbb{Z}$-periodic
trigonometric polynomial $\phi$, either
$W^{\phi}_{\lambda,b}$ belongs to $\mathscr{C}^{1}(\mathbb{R})$ or its
graph over $[0,1]$ has box dimension $2+\log_{b}\lambda$.
Ren and Shen \cite{RS21}
subsequently showed that, for integer $b\geq2$,
$\lambda\in(b^{-1},1)$, and a real-valued
$\mathbb{Z}$-periodic real analytic function
$\phi$, either
$W^{\phi}_{\lambda,b}$ is real analytic or its graph has Hausdorff dimension
$2+\log_{b}\lambda$.
Their proof uses entropy growth under convolution, following
Hochman \cite{Hochman14}; see \cite[Section~7.4]{RS21}.
Recently, Li, Pan, Tong, and Xu \cite[Theorem~F]{LPTX26}
established that, for integer $b\geq2$,
$\lambda\in(b^{-1},1)$, and
$\mathbb{Z}$-periodic
$\mathscr{C}^{r}$ functions $\phi$
with $r>1$, either
$W^{\phi}_{\lambda,b}\in\mathscr{C}^{r}(\mathbb{R})$
or its graph has Hausdorff dimension
$2+\log_{b}\lambda$.
For integer $b\geq2$ and $\lambda\in(b^{-1},1)$,
Bara\'nski, B\'ar\'any, and Romanowska
\cite[Theorem~A]{BBR14} constructed finite families of smooth periodic
perturbations giving graph dimension $2+\log_{b}\lambda$ for
Lebesgue-a.e. coefficient vector, for any fixed
$\mathbb{Z}$-periodic $\mathscr{C}^{3}$ function $\phi$.
\par

For Hausdorff measure, the H\"{o}lder continuity
of $W^{\phi}_{\lambda,b}$ with exponent $-\log_{b}\lambda$
implies that its graph over any bounded interval has finite
$(2+\log_{b}\lambda)$-dimensional Hausdorff measure
(\cite[Proposition~1]{PU89}).
In a related setting, Kempton \cite{Kempton16}
considered self-similar sets of Hausdorff dimension $s>1$, generated by
similarities without rotations and satisfying the open set and slice coding
conditions. He showed that if the orthogonal projection of the
$s$-dimensional Hausdorff measure restricted to such a set onto a line is
absolutely continuous with bounded density, then the perpendicular slices
have positive $(s-1)$-dimensional Hausdorff measure for Lebesgue-a.e.
parameter in the projected set.
B\'ar\'any, Simon, Solomyak, and \'{S}piewak
\cite{BSSS22} obtained criteria for
absolute continuity and $L^{2}$ densities of the images of symbolic
measures under coding maps for Lebesgue-a.e. parameter, under their
smoothness, transversality, parameter-dependence, and dimension hypotheses
for one-parameter families of uniformly contractive iterated function systems on a compact interval.
\par

For any fixed $\alpha$-H\"{o}lder function on $[0,1]$, with
$0<\alpha<\frac{1}{2}$, Anttila, B\'ar\'any, and K\"{a}enm\"{a}ki
\cite{ABK25} obtained
absolutely continuous occupation measures with bounded continuous densities
by adding linear combinations of the coordinate functions of a fixed
$\alpha$-bi-H\"{o}lder map from $[0,1]$ into a finite-dimensional Euclidean
space, for Lebesgue-a.e. choice of the coefficients.
For integer $b\geq2$ and
$\lambda\in(b^{-1},1)$, Buczolich, K\"{a}enm\"{a}ki, and Maga
\cite{BKM26} constructed
$\mathbb{Z}$-periodic Lipschitz functions
$\phi_{1},\ldots,\phi_{d}$ such that, for any fixed
$\mathbb{Z}$-periodic Lipschitz function $\phi$,
the occupation measure of
$W^{\phi}_{\lambda,b}+\sum_{j=1}^{d}t_{j}W^{\phi_{j}}_{\lambda,b}$
on $[0,1]$ is absolutely continuous with an $L^{2}$ density for Lebesgue-a.e.
$\mathbf{t}=(t_{1},\ldots,t_{d})\in\mathbb{R}^{d}$.
When $\lambda\in(b^{-1/2},1)$, the density is bounded and continuous.
For any $\lambda\in(b^{-1},1)$ and any fixed $\phi$ as above,
they also proved that, for Lebesgue-a.e. $\mathbf{t}\in\mathbb{R}^{d}$,
the level sets of
$W^{\phi}_{\lambda,b}+\sum_{j=1}^{d}t_{j}W^{\phi_{j}}_{\lambda,b}$
have Hausdorff dimension $1+\log_{b}\lambda$ for a set of levels of
positive Lebesgue measure.
\par

\subsection{Regulating periods}
Our first result concerns the classical Weierstrass function. Assume
\begin{equation}\label{eq:parameters}
 b\in(1,\infty)\setminus\mathbb{Z},\quad \lambda\in(b^{-1},1),\quad
 \text{and}\quad W(x)=\sum_{n=0}^{\infty}\lambda^{n}\cos(2\pi b^{n}x).
\end{equation}

Ren and Shen \cite{RS21} introduced regulating
periods to study the relation between regularity and the separation
condition in their dimension theorem for integer $b$.
Following Ren and Shen ~\cite[Definition~2.1]{RS21}, a real number $T$ is a
\emph{$\mathscr{C}^{k}$-regulating period} of $W$ if the function
$x\mapsto W(x+T)-W(x)$ belongs to $\mathscr{C}^{k}(\mathbb{R})$.
Here $k\in\mathbb{Z}_{+}\cup\{\infty\}$.
Clearly, \(W(x+0)-W(x)=0\) for all \(x\in\mathbb{R}\), so
\(0\) is a \(\mathscr{C}^{k}\)-regulating period of \(W\) for any
\(k\in\mathbb{Z}_{+}\cup\{\infty\}\).

For any integer $b\geq2$ and any $\mathbb{Z}$-periodic
$\mathscr{C}^{k}$ function $\phi$, $mb^{-n}$ is a
$\mathscr{C}^{k}$-regulating period of $W^{\phi}_{\lambda,b}$
for any $m\in\mathbb{Z}$ and any $n\in\mathbb{Z}_{+}$
(\cite[Section~2]{RS21}). Moreover, if $\phi$ is Lipschitz and
$W^{\phi}_{\lambda,b}$ is not Lipschitz, every
$\mathscr{C}^{2}$-regulating period is rational
(\cite[Corollary~2.1]{RS21}).
For nonintegral $b$, Ren and Shen posed the following question for
the classical Weierstrass function.
\par
\begin{problem}[{\cite[Problem~(1)]{RS21}}]\label{prob:regulating-periods}
Under \eqref{eq:parameters}, does \(W\) have a nonzero
\(\mathscr{C}^{k}\)-regulating period for
\(k\in\mathbb{Z}_{+}\cup\{\infty\}\)?
\end{problem}

To state our answer to Problem~\ref{prob:regulating-periods},
we first recall the definition of a Pisot number and fix the relevant notation.
A \emph{Pisot number} is a real algebraic integer greater than $1$
whose other algebraic conjugates have modulus less than $1$
(\cite[Chapter~I, \S2]{Salem63}).
For a nonintegral Pisot number $b$, let
$b_{1},b_{2},\ldots,b_{d}$ be the distinct roots of its minimal
polynomial over $\mathbb{Q}$, numbered so that $b_{1}=b$, and put
\begin{equation}\label{eq:rho}
 \rho(b)=\max_{2\leq j\leq d}|b_{j}|.
\end{equation}
Then $d\geq 2$ and $0<\rho(b)<1$.
We denote by $\mathbb{Q}[b]$ the field generated by $b$ over
$\mathbb{Q}$ and by $\mathbb{Z}[b]$ the ring of values at $b$ of polynomials
with integer coefficients.
For $1\leq j\leq d$, let
$\sigma_{j}:\mathbb{Q}[b]\rightarrow\mathbb{C}$ be the unique field embedding
fixing $\mathbb{Q}$ and satisfying $\sigma_{j}(b)=b_{j}$.
The field trace from $\mathbb{Q}[b]$ to $\mathbb{Q}$ is
\[
 \operatorname{Tr}_{\mathbb{Q}[b]/\mathbb{Q}}(u)
 =\sum_{j=1}^{d}\sigma_{j}(u),\quad u\in\mathbb{Q}[b].
\]

The following theorem classifies the $\mathscr{C}^{k}$-regulating
periods of $W$ and answers Problem~\ref{prob:regulating-periods}.
\par
\begin{maintheorem}\label{thm:classification}
Let \(b\in(1,\infty)\setminus\mathbb{Z}\) and
\(\lambda\in(b^{-1},1)\), and define
\(W(x)=\sum_{n=0}^{\infty}\lambda^{n}\cos(2\pi b^{n}x)\)
\((x\in\mathbb{R})\).
Then:
\begin{enumerate}[label=\textup{(\roman*)}]
\item If $b$ is not a Pisot number, the only
$\mathscr{C}^{1}$-regulating period of \(W\) is $0$.
\item If $b$ is a Pisot number, then
\begin{enumerate}[label={\normalfont(\alph*)}]
\item for $\lambda b\rho(b)\geq 1$, the only
$\mathscr{C}^{1}$-regulating period of \(W\) is $0$.
\item for $\lambda b\rho(b)<1$, $1$ is a
$\mathscr{C}^{1}$-regulating period of \(W\).
Moreover, a real number $T$ is a
$\mathscr{C}^{1}$-regulating period of \(W\) if and only if
$T\in\mathbb{Q}[b]$ and there exists $N\in\mathbb{N}$
such that $\operatorname{Tr}_{\mathbb{Q}[b]/\mathbb{Q}}(Tb^{n})\in\mathbb{Z}$
for all $n\geq N$.
\end{enumerate}
\item For any \(T\in\mathbb{R}\setminus\{0\}\) and any nonempty
open interval \(I\subseteq\mathbb{R}\), the restriction of the function
\(x\mapsto W(x+T)-W(x)\) to \(I\) does not belong to
\(\mathscr{C}^{2}(I)\).
In particular, for any \(k\in\{2,3,\ldots\}\cup\{\infty\}\),
the only \(\mathscr{C}^{k}\)-regulating period of \(W\) is \(0\).
\end{enumerate}
\end{maintheorem}

The proof begins with the local Fourier estimate in
Lemma~\ref{lem:coefficient}: $\mathscr{C}^{k}$ regularity of
$W(x+T)-W(x)$ on a nonempty open interval implies
\[
 \lim_{n\rightarrow\infty}(\lambda b^{k})^{n}
 \operatorname{dist}(Tb^{n},\mathbb{Z})=0.
\]
For $k=1$ and $T\neq0$, Pisot's theorem (Lemma~\ref{lem:pisot}) then yields that $b$ is a
Pisot number and $T\in\mathbb{Q}[b]$. Lemma~\ref{lem:trace}
gives the trace characterization and expresses the approximation error
in terms of the other conjugates of $b$.
Estimates for these terms, together with Lemma~\ref{lem:osc}
to exclude cancellation among those of largest modulus, yield the
sharp threshold $\lambda b\rho(b)<1$.
For $k=2$ and $T\neq0$, the approximation estimate forces $b$ to be an
integer, contradicting our assumption and proving part~\textup{(iii)}.
\par

\subsection{Hausdorff measure}
For the functions in \eqref{eq:general-series}, Ren and Shen
\cite[p.~1062]{RS21} posed the following problem and suggested
studying the joint essential boundedness of a family of occupation densities.
\par

\begin{problem}[{\cite[Problem~(2)]{RS21}}]\label{prob:critical-measure}
Let \(b\in(1,\infty)\) and \(\lambda\in(b^{-1},1)\), and let
\(\phi:\mathbb{R}\rightarrow\mathbb{R}\) be a nonconstant
\(\mathbb{Z}\)-periodic Lipschitz function. Must
\[
 \mathcal{H}^{2+\log_{b}\lambda}
 (\operatorname{graph}(W^{\phi}_{\lambda,b}))=0
\]
hold, even when \(b\in\{2,3,\ldots\}\)?
\end{problem}

The following theorem gives a negative answer to
Problem~\ref{prob:critical-measure}.

\begin{maintheorem}\label{thm:main}
Let $b\geq2$ be an integer and $\lambda\in(b^{-1/4},1)$.
Then there exist $d\in\mathbb{Z}_{+}$ and $\mathbb{Z}$-periodic real-valued trigonometric polynomials
$p_{1},\ldots,p_{d}$ such that,
for Lebesgue-a.e. $\mathbf{t}=(t_{1},\ldots,t_{d})\in\mathbb{R}^{d}$,
the function \(W^{\phi_{\mathbf{t}}}_{\lambda,b}\), where
\(\phi_{\mathbf{t}}=\sum_{j=1}^{d}t_{j}p_{j}\), satisfies
\begin{equation}\label{eq:main}
 0<\mathcal{H}^{2+\log_{b}\lambda}(\operatorname{graph}
 (W^{\phi_{\mathbf{t}}}_{\lambda,b}|_{J}))<\infty
\end{equation}
for any nondegenerate bounded interval $J\subseteq\mathbb{R}$.
\end{maintheorem}

The proof of Theorem~\ref{thm:main} starts with Lemma~\ref{lem:embedding},
where $\mathscr{C}^{1}$ approximation of smooth periodic functions yields
$\mathbb{Z}$-periodic trigonometric polynomials $p_{1},\ldots,p_{d}$
such that the map
\[
 \boldsymbol{\Phi}(x)=(W^{p_{1}}_{\lambda,b}(x),\ldots,W^{p_{d}}_{\lambda,b}(x))
\]
satisfies two-sided H\"{o}lder estimates for $|x-y|\leq\tfrac{1}{2}$.
For $\mathbf{t}\in\mathbb{R}^{d}$, consider the occupation measures
\[
 \nu_{\phi_{\mathbf{t}},\mathbf{a}}
 =(W^{\phi_{\mathbf{t}}}_{\lambda,b}+R_{\phi_{\mathbf{t}},\mathbf{a}})_{*}
 (\mathcal{L}^{1}|_{[0,1]}),
\]
where $\mathbf{a}\in\Sigma(b)=\{0,1,\ldots,b-1\}^{\mathbb{Z}_{+}}$
and $R_{\phi_{\mathbf{t}},\mathbf{a}}$ is defined in \eqref{eq:Rdef}.
\par

The averaged Fourier estimates in Claim~\ref{claim:parameter-averages}
use the restriction $\lambda>b^{-1/4}$ to ensure integrability in
the estimate for differences of Fourier transforms. These estimates,
together with the decay of differences between corrections for sequences
with a long common prefix, yield the uniform Fourier bound in
Claim~\ref{claim:uniform-fourier}. Fourier inversion then shows that, for Lebesgue-a.e.
$\mathbf{t}\in\mathbb{R}^{d}$, the measures $\nu_{\phi_{\mathbf{t}},\mathbf{a}}$ are
absolutely continuous with respect to $\mathcal{L}^{1}$, with densities
essentially bounded uniformly over $\mathbf{a}\in\Sigma(b)$. Finally, Proposition~\ref{prop:criterion}
converts this bound into a ball estimate with exponent $2+\log_{b}\lambda$
for the measure carried by the graph, which yields positive Hausdorff
measure at that exponent.
\par

Section~\ref{sec:preliminaries} collects the notation and preliminary facts used below.
Section~\ref{sec:periods} proves Theorem~\ref{thm:classification} and
gives three examples. Section~\ref{sec:criterion} establishes a
sufficient condition for positive Hausdorff measure.
Section~\ref{sec:densities} constructs the trigonometric polynomials and proves
Theorem~\ref{thm:main}.

\section{Preliminaries}\label{sec:preliminaries}
This section recalls the notation and basic definitions used below.
For background on Hausdorff measure and dimension, see \cite{Falconer85};
for function spaces and measure theory, see \cite{Folland99}.

Let $\mathbb{N}=\{0,1,2,\ldots\}$, $\mathbb{Z}_{+}=\{1,2,\ldots\}$,
and $\mathbb{Z}=\{\ldots,-1,0,1,\ldots\}$.
The length of an interval $I\subseteq \mathbb{R}$ is denoted by $|I|$.
For $x\in\mathbb{R}$, the distance to the nearest integer is
\[
 \operatorname{dist}(x,\mathbb{Z})=\min_{n\in\mathbb{Z}}|x-n|.
\]

\subsection{Hausdorff measure and dimension}\label{subsec:hausdorff-preliminaries}
For \(m\in\mathbb{Z}_{+}\), let $\mathbb{R}^{m}$ denote $m$-dimensional Euclidean space
and $\mathcal{L}^{m}$ denote Lebesgue measure on $\mathbb{R}^{m}$. For
\(\mathbf{x}=(x_{1},\ldots,x_{m})\in\mathbb{R}^{m}\),
we denote the \emph{Euclidean norm} of \(\mathbf{x}\) by
\[
 \lVert \mathbf{x}\rVert_{2}=
 \sqrt{x_{1}^{2}+\cdots +x_{m}^{2}}.
\]

The \emph{open ball} with center $\mathbf{x}\in\mathbb{R}^{m}$
and radius $r>0$ is
\[
 B(\mathbf{x},r)
 =\{\mathbf{y}\in\mathbb{R}^{m}:
 \lVert\mathbf{x}-\mathbf{y}\rVert_{2}<r\}.
\]

For a nonempty set $U\subseteq\mathbb{R}^{m}$, its \emph{diameter} is
\[
 \operatorname{diam}U
 =\sup\{\lVert\mathbf{x}-\mathbf{y}\rVert_{2}:
 \mathbf{x},\mathbf{y}\in U\}.
\]

For $\delta>0$, a family $\{U_i\}$ of subsets of
$\mathbb{R}^{m}$ is called a \emph{$\delta$-cover} of
$E\subseteq\mathbb{R}^{m}$ if $E\subseteq\bigcup_i U_i$ and
$0<\operatorname{diam}U_i\leq\delta$ for all $i$.
Let $E\subseteq \mathbb{R}^{m}$ be a Borel set and $s\geq 0$.
For $\delta>0$, define
\[
 \mathcal{H}^{s}_{\delta}(E)
 =\inf\sum_{i}(\operatorname{diam}U_{i})^{s},
\]
where the infimum runs over all countable $\delta$-covers \(\{U_{i}\}\) of \(E\).
The \emph{$s$-dimensional Hausdorff measure} of $E$ is defined by
\[
 \mathcal{H}^{s}(E)
 =\lim_{\delta\rightarrow0^{+}}\mathcal{H}^{s}_{\delta}(E).
\]
The \emph{Hausdorff dimension} \(\dim_{\mathrm{H}}E\) is defined by
\[
 \dim_{\mathrm{H}}E
 =\inf\{s\geq0:\mathcal{H}^{s}(E)=0\}
 =\sup\{s\geq0:\mathcal{H}^{s}(E)=\infty\},
\]
where $\sup\varnothing=0$.

\subsection{Function spaces}\label{subsec:function-spaces}
Let $m,q\in\mathbb{Z}_{+}$ and let $E\subseteq\mathbb{R}^{m}$ be nonempty.
The \emph{uniform norm} of a bounded function $f:E\rightarrow\mathbb{R}^{q}$ is defined by
\[
 \lVert f\rVert_{u}
 =\sup_{\mathbf{x}\in E}
 \lVert f(\mathbf{x})\rVert_{2}.
\]
The \emph{Lipschitz constant} of $f$ is defined by
\[
 \operatorname{Lip}(f)
 =\sup_{\mathbf{x},\mathbf{y}\in E,
 \mathbf{x}\neq\mathbf{y}}
 \frac{\lVert f(\mathbf{x})
 -f(\mathbf{y})\rVert_{2}}
 {\lVert\mathbf{x}-\mathbf{y}\rVert_{2}},
\]
with the convention that the supremum is $0$ if $E$ is a singleton.
The function $f$ is \emph{Lipschitz} if
$\operatorname{Lip}(f)<\infty$.

Let $U\subseteq\mathbb{R}^{m}$ be open. For $k\in\mathbb{Z}_{+}$, $\mathscr{C}^{k}(U)$ denotes the space of all functions $f:U\rightarrow\mathbb{R}$ whose partial derivatives of order $\leq k$ all exist and are continuous. The space $\mathscr{C}^{\infty}(U)$ is defined by
\[
 \mathscr{C}^{\infty}(U)=\bigcap_{k=1}^{\infty}\mathscr{C}^{k}(U).
\]
$\mathscr{C}^{0}(U)$ denotes the space of all continuous functions $f:U\rightarrow\mathbb{R}$.
For $k\in\mathbb{N}\cup\{\infty\}$, the subspace $\mathscr{C}_{c}^{k}(U)$ consists
of the functions in $\mathscr{C}^{k}(U)$ whose support is compact and contained in $U$.

For a Lebesgue measurable function $f:\mathbb{R}\rightarrow\mathbb{C}$,
the \emph{essential supremum} of $|f|$ with respect to Lebesgue measure is defined by
\[
 \operatorname*{ess\,sup}_{x\in\mathbb{R}}|f(x)|
 =\inf\{a\geq0:\mathcal{L}^{1}(\{x\in\mathbb{R}:|f(x)|>a\})=0\},
\]
where $\inf\varnothing=\infty$.

\subsection{Measures}\label{subsec:measures}
All measures in this paper are nonnegative.
Let $X$ and $Y$ be metric spaces and let $\nu$ be a Borel measure on $X$.

For a Borel measurable map $f:X\rightarrow Y$, the \emph{image measure}
(or \emph{pushforward measure}) $f_{*}(\nu)$ on $Y$ is defined by
\[
 (f_{*}(\nu))(A)=\nu(f^{-1}(A))
 \quad\text{for any Borel set }A\subseteq Y.
\]
For a Borel set $E\subseteq X$, the \emph{restriction} $\nu|_{E}$ is given by
\[
 (\nu|_{E})(A)=\nu(A\cap E)
 \quad\text{for  any Borel set }A\subseteq X.
\]
For a Borel measurable map $f:E\rightarrow Y$, the definitions give
\[
(f_{*}(\nu|_{E}))(A)
 =(\nu|_{E})(f^{-1}(A))
 =\nu(\{x\in E:f(x)\in A\})
 \quad\text{for any Borel set }A\subseteq Y.
\]
In particular, for a Borel measurable function $f:I\rightarrow\mathbb{R}$
on an interval $I\subseteq\mathbb{R}$, its \emph{occupation measure} on
$I$ is $f_{*}(\mathcal{L}^{1}|_{I})$.

Let $\mu$ and $\nu$ be Borel measures on $X$.
The measure $\nu$ is \emph{absolutely continuous} with respect to $\mu$,
written $\nu\ll\mu$, if
\[
 \mu(A)=0\ \Longrightarrow\ \nu(A)=0
 \quad\text{for any Borel set }A\subseteq X.
\]
If both measures are $\sigma$-finite and $\nu\ll\mu$,
the Lebesgue--Radon--Nikodym Theorem
(\cite[Theorem~3.8]{Folland99}) gives a nonnegative measurable
$h:X\rightarrow[0,\infty)$ satisfying
\[
 \nu(A)=\int_{A}h\,\mathrm{d}\mu
 \quad\text{for any Borel set }A\subseteq X.
\]
Any two such functions are equal $\mu$-a.e.;
$h$ is called the \emph{Radon--Nikodym derivative} of $\nu$ with respect to
$\mu$, which we denote by $\frac{\mathrm{d}\nu}{\mathrm{d}\mu}$.

We recall the following Fourier inversion result for finite measures
(\cite[Theorem~7.15]{Lalley16}), stated with the Fourier transform convention
used below.

\begin{lemma}[{\cite[Theorem~7.15]{Lalley16}}]\label{lem:measure-fourier-inversion}
Let \(\mu\) be a finite nonnegative Borel measure on \(\mathbb{R}\), and let
\(\widehat{\mu}\) denote its Fourier transform, defined by
\[
 \widehat{\mu}(\xi)=\int_{\mathbb{R}}e^{-2\pi i\xi y}\,\mathrm{d}\mu(y)
 \quad(\xi\in\mathbb{R}).
\]
If \(\widehat{\mu}\in L^{1}(\mathbb{R})\), then
\(\mu\ll\mathcal{L}^{1}\) and \(\mu\) has a bounded uniformly continuous nonnegative
density \(h\) given by
\[
 h(y)=\int_{\mathbb{R}}e^{2\pi i\xi y}\widehat{\mu}(\xi)\,\mathrm{d}\xi
 \quad(y\in\mathbb{R}).
\]
\end{lemma}

\section{Classification of \texorpdfstring{$\mathscr{C}^{k}$}{Ck}-regulating periods for nonintegral \texorpdfstring{$b$}{b}}\label{sec:periods}
This section proves Theorem~\ref{thm:classification} and gives examples illustrating the classification.

\subsection{A localized Fourier estimate}
We first derive a decay estimate for $\operatorname{dist}(Tb^{n},\mathbb{Z})$ from local $\mathscr{C}^{k}$ regularity of $x\mapsto W(x+T)-W(x)$.

\begin{lemma}\label{lem:coefficient}
Let \(b\in(1,\infty)\setminus\mathbb{Z}\),
\(\lambda\in(b^{-1},1)\),
\(k\in\mathbb{Z}_{+}\), and \(T\in\mathbb{R}\).
Define
\(W(x)=\sum_{n=0}^{\infty}\lambda^{n}\cos(2\pi b^{n}x)\)
\((x\in\mathbb{R})\).
If there exists a nonempty open interval \(I\subseteq\mathbb{R}\)
such that the restriction of the function \(x\mapsto W(x+T)-W(x)\)
to \(I\) belongs to \(\mathscr{C}^{k}(I)\), then
\begin{equation}\label{eq:approx}
 \lim_{n\rightarrow\infty}(\lambda b^{k})^{n}
 \operatorname{dist}(Tb^{n},\mathbb{Z})=0.
\end{equation}
\end{lemma}

\begin{proof}
Let
\(c_{m}=\frac{\lambda^{m}}{2}(e^{2\pi iTb^{m}}-1)\) (\(m\in\mathbb{N}\)).
Clearly, $|c_{m}|\leq\lambda^{m}$.
For any $x\in\mathbb{R}$, Euler's formula gives
\[
 \begin{aligned}
 &\lambda^{m}
       (\cos(2\pi b^{m}(x+T))-\cos(2\pi b^{m}x))\\
 &\quad=\frac{\lambda^{m}}{2}
       (e^{2\pi ib^{m}(x+T)}+e^{-2\pi ib^{m}(x+T)})
       -\frac{\lambda^{m}}{2}
       (e^{2\pi ib^{m}x}+e^{-2\pi ib^{m}x})\\
 &\quad=c_{m}e^{2\pi ib^{m}x}+\overline{c_{m}}e^{-2\pi ib^{m}x},
 \end{aligned}
\]
implying that
\begin{equation}\label{eq:series}
 W(x+T)-W(x)
 =\sum_{m=0}^{\infty}
   \left(c_{m}e^{2\pi i b^{m}x}
       +\overline{c_{m}}e^{-2\pi i b^{m}x}\right).
\end{equation}
The series in~\eqref{eq:series} converges absolutely and
uniformly on $\mathbb{R}$, since
\[
 \begin{aligned}
 \sum_{m=0}^{\infty}\sup_{x\in\mathbb{R}}
   \left|c_{m}e^{2\pi i b^{m}x}
       +\overline{c_{m}}e^{-2\pi i b^{m}x}\right|
 \leq 2\sum_{m=0}^{\infty}|c_{m}|
 \leq 2\sum_{m=0}^{\infty}\lambda^{m}
 =\frac{2}{1-\lambda}<\infty.
 \end{aligned}
\]

Since $I\subseteq \mathbb{R}$ is nonempty and open, fix $u_{0},v_{0}\in\mathbb{R}$ with
$u_{0}<v_{0}$ and $[u_{0},v_{0}]\subseteq I$, and define
\(\chi: \mathbb{R}\rightarrow \mathbb{R}\) by
\[
 \chi(x)=
 \begin{cases}
 \displaystyle
 \frac{\exp\!\left(-\frac{1}{(x-u_{0})(v_{0}-x)}\right)}
      {\displaystyle\int_{u_{0}}^{v_{0}}
       \exp\!\left(-\frac{1}{(t-u_{0})(v_{0}-t)}\right)\,\mathrm{d}t},
       & x\in (u_{0},v_{0}),\\[6pt]
 0,    & x\in\mathbb{R}\setminus(u_{0},v_{0}).
 \end{cases}
\]
Clearly, $\chi\in\mathscr{C}_{c}^{\infty}(\mathbb{R})$.
Moreover, it can be verified that
\begin{enumerate}[label={\normalfont(C\arabic*)},ref=C\arabic*,leftmargin=*]
\item\label{it:cutoff-normalization}
\(\displaystyle\int_{\mathbb{R}}\chi(x)\,\mathrm{d}x=1;\)
\item\label{it:cutoff-vanishing}
\(\chi^{(j)}(x)=0\)
(\(j\in\mathbb{N}\), \(x\in\mathbb{R}\setminus(u_{0},v_{0})\));
\item\label{it:localized-regularity}
\(\chi(\cdot)(W(\cdot+T)-W(\cdot))
\in\mathscr{C}_{c}^{k}(\mathbb{R});\)
\item\label{it:localized-vanishing}
\(\displaystyle
\frac{\mathrm{d}^{j}}{\mathrm{d}x^{j}}
[\chi(x)(W(x+T)-W(x))]=0\)
(\(j\in\{0,1,\ldots,k\}\), \(x\in\mathbb{R}\setminus(u_{0},v_{0})\)).
\end{enumerate}

By \textup{(\ref{it:localized-regularity})} and
\textup{(\ref{it:localized-vanishing})}, for any $\xi\in\mathbb{R}$ and
any $j\in\{0,1,\ldots,k-1\}$, integration by parts gives
\par
\[
 \begin{aligned}
 &\int_{u_{0}}^{v_{0}}\frac{\mathrm{d}^{j+1}}{\mathrm{d}x^{j+1}}
   [\chi(x)(W(x+T)-W(x))]e^{-2\pi i\xi x}\,\mathrm{d}x\\
 &\quad=\left.
   \frac{\mathrm{d}^{j}}{\mathrm{d}x^{j}}
   [\chi(x)(W(x+T)-W(x))]e^{-2\pi i\xi x}
   \right\rvert_{x=u_{0}}^{x=v_{0}}\\
 &\qquad\quad+2\pi i\xi\int_{u_{0}}^{v_{0}}
   \frac{\mathrm{d}^{j}}{\mathrm{d}x^{j}}
   [\chi(x)(W(x+T)-W(x))]e^{-2\pi i\xi x}\,\mathrm{d}x\\
 &\quad=2\pi i\xi\int_{u_{0}}^{v_{0}}
   \frac{\mathrm{d}^{j}}{\mathrm{d}x^{j}}
   [\chi(x)(W(x+T)-W(x))]e^{-2\pi i\xi x}\,\mathrm{d}x,
 \end{aligned}
\]
implying that
\begin{equation}\label{eq:localized-ibp}
 \begin{aligned}
 &(2\pi i\xi)^{k}\int_{\mathbb{R}}
   \chi(x)(W(x+T)-W(x))e^{-2\pi i\xi x}\,\mathrm{d}x\\
 &\quad=\int_{\mathbb{R}}\frac{\mathrm{d}^{k}}{\mathrm{d}x^{k}}
   [\chi(x)(W(x+T)-W(x))]e^{-2\pi i\xi x}\,\mathrm{d}x.
 \end{aligned}
\end{equation}
By \textup{(\ref{it:localized-regularity})} and
\textup{(\ref{it:localized-vanishing})},
\[
 \begin{aligned}
 &\int_{\mathbb{R}}\left|
   \frac{\mathrm{d}^{k}}{\mathrm{d}x^{k}}
   [\chi(x)(W(x+T)-W(x))]\right|\,\mathrm{d}x\\
 &\quad=\int_{u_{0}}^{v_{0}}\left|
   \frac{\mathrm{d}^{k}}{\mathrm{d}x^{k}}
   [\chi(x)(W(x+T)-W(x))]\right|\,\mathrm{d}x<\infty.
 \end{aligned}
\]
This, together with \eqref{eq:localized-ibp} and the
Riemann--Lebesgue Lemma
(\cite[Theorem~8.22~(f)]{Folland99}), implies that
\begin{equation}\label{eq:general-frequency-decay}
 \begin{aligned}
 &\lim_{|\xi|\rightarrow\infty}|\xi|^{k}\left|\int_{\mathbb{R}}
   \chi(x)(W(x+T)-W(x))e^{-2\pi i\xi x}\,\mathrm{d}x\right|\\
 &\quad=\lim_{|\xi|\rightarrow\infty}\frac{1}{(2\pi)^{k}}\left|
   \int_{\mathbb{R}}\frac{\mathrm{d}^{k}}{\mathrm{d}x^{k}}
   [\chi(x)(W(x+T)-W(x))]e^{-2\pi i\xi x}\,\mathrm{d}x\right|\\
 &\quad=0.
 \end{aligned}
\end{equation}
Since $b^{n}\rightarrow\infty$, taking $\xi=b^{n}$
in \eqref{eq:general-frequency-decay} yields
\begin{equation}\label{eq:localdecay}
 \lim_{n\rightarrow\infty}b^{kn}\left|\int_{\mathbb{R}}
 \chi(x)(W(x+T)-W(x))e^{-2\pi i b^{n}x}\,\mathrm{d}x\right|=0.
\end{equation}
The absolute and uniform convergence of the series in
\eqref{eq:series} and $\chi\in\mathscr{C}_{c}^{\infty}(\mathbb{R})$
justify termwise integration. By \eqref{eq:series} and
\textup{(\ref{it:cutoff-normalization})}, we obtain
\begin{equation}\label{eq:isolation}
 \begin{aligned}
 &\int_{\mathbb{R}}\chi(x)(W(x+T)-W(x))e^{-2\pi i b^{n}x}\,\mathrm{d}x\\
 &\quad=\sum_{m=0}^{\infty}c_{m}
     \int_{\mathbb{R}}\chi(x)e^{-2\pi i(b^{n}-b^{m})x}\,\mathrm{d}x
     +\sum_{m=0}^{\infty}\overline{c_{m}}
     \int_{\mathbb{R}}\chi(x)e^{-2\pi i(b^{n}+b^{m})x}\,\mathrm{d}x\\
 &\quad=c_{n}
   +\sum_{\substack{m= 0\\m\neq n}}^{\infty}c_{m}
     \int_{\mathbb{R}}\chi(x)e^{-2\pi i(b^{n}-b^{m})x}\,\mathrm{d}x
     +\sum_{m=0}^{\infty}\overline{c_{m}}
     \int_{\mathbb{R}}\chi(x)e^{-2\pi i(b^{n}+b^{m})x}\,\mathrm{d}x.
 \end{aligned}
\end{equation}
To estimate the remainder sums in \eqref{eq:isolation},
we use the following bounds:
\begin{itemize}
\item For $m<n$, we have $b^{m}\leq b^{n-1}$, whereas for $m>n$, we have
$b^{m}\geq b^{n+1}$. Consequently,
\begin{equation}\label{eq:frequency-separation}
 \begin{cases}
 |b^{n}-b^{m}|\geq (1-b^{-1})b^{n}
  \quad (m,n\in\mathbb{N},\ m\neq n),\\
 b^{n}+b^{m}\geq b^{n}
  \quad (m,n\in\mathbb{N}).
 \end{cases}
\end{equation}
\item Fix any $M\in\mathbb{Z}_{+}$.
By \textup{(\ref{it:cutoff-vanishing})}, for any
$u\in\mathbb{R}$ and any $j\in\{0,1,\ldots,M-1\}$, integration by parts gives
\[
 \begin{aligned}
 &\int_{\mathbb{R}}\chi^{(j+1)}(x)e^{-2\pi iux}\,\mathrm{d}x\\
 &\quad=\left.\chi^{(j)}(x)e^{-2\pi iux}
   \right\rvert_{x=u_{0}}^{x=v_{0}}
   +2\pi iu\int_{\mathbb{R}}\chi^{(j)}(x)e^{-2\pi iux}\,\mathrm{d}x\\
 &\quad=2\pi iu\int_{\mathbb{R}}
   \chi^{(j)}(x)e^{-2\pi iux}\,\mathrm{d}x.
 \end{aligned}
\]
Iterating this identity for $j=0,1,\ldots,M-1$,
we obtain, for any $u\in\mathbb{R}$ with $|u|\geq 1$,
\[
 \begin{aligned}
 \left|\int_{\mathbb{R}}\chi(x)e^{-2\pi iux}\,\mathrm{d}x\right|
 &=\frac{1}{(2\pi|u|)^{M}}
   \left|\int_{\mathbb{R}}\chi^{(M)}(x)e^{-2\pi iux}\,\mathrm{d}x\right|\\
 &\leq\frac{1}{(2\pi|u|)^{M}}
   \int_{\mathbb{R}}|\chi^{(M)}(x)|\,\mathrm{d}x.
 \end{aligned}
\]
For any $u\in\mathbb{R}$ with $|u|\leq 1$, we have
\[
 \left|\int_{\mathbb{R}}\chi(x)e^{-2\pi iux}\,\mathrm{d}x\right|
 \leq\int_{\mathbb{R}}|\chi(x)|\,\mathrm{d}x.
\]
Since $1+|u|\leq 2|u|$ for $|u|\geq 1$ and $1+|u|\leq 2$ for
$|u|\leq 1$, these estimates imply that
\begin{equation}\label{eq:cutoff-decay}
 \left|\int_{\mathbb{R}}\chi(x)e^{-2\pi iux}\,\mathrm{d}x\right|
 \leq C_{M,\chi}(1+|u|)^{-M}\quad(u\in\mathbb{R}),
\end{equation}
where
\[
 C_{M,\chi}=2^{M}\max\left\{
   \int_{\mathbb{R}}|\chi(x)|\,\mathrm{d}x,
   \frac{1}{(2\pi)^{M}}\int_{\mathbb{R}}|\chi^{(M)}(x)|\,\mathrm{d}x
 \right\}<\infty.
\]
\end{itemize}
Taking $M=k+1$ in \eqref{eq:cutoff-decay} and using
\eqref{eq:isolation}, \eqref{eq:frequency-separation}, and
\(\sum_{m=0}^{\infty}|c_{m}|\leq(1-\lambda)^{-1}\)
(by \(|c_{m}|\leq\lambda^{m}\)), we obtain
\begin{equation}\label{eq:coefficient-remainder}
 \begin{aligned}
 &\left|\int_{\mathbb{R}}\chi(x)(W(x+T)-W(x))e^{-2\pi i b^{n}x}\,\mathrm{d}x-c_{n}\right|\\
 &\quad\leq\sum_{\substack{m= 0\\m\neq n}}^{\infty}
   |c_{m}|C_{k+1,\chi}(1+|b^{n}-b^{m}|)^{-(k+1)}
 +\sum_{m=0}^{\infty}
   |c_{m}|C_{k+1,\chi}(1+b^{n}+b^{m})^{-(k+1)}\\
 &\quad\leq
 \sum_{\substack{m=0\\m\neq n}}^{\infty}|c_{m}|C_{k+1,\chi}
 ((1-b^{-1})b^{n})^{-(k+1)}
   +\sum_{m=0}^{\infty}|c_{m}|C_{k+1,\chi}(b^{n})^{-(k+1)}\\
 &\quad\leq C_{k+1,\chi}((1-b^{-1})^{-(k+1)}+1)
   b^{-(k+1)n}\sum_{m=0}^{\infty}|c_{m}|\\
 &\quad\leq\frac{C_{k+1,\chi}((1-b^{-1})^{-(k+1)}+1)b^{-(k+1)n}}{1-\lambda}.
 \end{aligned}
\end{equation}
Multiplying \eqref{eq:coefficient-remainder} by $b^{kn}$ gives
\[
 \begin{aligned}
 0&\leq b^{kn}\left|\int_{\mathbb{R}}\chi(x)(W(x+T)-W(x))e^{-2\pi i b^{n}x}\,\mathrm{d}x-c_{n}\right|\\
 &\leq\frac{C_{k+1,\chi}((1-b^{-1})^{-(k+1)}+1)}{1-\lambda}
   b^{-n}\rightarrow 0\qquad(n\rightarrow\infty).
 \end{aligned}
\]
This, together with \eqref{eq:localdecay}, implies that
\[
 \begin{aligned}
 0\leq b^{kn}|c_{n}|
 &\leq b^{kn}\left|\int_{\mathbb{R}}
    \chi(x)(W(x+T)-W(x))e^{-2\pi i b^{n}x}\,\mathrm{d}x\right|\\
 &\quad+b^{kn}\left|\int_{\mathbb{R}}
    \chi(x)(W(x+T)-W(x))e^{-2\pi i b^{n}x}\,\mathrm{d}x-c_{n}\right|\\
 &\rightarrow 0\quad(n\rightarrow\infty),
 \end{aligned}
\]
and thus
\begin{equation}\label{eq:coefficient-limit}
 \lim_{n\rightarrow\infty}b^{kn}|c_{n}|=0.
\end{equation}

For any $n\in\mathbb{N}$, we have
\[
 \begin{aligned}
 |c_{n}|
 &=\frac{\lambda^{n}}{2}\left|e^{2\pi iTb^{n}}-1\right|\\
 &=\frac{\lambda^{n}}{2}
   \left|2i\,e^{\pi iTb^{n}}\sin(\pi Tb^{n})\right|\\
 &=\lambda^{n}|\sin(\pi Tb^{n})|\\
 &=\lambda^{n}\sin(\pi\operatorname{dist}(Tb^{n},\mathbb{Z}))\\
 &\geq 2\lambda^{n}\operatorname{dist}(Tb^{n},\mathbb{Z}),
 \end{aligned}
\]
where the last inequality follows from
\(\sin(\pi x)\geq2x\) (\(0\leq x\leq\frac{1}{2}\)) and
$0\leq\operatorname{dist}(Tb^{n},\mathbb{Z})\leq \frac{1}{2}$.
This, together with~\eqref{eq:coefficient-limit}, implies that
\[
 0\leq (\lambda b^{k})^{n}\operatorname{dist}(Tb^{n},\mathbb{Z})
 \leq\frac{b^{kn}|c_{n}|}{2}\rightarrow 0
 \quad(n\rightarrow\infty),
\]
which proves \eqref{eq:approx}.
\end{proof}

\subsection{The obstruction to local \texorpdfstring{$\mathscr{C}^{2}$}{C2} regularity}\label{subsec:c2}
We apply Lemma~\ref{lem:coefficient} with $k=2$ to prove Theorem~\ref{thm:classification}~\textup{(iii)}.

\begin{proof}[Proof of Theorem \ref{thm:classification}~\textup{(iii)}]
Suppose, on the contrary, that there exist
\(T\in\mathbb{R}\setminus\{0\}\) and a nonempty open interval
\(I\subseteq\mathbb{R}\) such that the restriction of the function
\(x\mapsto W(x+T)-W(x)\) to \(I\) belongs to
\(\mathscr{C}^{2}(I)\).
For any \(n\in\mathbb{N}\), choose a nearest integer
$m_{n}$ to \(Tb^{n}\) and set
\(\varepsilon_{n}=Tb^{n}-m_{n}\).
By the choice of \(m_{n}\),
\[
 |\varepsilon_{n}|
 =|Tb^{n}-m_{n}|
 =\operatorname{dist}(Tb^{n},\mathbb{Z}).
\]
Lemma \ref{lem:coefficient} with $k=2$ therefore yields
$\lim_{n\rightarrow\infty}(\lambda b^{2})^{n}|\varepsilon_{n}|=0$.
This, together with $\lambda b>1$, implies that
\begin{equation}\label{eq:smallerror}
 \lim_{n\rightarrow\infty}b^{n}|\varepsilon_{n}|
 =\lim_{n\rightarrow\infty}
   \frac{(\lambda b^{2})^{n}|\varepsilon_{n}|}{(\lambda b)^{n}}=0.
\end{equation}
Since \(0\leq |\varepsilon_{n}|\leq b^{n}|\varepsilon_{n}|\)
for all \(n\in\mathbb{N}\), this also implies
\(\lim_{n\rightarrow\infty}\varepsilon_{n}=0\).

For any \(n\in\mathbb{N}\), consider the integer
\(\Delta_{n}=m_{n}m_{n+2}-m_{n+1}^{2}.\)
Substituting \(m_{n}=Tb^{n}-\varepsilon_{n}\) yields
\begin{equation}\label{eq:determinant-expansion}
 \Delta_{n}=-Tb^{n}\varepsilon_{n+2}-Tb^{n+2}\varepsilon_{n}
                  +2Tb^{n+1}\varepsilon_{n+1}
 +\varepsilon_{n}\varepsilon_{n+2}-\varepsilon_{n+1}^{2}.
\end{equation}
By~\eqref{eq:smallerror}, for any $j\in\{0,1,2\}$, we have
\[
 \lim_{n\rightarrow\infty}b^{n}|\varepsilon_{n+j}|
 =b^{-j}\lim_{n\rightarrow\infty}b^{n+j}|\varepsilon_{n+j}|=0.
\]
These limits, together with
\(\lim_{n\rightarrow\infty}\varepsilon_{n}=0\) and
\eqref{eq:determinant-expansion}, imply that
\[
 \begin{aligned}
 0\leq |\Delta_{n}|
 &\leq |T|(b^{n}|\varepsilon_{n+2}|
            +b^{2}b^{n}|\varepsilon_{n}|
            +2b\,b^{n}|\varepsilon_{n+1}|)
 \\
 &\quad+|\varepsilon_{n}|\cdot|\varepsilon_{n+2}|+|\varepsilon_{n+1}|^{2}
\rightarrow 0\quad(n\rightarrow\infty).
 \end{aligned}
\]
Since $\Delta_{n}$ is an integer, this implies that
$\Delta_{n}=0$ for all sufficiently large $n$.
Moreover,
\begin{equation}\label{eq:normalized-integers}
 \lim_{n\rightarrow\infty}\frac{m_{n}}{b^{n}}
 =\lim_{n\rightarrow\infty}
   \left(T-\frac{\varepsilon_{n}}{b^{n}}\right)=T\neq 0.
\end{equation}
Thus there exists \(N_{0}\in\mathbb{N}\) such that
\(m_{n}\neq 0\) and \(\Delta_{n}=m_{n}m_{n+2}-m_{n+1}^{2}=0\)
for all \(n\geq N_{0}\), implying that
\begin{equation}\label{eq:constant-ratios}
 \frac{m_{n+2}}{m_{n+1}}=\frac{m_{n+1}}{m_{n}}\quad(n\geq N_{0}).
\end{equation}
Iterating \eqref{eq:constant-ratios} shows that
\(\frac{m_{n+1}}{m_{n}}=\frac{m_{N_{0}+1}}{m_{N_{0}}}\) for all \(n\geq N_{0}\).
This, together with \eqref{eq:normalized-integers}, implies that
\[
 \begin{aligned}
 \frac{m_{N_{0}+1}}{m_{N_{0}}}
 =
 \lim_{n\rightarrow\infty}\frac{m_{n+1}}{m_{n}}
 =b\lim_{n\rightarrow\infty}
   \frac{\frac{m_{n+1}}{b^{n+1}}}{\frac{m_{n}}{b^{n}}}
   =b.
 \end{aligned}
\]
Hence \(b\in\mathbb{Q}\) and
\(m_{n+1}=bm_{n}\) for all \(n\geq N_{0}\).
Write \(b=\frac{p}{q}\), where \(p,q\in\mathbb{Z}_{+}\)
and \(\gcd(p,q)=1\). Then, for any
\(j\in\mathbb{Z}_{+}\),
\[
\mathbb{Z}\ni m_{N_{0}+j}=\frac{m_{N_{0}+j}}{m_{N_{0}+j-1}}
\cdots \frac{m_{N_{0}+1}}{m_{N_{0}}}
\cdot m_{N_{0}}=b^{j}m_{N_{0}}
=\frac{p^{j}m_{N_{0}}}{q^{j}}.
\]
Thus \(q^{j}\mid m_{N_{0}}\) for any \(j\in\mathbb{Z}_{+}\)
by \(\gcd(p^{j},q^{j})=1\).
Since \(m_{N_{0}}\neq 0\), we obtain
\(1\leq q^{j}\leq |m_{N_{0}}|\) for any \(j\in\mathbb{Z}_{+}\),
and thus \(q=1\).
This gives \(b=p\in\mathbb{Z}\), contradicting
\(b\notin\mathbb{Z}\).
Therefore, for any \(T\in\mathbb{R}\setminus\{0\}\) and any
nonempty open interval \(I\subseteq\mathbb{R}\), the
restriction of the function
\(x\mapsto W(x+T)-W(x)\) to \(I\)
does not belong to \(\mathscr{C}^{2}(I)\).

For any \(k\in\{2,3,\ldots\}\cup\{\infty\}\), if
\(T\in\mathbb{R}\setminus\{0\}\) is a \(\mathscr{C}^{k}\)-regulating period of \(W\),
then the function \(x\mapsto W(x+T)-W(x)\) belongs to
\(\mathscr{C}^{k}(\mathbb{R})\subseteq\mathscr{C}^{2}(\mathbb{R})\).
Its restriction to any nonempty open interval \(I\subseteq\mathbb{R}\)
therefore belongs to \(\mathscr{C}^{2}(I)\), contradicting the conclusion
proved above.
Thus \(0\) is the only \(\mathscr{C}^{k}\)-regulating period of \(W\).
\end{proof}

\subsection{Arithmetic preliminaries}

To classify the $\mathscr{C}^{1}$-regulating periods, we use the following theorem of Pisot
(\cite[Chapter~III, Theorems~II--III]{Pisot38}).
An English statement is given in Salem's monograph
(\cite[Chapter~I, \S3, Theorem~A]{Salem63}).

\begin{lemma}[{{\normalfont\cite[Chapter~I, \S3, Theorem~A]{Salem63}}}]\label{lem:pisot}
Let \(b>1\) be a real number. If there exists a
\(T\in\mathbb{R}\setminus\{0\}\) such that
\(\sum_{n=0}^{\infty}\operatorname{dist}(Tb^{n},\mathbb{Z})^{2}<\infty\),
then \(b\) is a Pisot number and \(T\in\mathbb{Q}[b]\).
\end{lemma}

The next lemma follows from Theorem~2, Eq.~(3), and the definition of the dual module in~\cite[pp.~108--109]{Kwapisz06}. We include a proof for completeness.

\begin{lemma}\label{lem:trace}
Let \(b\) be a nonintegral Pisot number
of degree \(d\) over \(\mathbb{Q}\), with distinct
conjugates \(b_{1},\ldots,b_{d}\), numbered so that \(b_{1}=b\).
For \(1\leq j\leq d\), let
\(\sigma_{j}:\mathbb{Q}[b]\rightarrow\mathbb{C}\)
be the unique field embedding fixing \(\mathbb{Q}\) and satisfying
\(\sigma_{j}(b)=b_{j}\).
If \(T\in \mathbb{Q}[b]\), then
the following statements hold:
\begin{enumerate}[label={{\normalfont(\roman*)}}]
\item
\(\lim_{n\rightarrow\infty}\operatorname{dist}(Tb^{n},\mathbb{Z})=0\)
if and only if
\(\operatorname{Tr}_{\mathbb{Q}[b]/\mathbb{Q}}(Tb^{n})\in\mathbb{Z}\) for all sufficiently large \(n\).

\item If \(\lim_{n\rightarrow\infty}\operatorname{dist}(Tb^{n},\mathbb{Z})=0\), then,
for all sufficiently large \(n\),
\(Tb^{n}\) has a unique nearest integer \(m_{n}\) satisfying
\begin{equation}\label{eq:traceerror}
 m_{n}=\operatorname{Tr}_{\mathbb{Q}[b]/\mathbb{Q}}(Tb^{n})\quad\text{and}\quad
 Tb^{n}-m_{n}=-\sum_{j=2}^{d}\sigma_{j}(T)b_{j}^{n}.
\end{equation}
\end{enumerate}
\end{lemma}

\begin{proof}
Since the minimal polynomial of \(b\) over
\(\mathbb{Q}\) has degree \(d\), the elements
\(1,b,\ldots,b^{d-1}\) form a \(\mathbb{Q}\)-basis of
\(\mathbb{Q}[b]\)
(\cite[p.~9]{Marcus18}).
Thus, by \(T\in \mathbb{Q}[b]\),
there exist unique rational numbers
\(q_{0},q_{1},\ldots,q_{d-1}\) such that
\(
 T=\sum_{j=0}^{d-1}q_{j}b^{j}.
\)
Since these finitely many coefficients are rational, there exists
\(A_{0}\in\mathbb{Z}_{+}\) such that \(A_{0}q_{j}\in\mathbb{Z}\)
for all \(j\in\{0,1,\ldots,d-1\}\), and thus
\[
 A_{0}T=\sum_{j=0}^{d-1}(A_{0}q_{j})b^{j}\in\mathbb{Z}[b].
\]
Since \(b\) is an algebraic
integer, so is \(A_{0}Tb^{n}\) for all
\(n\in\mathbb{N}\)
(\cite[Corollary~1, p.~12]{Marcus18}).
Since the field trace is \(\mathbb{Q}\)-linear
(\cite[p.~15]{Marcus18}) and maps algebraic integers to integers
(\cite[Corollary~2, p.~16]{Marcus18}), we obtain
\begin{equation}\label{eq:trace-integrality}
 A_{0}\operatorname{Tr}_{\mathbb{Q}[b]/\mathbb{Q}}(Tb^{n})
 =\operatorname{Tr}_{\mathbb{Q}[b]/\mathbb{Q}}(A_{0}Tb^{n})
 \in\mathbb{Z}\quad(n\in\mathbb{N}).
\end{equation}
Since \(\sigma_{1}(b)=b_{1}=b\) and \(\sigma_{1}\) fixes
\(\mathbb{Q}\), it fixes every element of \(\mathbb{Q}[b]\).
In particular, \(\sigma_{1}(T)=T\).
The definition of the field trace therefore gives, for all
\(n\in\mathbb{N}\),
\begin{equation}\label{eq:trace-expansion}
 \begin{aligned}
 \operatorname{Tr}_{\mathbb{Q}[b]/\mathbb{Q}}(Tb^{n})
 &=\sum_{j=1}^{d}\sigma_{j}(Tb^{n})
 =\sum_{j=1}^{d}\sigma_{j}(T)(\sigma_{j}(b))^{n}
 \\
 &=\sum_{j=1}^{d}\sigma_{j}(T)b_{j}^{n}
 =Tb^{n}+\sum_{j=2}^{d}\sigma_{j}(T)b_{j}^{n}.
 \end{aligned}
\end{equation}
Since $|b_{j}|\leq \rho(b)<1$ for \(2\leq j\leq d\), this implies that
\begin{equation}\label{eq:trace-approximation}
 \begin{aligned}
 0&\leq\left|\operatorname{Tr}_{\mathbb{Q}[b]/\mathbb{Q}}(Tb^{n})-Tb^{n}\right|
 \leq \sum_{j=2}^{d}|\sigma_{j}(T)|\cdot|b_{j}|^{n}
 \\
 &\leq \left(\sum_{j=2}^{d}|\sigma_{j}(T)|\right)\rho(b)^{n}
 \rightarrow 0\quad(n\rightarrow\infty).
 \end{aligned}
\end{equation}

(i) \textit{Necessity.}
Assume that
\(\lim_{n\rightarrow\infty}\operatorname{dist}(Tb^{n},\mathbb{Z})=0\).
For any \(n\in\mathbb{N}\),
choose a nearest integer
$m_{n}$ to \(Tb^{n}\). Then
\begin{equation}\label{eq:nearest-error-limit}
 \lim_{n\rightarrow\infty}|Tb^{n}-m_{n}|
 =\lim_{n\rightarrow\infty}\operatorname{dist}(Tb^{n},\mathbb{Z})=0,
\end{equation}
implying that \(|Tb^{n}-m_{n}|<\frac{1}{2}\) for all sufficiently large
\(n\), so \(m_{n}\) is the unique nearest integer to
\(Tb^{n}\) for such \(n\).
Combining \eqref{eq:trace-approximation} with
\eqref{eq:nearest-error-limit} yields
\begin{equation}\label{eq:trace-nearest-limit}
 \begin{aligned}
 0&\leq\left|\operatorname{Tr}_{\mathbb{Q}[b]/\mathbb{Q}}(Tb^{n})-m_{n}\right|\\
 &\leq\left|\operatorname{Tr}_{\mathbb{Q}[b]/\mathbb{Q}}(Tb^{n})-Tb^{n}\right|
       +|Tb^{n}-m_{n}|\\
 &\rightarrow 0\quad(n\rightarrow\infty).
 \end{aligned}
\end{equation}
By \eqref{eq:trace-integrality}, \(A_{0}\in\mathbb{Z}_{+}\),
and \(m_{n}\in\mathbb{Z}\), we obtain, for all \(n\in\mathbb{N}\),
\[
 A_{0}\left(\operatorname{Tr}_{\mathbb{Q}[b]/\mathbb{Q}}(Tb^{n})-m_{n}\right)
 =\operatorname{Tr}_{\mathbb{Q}[b]/\mathbb{Q}}(A_{0}Tb^{n})-A_{0}m_{n}
 \in\mathbb{Z}.
\]
Since \(A_{0}\in \mathbb{Z}_{+}\) is fixed, \eqref{eq:trace-nearest-limit}
implies that the integer sequence
$(A_{0}(\operatorname{Tr}_{\mathbb{Q}[b]/\mathbb{Q}}(Tb^{n})
-m_{n}))_{n\in\mathbb{N}}$
converges to \(0\), and hence is eventually zero.
Therefore
\(\operatorname{Tr}_{\mathbb{Q}[b]/\mathbb{Q}}(Tb^{n})=m_{n}\in\mathbb{Z}\)
for all sufficiently large \(n\).

\textit{Sufficiency.} Suppose that there exists \(N_{0}\in\mathbb{N}\)
such that \(\operatorname{Tr}_{\mathbb{Q}[b]/\mathbb{Q}}(Tb^{n})\in\mathbb{Z}\)
for all \(n\geq N_{0}\).
By \eqref{eq:trace-approximation}, for all \(n\geq N_{0}\),
\[
 0\leq\operatorname{dist}(Tb^{n},\mathbb{Z})
 \leq\left|Tb^{n}-\operatorname{Tr}_{\mathbb{Q}[b]/\mathbb{Q}}(Tb^{n})\right|
 \leq\left(\sum_{j=2}^{d}|\sigma_{j}(T)|\right)\rho(b)^{n}
 \rightarrow 0\quad(n\rightarrow\infty).
\]

(ii) Assume that
\(\lim_{n\rightarrow\infty}\operatorname{dist}(Tb^{n},\mathbb{Z})=0\).
By the necessity argument in (i), for all sufficiently large \(n\), the nearest integer \(m_{n}\) to
\(Tb^{n}\) is unique and satisfies
\(m_{n}=\operatorname{Tr}_{\mathbb{Q}[b]/\mathbb{Q}}(Tb^{n})\).
Combining this with \eqref{eq:trace-expansion}, we obtain,
for all such \(n\),
\[
 Tb^{n}-m_{n}=Tb^{n}-\operatorname{Tr}_{\mathbb{Q}[b]/\mathbb{Q}}(Tb^{n})
 =-\sum_{j=2}^{d}\sigma_{j}(T)b_{j}^{n},
\]
which proves \eqref{eq:traceerror} and completes the proof of (ii).
\end{proof}

\begin{lemma}\label{lem:osc}
Let \(s\in\mathbb{Z}_{+}\), and let
\(z_{1},\ldots,z_{s}\) be distinct complex numbers of modulus \(1\).
If \(a_{1},\ldots,a_{s}\in\mathbb{C}\) satisfy
\(\lim_{n\rightarrow\infty}\sum_{\ell=1}^{s}a_{\ell}z_{\ell}^{n}=0,\)
then \(a_{1}=a_{2}=\cdots=a_{s}=0\).
\end{lemma}

\begin{proof}
For any \(M\in\mathbb{Z}_{+}\),
\begin{equation}\label{eq:mean-square-expansion}
\begin{aligned}
 &\frac{1}{M}\sum_{n=0}^{M-1}
   \left|\sum_{\ell=1}^{s}a_{\ell}z_{\ell}^{n}\right|^{2}
   =\frac{1}{M}\sum_{n=0}^{M-1}
   \sum_{\ell=1}^{s}\sum_{r=1}^{s}
   a_{\ell}\overline{a_{r}}(z_{\ell}\overline{z_{r}})^{n}\\
 &\quad=\sum_{\ell=1}^{s}|a_{\ell}|^{2}
   \left(\frac{1}{M}\sum_{n=0}^{M-1}|z_{\ell}|^{2n}\right)
   +\sum_{\substack{1\leq\ell,r\leq s\\\ell\neq r}}
     a_{\ell}\overline{a_{r}}
     \left(\frac{1}{M}\sum_{n=0}^{M-1}
       (z_{\ell}\overline{z_{r}})^{n}\right)\\
 &\quad =\sum_{\ell=1}^{s}|a_{\ell}|^{2}
   +\sum_{\substack{1\leq\ell,r\leq s\\\ell\neq r}}
     a_{\ell}\overline{a_{r}}\,
     \frac{1-(z_{\ell}\overline{z_{r}})^{M}}
          {M(1-z_{\ell}\overline{z_{r}})}.
\end{aligned}
\end{equation}
For distinct \(\ell,r\in\{1,\ldots,s\}\), we have
\(|z_{\ell}\overline{z_{r}}|=1\) and
\(z_{\ell}\overline{z_{r}}=\frac{z_{\ell}}{z_{r}}\neq1\).
Consequently,
\[
 \left|\frac{1-(z_{\ell}\overline{z_{r}})^{M}}
                  {M(1-z_{\ell}\overline{z_{r}})}\right|
 \leq\frac{2}{M|1-z_{\ell}\overline{z_{r}}|}
 \rightarrow0\quad(M\rightarrow\infty).
\]
This, together with \eqref{eq:mean-square-expansion}, the hypothesis,
and the convergence of Ces\`aro averages, implies that
\[
 0=\lim_{n\rightarrow\infty}
   \left|\sum_{\ell=1}^{s}a_{\ell}z_{\ell}^{n}\right|^{2}
   =\lim_{M\rightarrow\infty}\frac{1}{M}\sum_{n=0}^{M-1}
   \left|\sum_{\ell=1}^{s}a_{\ell}z_{\ell}^{n}\right|^{2}
   =\sum_{\ell=1}^{s}|a_{\ell}|^{2}.
\]
Thus \(a_{1}=a_{2}=\cdots=a_{s}=0\).

\end{proof}

\subsection{Classification of the \texorpdfstring{$\mathscr{C}^{1}$}{C1}-regulating periods}
We now combine Lemmas~\ref{lem:coefficient}--\ref{lem:osc} to prove Theorem~\ref{thm:classification}~\textup{(i)} and \textup{(ii)}.

\begin{proof}[Proof of Theorem \ref{thm:classification}~\textup{(i)}]
Assume that \(b\) is not a Pisot number.

\begin{classificationclaim}\label{claim:nonpisot-local}
For any \(T\in\mathbb{R}\setminus\{0\}\) and any
nonempty open interval \(I\subseteq\mathbb{R}\), the restriction of the function
\(x\mapsto W(x+T)-W(x)\) to \(I\) does not belong to \(\mathscr{C}^{1}(I)\).
\end{classificationclaim}

\begin{proof}[Proof of Claim~\ref{claim:nonpisot-local}]
Suppose, on the contrary, that there exist \(T\in\mathbb{R}\setminus\{0\}\)
and a nonempty open interval \(I\subseteq\mathbb{R}\) such that the restriction
of the function \(x\mapsto W(x+T)-W(x)\) to \(I\) belongs to
\(\mathscr{C}^{1}(I)\).
Lemma \ref{lem:coefficient} with \(k=1\) gives
\[
 \lim_{n\rightarrow\infty}(\lambda b)^{n}
       \operatorname{dist}(Tb^{n},\mathbb{Z})=0.
\]
Thus there exists \(N_{0}\in\mathbb{Z}_{+}\) such that
\(\operatorname{dist}(Tb^{n},\mathbb{Z})\leq(\lambda b)^{-n}\)
for all \(n\geq N_{0}\), implying, by \(\lambda b>1\), that
\[
 \begin{aligned}
 \sum_{n=0}^{\infty}\operatorname{dist}(Tb^{n},\mathbb{Z})^{2}
 &\leq\sum_{n=0}^{N_{0}-1}\operatorname{dist}(Tb^{n},\mathbb{Z})^{2}
       +\sum_{n=N_{0}}^{\infty}(\lambda b)^{-2n}\\
 &=\sum_{n=0}^{N_{0}-1}\operatorname{dist}(Tb^{n},\mathbb{Z})^{2}
       +\frac{(\lambda b)^{-2N_{0}}}{1-(\lambda b)^{-2}}<\infty.
 \end{aligned}
\]
This, together with Lemma~\ref{lem:pisot}, implies that \(b\) is a Pisot number,
contrary to the assumption.
\end{proof}

If \(T\in\mathbb{R}\setminus\{0\}\) is a \(\mathscr{C}^{1}\)-regulating period
of \(W\), then the restriction of the function \(x\mapsto W(x+T)-W(x)\)
to any nonempty open interval \(I\subseteq\mathbb{R}\) belongs to
\(\mathscr{C}^{1}(I)\), contradicting Claim~\ref{claim:nonpisot-local}.
Thus \(0\) is the only \(\mathscr{C}^{1}\)-regulating period of \(W\).
\end{proof}

\begin{proof}[Proof of Theorem \ref{thm:classification}~\textup{(ii)}]
Assume that \(b\) is a Pisot number of degree
\(d\) over \(\mathbb{Q}\). Let \(b_{1},\ldots,b_{d}\) be its distinct
algebraic conjugates, numbered so that \(b_{1}=b\).
For \(j\in\{1,\ldots,d\}\), let
\(\sigma_{j}:\mathbb{Q}[b]\rightarrow\mathbb{C}\) be the unique field
embedding fixing \(\mathbb{Q}\) and satisfying \(\sigma_{j}(b)=b_{j}\).
With this numbering,
\(\rho(b)=\max_{2\leq j\leq d}|b_{j}|\in(0,1)\).

\begin{classificationclaim}\label{claim:pisot-local-necessity}
Let \(T\in\mathbb{R}\setminus\{0\}\). If there exists a nonempty open interval
\(I\subseteq\mathbb{R}\) such that the restriction of the function
\(x\mapsto W(x+T)-W(x)\) to \(I\) belongs to \(\mathscr{C}^{1}(I)\), then
\(T\in\mathbb{Q}[b]\),
\(\operatorname{Tr}_{\mathbb{Q}[b]/\mathbb{Q}}(Tb^{n})\in\mathbb{Z}\)
for all sufficiently large \(n\), and \(\lambda b\rho(b)<1\).
\end{classificationclaim}

\begin{proof}[Proof of Claim~\ref{claim:pisot-local-necessity}]
Lemma \ref{lem:coefficient} with \(k=1\) gives
\begin{equation}\label{eq:local-c1-distance}
 \lim_{n\rightarrow\infty}(\lambda b)^{n}
       \operatorname{dist}(Tb^{n},\mathbb{Z})=0.
\end{equation}
Hence there exists \(N_{0}\in\mathbb{Z}_{+}\) such that
\(\operatorname{dist}(Tb^{n},\mathbb{Z})\leq(\lambda b)^{-n}\)
for all \(n\geq N_{0}\), implying, by \(\lambda b>1\), that
\[
 \begin{aligned}
 \sum_{n=0}^{\infty}\operatorname{dist}(Tb^{n},\mathbb{Z})^{2}
 &\leq\sum_{n=0}^{N_{0}-1}\operatorname{dist}(Tb^{n},\mathbb{Z})^{2}
       +\sum_{n=N_{0}}^{\infty}(\lambda b)^{-2n}\\
 &=\sum_{n=0}^{N_{0}-1}\operatorname{dist}(Tb^{n},\mathbb{Z})^{2}
       +\frac{(\lambda b)^{-2N_{0}}}{1-(\lambda b)^{-2}}<\infty.
 \end{aligned}
\]
Lemma \ref{lem:pisot} therefore gives \(T\in\mathbb{Q}[b]\).
Moreover, for all \(n\geq N_{0}\),
\[
 0\leq\operatorname{dist}(Tb^{n},\mathbb{Z})
 \leq(\lambda b)^{-n}\rightarrow0\quad(n\rightarrow\infty).
\]
By Lemma \ref{lem:trace}~\textup{(ii)}, there exists
an integer \(N_{1}\geq N_{0}\) such that, for all
\(n\geq N_{1}\), the unique nearest integer \(m_{n}\) to \(Tb^{n}\)
satisfies \eqref{eq:traceerror}.
In particular,
\[
 \operatorname{Tr}_{\mathbb{Q}[b]/\mathbb{Q}}(Tb^{n})
 =m_{n}\in\mathbb{Z}\quad(n\geq N_{1}).
\]
Since \(m_{n}\) is a nearest integer to \(Tb^{n}\),
\eqref{eq:local-c1-distance} implies that
\begin{equation}\label{eq:local-c1-weighted-error}
 \lim_{n\rightarrow\infty}(\lambda b)^{n}|Tb^{n}-m_{n}|
 =\lim_{n\rightarrow\infty}(\lambda b)^{n}
   \operatorname{dist}(Tb^{n},\mathbb{Z})=0.
\end{equation}

We now prove \(\lambda b\rho(b)<1\).
Suppose, on the contrary, that \(\lambda b\rho(b)\geq1\).
Then \eqref{eq:local-c1-weighted-error} gives
\begin{equation}\label{eq:normalized-error}
 0\leq\frac{|Tb^{n}-m_{n}|}{\rho(b)^{n}}
 =\frac{(\lambda b)^{n}|Tb^{n}-m_{n}|}{(\lambda b\rho(b))^{n}}
 \leq(\lambda b)^{n}|Tb^{n}-m_{n}|\rightarrow0
 \quad(n\rightarrow\infty).
\end{equation}
For any \(j\in\{2,\ldots,d\}\) with \(|b_{j}|<\rho(b)\),
\(\lim_{n\rightarrow\infty}\left(\frac{b_{j}}{\rho(b)}\right)^{n}=0\).
These limits, together with \eqref{eq:normalized-error}
and \eqref{eq:traceerror}, imply, for all \(n\geq N_{1}\),
\[
 \begin{aligned}
 &\sum_{\substack{2\leq j\leq d\\|b_{j}|=\rho(b)}}
   \sigma_{j}(T)\left(\frac{b_{j}}{\rho(b)}\right)^{n}
 =\frac{1}{\rho(b)^{n}}\sum_{j=2}^{d}\sigma_{j}(T)b_{j}^{n}
   -\sum_{\substack{2\leq j\leq d\\|b_{j}|<\rho(b)}}
     \sigma_{j}(T)\left(\frac{b_{j}}{\rho(b)}\right)^{n}\\
 &\quad =-\frac{Tb^{n}-m_{n}}{\rho(b)^{n}}
   -\sum_{\substack{2\leq j\leq d\\|b_{j}|<\rho(b)}}
     \sigma_{j}(T)\left(\frac{b_{j}}{\rho(b)}\right)^{n}
     \rightarrow0\quad(n\rightarrow\infty).
 \end{aligned}
\]

The numbers \(\frac{b_{j}}{\rho(b)}\),
indexed by \(j\in\{2,\ldots,d\}\) with \(|b_{j}|=\rho(b)\),
are distinct and have modulus \(1\).
Lemma \ref{lem:osc} therefore implies that \(\sigma_{j}(T)=0\) for all
\(j\in\{2,\ldots,d\}\) with \(|b_{j}|=\rho(b)\).
By \(\rho(b)=\max_{2\leq j\leq d}|b_{j}|\), there exists
\(j_{0}\in\{2,\ldots,d\}\) such that \(|b_{j_{0}}|=\rho(b)\).
Hence \(\sigma_{j_{0}}(T)=0\). This, together with \(T\neq0\), implies that
\[
 1=\sigma_{j_{0}}(1)
 =\sigma_{j_{0}}(TT^{-1})
 =\sigma_{j_{0}}(T)\sigma_{j_{0}}(T^{-1})=0,
\]
a contradiction. Thus \(\lambda b\rho(b)<1\).
\end{proof}

\textup{(a)} Assume that \(\lambda b\rho(b)\geq1\).
If \(T\in\mathbb{R}\setminus\{0\}\) is a \(\mathscr{C}^{1}\)-regulating
period of \(W\), then Claim~\ref{claim:pisot-local-necessity} implies
\(\lambda b\rho(b)<1\),
contrary to the assumption.
Thus \(0\) is the only \(\mathscr{C}^{1}\)-regulating period of \(W\).

\textup{(b)} Assume that \(\lambda b\rho(b)<1\).
If \(T\in\mathbb{R}\setminus\{0\}\) is a \(\mathscr{C}^{1}\)-regulating
period of \(W\), Claim~\ref{claim:pisot-local-necessity} gives
\(T\in\mathbb{Q}[b]\) and
\(\operatorname{Tr}_{\mathbb{Q}[b]/\mathbb{Q}}(Tb^{n})\in\mathbb{Z}\)
for all sufficiently large \(n\).
For \(T=0\), these conditions hold because \(0\in\mathbb{Q}[b]\)
and \(\operatorname{Tr}_{\mathbb{Q}[b]/\mathbb{Q}}(0)=0\).

Conversely, let \(T\in\mathbb{Q}[b]\), and suppose that there exists
\(N_{2}\in\mathbb{Z}_{+}\) such that
\(\operatorname{Tr}_{\mathbb{Q}[b]/\mathbb{Q}}(Tb^{n})\in\mathbb{Z}\)
for all \(n\geq N_{2}\).
For \(n\in\mathbb{N}\), define \(f_{n}:\mathbb{R}\rightarrow\mathbb{R}\) by
\begin{equation}\label{eq:regulating-summands}
f_{n}(x)=\lambda^{n}(\cos(2\pi b^{n}(x+T))-\cos(2\pi b^{n}x)).
\end{equation}
For \(n\geq N_{2}\), using
\(\operatorname{Tr}_{\mathbb{Q}[b]/\mathbb{Q}}(Tb^{n})\in\mathbb{Z}\),
\(|\sin(u)|\leq|u|\) for \(u\in\mathbb{R}\), and
\eqref{eq:trace-approximation},
we obtain, for all \(x\in\mathbb{R}\),
\[
 \begin{aligned}
 |f_{n}'(x)|
 &=2\pi(\lambda b)^{n}
   \left|\sin(2\pi b^{n}(x+T))-\sin(2\pi b^{n}x)\right|\\
 &=4\pi(\lambda b)^{n}
   |\cos(2\pi b^{n}x+\pi Tb^{n})\sin(\pi Tb^{n})|\\
 &\leq4\pi(\lambda b)^{n}|\sin(\pi Tb^{n})|\\
 &=4\pi(\lambda b)^{n}
   \left|\sin(\pi(Tb^{n}
      -\operatorname{Tr}_{\mathbb{Q}[b]/\mathbb{Q}}(Tb^{n})))\right|\\
 &\leq4\pi^{2}(\lambda b)^{n}
   \left|Tb^{n}-\operatorname{Tr}_{\mathbb{Q}[b]/\mathbb{Q}}(Tb^{n})\right|\\
 &\leq4\pi^{2}\left(\sum_{j=2}^{d}|\sigma_{j}(T)|\right)
   (\lambda b\rho(b))^{n}.
 \end{aligned}
\]
For \(0\leq n<N_{2}\), differentiating \(f_{n}\) also gives
\(\lVert f_{n}'\rVert_{u}\leq4\pi(\lambda b)^{n}\). Since \(\lambda b\rho(b)<1\),
\begin{equation}\label{eq:regulating-derivative-sum}
\begin{aligned}
 \sum_{n=0}^{\infty}\lVert f_{n}'\rVert_{u}
 &\leq\sum_{n=0}^{N_{2}-1}4\pi(\lambda b)^{n}
   +\sum_{n=N_{2}}^{\infty}
     4\pi^{2}\left(\sum_{j=2}^{d}|\sigma_{j}(T)|\right)(\lambda b\rho(b))^{n}\\
 &=4\pi\sum_{n=0}^{N_{2}-1}(\lambda b)^{n}
   +4\pi^{2}\left(\sum_{j=2}^{d}|\sigma_{j}(T)|\right)
     \frac{(\lambda b\rho(b))^{N_{2}}}{1-\lambda b\rho(b)}<\infty.
 \end{aligned}
\end{equation}
Thus the Weierstrass \(M\)-test gives absolute and uniform convergence
of \(\sum_{n=0}^{\infty}f_{n}'\) on \(\mathbb{R}\).
Also, \(|f_{n}(x)|\leq2\lambda^{n}\) for all \(n\in\mathbb{N}\)
and \(x\in\mathbb{R}\), so
\[
 \sum_{n=0}^{\infty}\lVert f_{n}\rVert_{u}
 \leq2\sum_{n=0}^{\infty}\lambda^{n}=\frac{2}{1-\lambda}<\infty,
\]
implying that \(\sum_{n=0}^{\infty}f_{n}(x)=W(x+T)-W(x)\) converges
absolutely and uniformly on \(\mathbb{R}\).
Applying \cite[Theorem~7.17]{Rudin76} on an arbitrary
compact interval yields
\begin{equation}\label{eq:regulating-derivative-series}
 \frac{\mathrm{d}}{\mathrm{d}x}[W(x+T)-W(x)]
 =\sum_{n=0}^{\infty}f_{n}'(x),\quad x\in\mathbb{R}.
\end{equation}
The derivative is continuous as a uniform limit of continuous functions.
Thus the function \(x\mapsto W(x+T)-W(x)\) belongs to
\(\mathscr{C}^{1}(\mathbb{R})\), and \(T\) is a
\(\mathscr{C}^{1}\)-regulating period of \(W\).

\smallskip

Finally, \(1\in\mathbb{Q}[b]\), and
\(\operatorname{Tr}_{\mathbb{Q}[b]/\mathbb{Q}}(b^{n})\in\mathbb{Z}\)
for all \(n\in\mathbb{N}\), since each \(b^{n}\) is an algebraic integer.
By the equivalence just proved, \(T=1\) is a
\(\mathscr{C}^{1}\)-regulating period of \(W\),
completing the proof of \textup{(ii) (b)}.
\end{proof}

\subsection{Examples}
The following examples illustrate the roles of the Pisot property, the strict threshold, and the trace condition in Theorem~\ref{thm:classification}.

\begin{example}\label{ex:nonpisot}
Let \(b>1\) be either a rational number not in \(\mathbb{Z}\) or a
transcendental number, and let \(\lambda\in(b^{-1},1)\).
In the rational case, \(b\) is not an algebraic integer, since every
rational algebraic integer is an integer. In the transcendental case,
\(b\) is not an algebraic number. Thus \(b\) is not a Pisot number in either case.
By Theorem \ref{thm:classification}~\textup{(i)}, the only
\(\mathscr{C}^{1}\)-regulating period of \(W\) is \(0\).

\end{example}

\begin{example}\label{ex:threshold}
Let \(b=1+\sqrt{3}\) and \(\lambda\in(b^{-1},1)\).
The minimal polynomial of \(b\) over \(\mathbb{Q}\) is \(x^{2}-2x-2\),
whose other root is \(1-\sqrt{3}\).
Since \(|1-\sqrt{3}|=\sqrt{3}-1<1\), \(b\) is a Pisot number and
\(\rho(b)=\sqrt{3}-1\). Hence
\(\lambda b\rho(b)=\lambda(1+\sqrt{3})(\sqrt{3}-1)=2\lambda\).
By Theorem~\ref{thm:classification}~\textup{(ii)}, \(T=1\) is a
\(\mathscr{C}^{1}\)-regulating period of \(W\) for
\(\frac{1}{1+\sqrt{3}}<\lambda<\frac{1}{2}\), whereas \(0\) is
the only \(\mathscr{C}^{1}\)-regulating period of \(W\) for
\(\frac{1}{2}\leq\lambda<1\).

\end{example}

\begin{example}\label{ex:golden}\label{ex:half}
Let \(b=\frac{1+\sqrt{5}}{2}\) and \(\lambda\in(b^{-1},1)\).
The minimal polynomial of \(b\) over \(\mathbb{Q}\) is \(x^{2}-x-1\),
whose other root is \(-b^{-1}\).
Thus \(b\) is a Pisot number, \(\rho(b)=b^{-1}\), and
\(\lambda b\rho(b)=\lambda<1\).
By Theorem~\ref{thm:classification}~\textup{(ii)~(b)},
\(T=1\) is a \(\mathscr{C}^{1}\)-regulating period of \(W\).

In Theorem~\ref{thm:classification}~\textup{(ii)~(b)},
the condition \(T\in\mathbb{Q}[b]\) alone does not imply that
\(T\) is a \(\mathscr{C}^{1}\)-regulating period of \(W\), as the choice
\(T=\frac{1}{2}\) shows.
To see this, set \(L_{n}=b^{n}+\left(-b^{-1}\right)^{n}\) for any $n\in\mathbb{N}$.
Both roots satisfy \(x^{2}=x+1\), so
\[
 L_{0}=2,\quad L_{1}=1,\quad\text{and}\quad
 L_{n+2}=L_{n+1}+L_{n}\quad(n\in\mathbb{N}),
\]
implying that \(L_{n}\in\mathbb{Z}\) for all \(n\in\mathbb{N}\).
Since
\[
 L_{2}=3\quad\text{and}\quad
 L_{n+3}=L_{n+2}+L_{n+1}=L_{n}+2L_{n+1}
 \equiv L_{n}\pmod{2}\quad(n\in\mathbb{N}),
\]
we obtain, for any \(j\in\mathbb{N}\),
\[
 L_{3j}\equiv0\pmod{2}\quad\text{and}\quad
 L_{3j+1}\equiv L_{3j+2}\equiv1\pmod{2}.
\]
Since \(\sigma_{1}\) and \(\sigma_{2}\) fix \(\mathbb{Q}\),
\(\sigma_{1}(\frac{1}{2})=\sigma_{2}(\frac{1}{2})=\frac{1}{2}\).
Noting that \(\sigma_{1}(b)=b\) and \(\sigma_{2}(b)=-b^{-1}\),
we obtain, by the definition of the field trace,
\[
 \begin{aligned}
 \operatorname{Tr}_{\mathbb{Q}[b]/\mathbb{Q}}
       \left(\frac{1}{2}b^{3j+r}\right)
       &=\sigma_{1}\left(\frac{1}{2}b^{3j+r}\right)
       +\sigma_{2}\left(\frac{1}{2}b^{3j+r}\right)\\
       &=\sigma_{1}\left(\frac{1}{2}\right)(\sigma_{1}(b))^{3j+r}
       +\sigma_{2}\left(\frac{1}{2}\right)(\sigma_{2}(b))^{3j+r}\\
       &=\frac{1}{2}\left(b^{3j+r}
       +\left(-b^{-1}\right)^{3j+r}\right)\\
       &=\frac{L_{3j+r}}{2}\notin\mathbb{Z}
       \quad(j\in\mathbb{N},\ r\in\{1,2\}).
 \end{aligned}
\]
Hence, by Theorem~\ref{thm:classification}~\textup{(ii)~(b)},
\(T=\frac{1}{2}\) is not a \(\mathscr{C}^{1}\)-regulating period of \(W\).

\end{example}

For each \(b\) considered in Examples \ref{ex:nonpisot}---\ref{ex:golden}
and any \(\lambda\in(b^{-1},1)\), Theorem
\ref{thm:classification}~\textup{(iii)} implies that, for any
\(T\in\mathbb{R}\setminus\{0\}\) and any nonempty open interval
\(I\subseteq\mathbb{R}\), the restriction of the function
\(x\mapsto W(x+T)-W(x)\) to \(I\) does not belong to
\(\mathscr{C}^{2}(I)\).
Consequently, for any \(k\in\{2,3,\ldots\}\cup\{\infty\}\),
the only \(\mathscr{C}^{k}\)-regulating period of \(W\) is~\(0\).

\section{A criterion for positive Hausdorff measure}\label{sec:criterion}
We now turn to integer $b$ and establish a criterion for positive
Hausdorff measure of the graph, using absolute continuity of a family of
occupation measures and a uniform essential bound for their densities.

We first recall the following H\"{o}lder continuity estimate; see
\cite[Proposition~A.1~(a) and its proof]{SZ24}.

\begin{lemma}\label{lem:holder}
Let \(b\geq 2\) be an integer and \(\lambda\in(b^{-1},1)\).
Then there exists \(C_{b,\lambda}>0\), depending only on
\(b\) and \(\lambda\), such that, for any \(\mathbb{Z}\)-periodic Lipschitz
function \(\phi:\mathbb{R}\rightarrow\mathbb{R}\),
\[
 |W^{\phi}_{\lambda,b}(x)-W^{\phi}_{\lambda,b}(y)|
 \leq C_{b,\lambda}(\lVert \phi\rVert_{u}+\operatorname{Lip}(\phi))|x-y|^{-\log_{b}\lambda}
 \quad(x,y\in\mathbb{R}).
\]
\end{lemma}

Let $b\geq2$ be an integer and $\lambda\in(b^{-1},1)$, and set
$\Sigma(b)=\{0,\ldots,b-1\}^{\mathbb{Z}_{+}}$. For
$\mathbf{a}=(a_{1},a_{2},\ldots)\in\Sigma(b)$ and $k\in\mathbb{Z}_{+}$, let
\[
 J_{k}(\mathbf{a})=a_{1}+ba_{2}+\cdots+b^{k-1}a_{k}.
\]
For a $\mathbb{Z}$-periodic $\mathscr{C}^{1}$-function $\phi:\mathbb{R}\to\mathbb{R}$, define
\begin{equation}\label{eq:Rdef}
 R_{\phi,\mathbf{a}}(x)=\sum_{k=1}^{\infty}\lambda^{-k}
 \left[\phi\left(\frac{x+J_{k}(\mathbf{a})}{b^{k}}\right)
       -\phi\left(\frac{J_{k}(\mathbf{a})}{b^{k}}\right)\right],
 \quad x\in[0,1],
\end{equation}
and, for \(n\in\mathbb{Z}_{+}\),
\[
 R_{\phi,\mathbf{a}}^{(n)}(x)=\sum_{k=1}^{n}\lambda^{-k}
 \left[\phi\left(\frac{x+J_{k}(\mathbf{a})}{b^{k}}\right)
       -\phi\left(\frac{J_{k}(\mathbf{a})}{b^{k}}\right)\right],
 \quad x\in[0,1].
\]
\begin{itemize}[label=\textbullet]
\item
 For any \(\mathbf{a}\in\Sigma(b)\), the mean value theorem gives
\[
\sum_{k=1}^{\infty}\sup_{x\in[0,1]}\lambda^{-k}
 \left|\phi\left(\frac{x+J_{k}(\mathbf{a})}{b^{k}}\right)
       -\phi\left(\frac{J_{k}(\mathbf{a})}{b^{k}}\right)\right|
 \leq\lVert \phi'\rVert_{u}\sum_{k=1}^{\infty}(b\lambda)^{-k}
 =\frac{\lVert \phi'\rVert_{u}}{b\lambda-1}<\infty.
\]
Thus the series in \eqref{eq:Rdef} converges uniformly on \([0,1]\).
Moreover, for any \(n\in\mathbb{Z}_{+}\),
\begin{equation}\label{eq:Rtail}
 \lVert R_{\phi,\mathbf{a}}-R_{\phi,\mathbf{a}}^{(n)}\rVert_{u}
 \leq\lVert \phi'\rVert_{u}
 \sum_{k=n+1}^{\infty}(b\lambda)^{-k}
 =\frac{\lVert \phi'\rVert_{u}(b\lambda)^{-n}}{b\lambda-1}.
\end{equation}

\item
 For any \(\mathbf{a}\in\Sigma(b)\) and any \(x,y\in[0,1]\), the mean value theorem also gives
\[
 |R_{\phi,\mathbf{a}}(x)-R_{\phi,\mathbf{a}}(y)|
 \leq\lVert \phi'\rVert_{u}\cdot|x-y|
                  \sum_{k=1}^{\infty}(b\lambda)^{-k},
\]
implying that
\begin{equation}\label{eq:Rlip}
 \operatorname{Lip}(R_{\phi,\mathbf{a}})
 \leq\lVert \phi'\rVert_{u}
 \sum_{k=1}^{\infty}(b\lambda)^{-k}
 =\frac{\lVert \phi'\rVert_{u}}{b\lambda-1}.
\end{equation}

\item
 For any \(m\in\mathbb{N}\) and any \(\mathbf{a},\mathbf{a}'\in\Sigma(b)\) with
\(a_{j}=a'_{j}\) for \(1\leq j\leq m\), we have \(J_{k}(\mathbf{a})=J_{k}(\mathbf{a}')\) for
\(1\leq k\leq m\). Hence, for any \(x\in[0,1]\), \eqref{eq:Rdef} gives
\[
\begin{aligned}
 &|R_{\phi,\mathbf{a}}(x)-R_{\phi,\mathbf{a}'}(x)|\\
 &\quad=\left|\sum_{k=m+1}^{\infty}\lambda^{-k}
 \left[\begin{aligned}&\left(\phi\left(\frac{x+J_{k}(\mathbf{a})}{b^{k}}\right)
       -\phi\left(\frac{J_{k}(\mathbf{a})}{b^{k}}\right)\right)
 \\&-\left(\phi\left(\frac{x+J_{k}(\mathbf{a}')}{b^{k}}\right)
        -\phi\left(\frac{J_{k}(\mathbf{a}')}{b^{k}}\right)\right)
 \end{aligned}\right]\right|\\
 &\quad \leq\sum_{k=m+1}^{\infty}\lambda^{-k}
       \left(\frac{\lVert \phi'\rVert_{u} x}{b^{k}}
             +\frac{\lVert \phi'\rVert_{u} x}{b^{k}}\right),
\end{aligned}
\]
implying that
\begin{equation}\label{eq:Rprefix}
 \lVert R_{\phi,\mathbf{a}}-R_{\phi,\mathbf{a}'}\rVert_{u}
 \leq 2\lVert \phi'\rVert_{u}
              \sum_{k=m+1}^{\infty}(b\lambda)^{-k}
 =2\lVert \phi'\rVert_{u}
              \frac{(b\lambda)^{-m}}{b\lambda-1}.
\end{equation}
\end{itemize}

For \(\mathbf{a}\in\Sigma(b)\), define the occupation measure
\begin{equation}\label{eq:occupation-measure}
 \nu_{\phi,\mathbf{a}}=(W^{\phi}_{\lambda,b}+R_{\phi,\mathbf{a}})_{*}(\mathcal{L}^{1}|_{[0,1]}).
\end{equation}

\begin{proposition}\label{prop:criterion}
Let \(b\geq2\) be an integer and \(\lambda\in(b^{-1},1)\).
For a \(\mathbb{Z}\)-periodic \(\mathscr{C}^{1}\)-function \(\phi:\mathbb{R}\to\mathbb{R}\),
define \(\mathbf{G}_{\phi}:\mathbb{R}\to\mathbb{R}^{2}\) and \(\mu_{\phi}\) by
\[
 \mathbf{G}_{\phi}(x)=(x,W^{\phi}_{\lambda,b}(x))\quad
 \text{and}\quad
 \mu_{\phi}=(\mathbf{G}_{\phi})_{*}(\mathcal{L}^{1}|_{[0,1]}).
\]
If \(\phi\) satisfies
\(\nu_{\phi,\mathbf{a}}\ll\mathcal{L}^{1}\) for all \(\mathbf{a}\in\Sigma(b)\) and
\(\sup_{\mathbf{a}\in\Sigma(b)}
 \operatorname*{ess\,sup}_{y\in\mathbb{R}}\left|\frac{\mathrm{d}\nu_{\phi,\mathbf{a}}}{\mathrm{d}\mathcal{L}^{1}}(y)\right|
 \leq M\)
for some \(M>0\), where
\(\nu_{\phi,\mathbf{a}}\)
is defined by \eqref{eq:occupation-measure} and
\(\frac{\mathrm{d}\nu_{\phi,\mathbf{a}}}{\mathrm{d}\mathcal{L}^{1}}\) is the
Radon--Nikodym derivative of \(\nu_{\phi,\mathbf{a}}\) with respect to
\(\mathcal{L}^{1}\), then the following statements hold:

\begin{enumerate}[label=\textup{(\roman*)}]
\item There exists \(C_{\phi}>0\) such that
\begin{equation}\label{eq:criterion-frostman}
 \mu_{\phi}(B(\mathbf{z},r))\leq C_{\phi} r^{2+\log_{b}\lambda}
 \quad(\mathbf{z}\in\mathbb{R}^{2},\ 0<r\leq 1).
\end{equation}
\item \(
 \mathcal{H}^{2+\log_{b}\lambda}(\mathbf{G}_{\phi}([0,1]))>0.
\)

\end{enumerate}
\end{proposition}

\begin{proof}
\textup{(i)} Let
\begin{equation}\label{eq:criterion-constants}
 K_{\phi}=\frac{\lVert\phi'\rVert_{u}}{b\lambda-1}\quad\text{and}\quad
 C_{\phi}=b^{2+\log_{b}\lambda}\max\{1,6M(1+K_{\phi})\}.
\end{equation}

Fix any \(n\in\mathbb{Z}_{+}\).
Since $J_{n}(\Sigma(b))=\{0,\ldots,b^{n}-1\}$, for any
\(p\in\{0,\ldots,b^{n}-1\}\), there exists \(\mathbf{a}^{(n,p)}=(a_{\ell}^{(n,p)})_{\ell\in\mathbb{Z}_{+}}\in\Sigma(b)\)
such that \(J_{n}(\mathbf{a}^{(n,p)})=p\). Then
\[
 \frac{p-J_{k}(\mathbf{a}^{(n,p)})}{b^{k}}
 =\sum_{\ell=k+1}^{n}b^{\ell-k-1}a_{\ell}^{(n,p)}\in\mathbb{Z}
 \quad(1\leq k\leq n).
\]
This, together with the \(\mathbb{Z}\)-periodicity of \(\phi\), implies
that, for any \(x\in[0,1]\),

\[
 \begin{aligned}
 W^{\phi}_{\lambda,b}\left(\frac{p+x}{b^{n}}\right)
 &=\sum_{j=0}^{n-1}\lambda^{j}
 \phi\left(\frac{p+x}{b^{n-j}}\right)
 +\lambda^{n}\sum_{j=0}^{\infty}\lambda^{j} \phi(b^{j}(p+x))\\
 &=\sum_{k=1}^{n}\lambda^{n-k}
 \phi\left(\frac{p+x}{b^{k}}\right)+\lambda^{n} W^{\phi}_{\lambda,b}(x)\\
 &=\sum_{k=1}^{n}\lambda^{n-k}
      \phi\left(\frac{x+J_{k}(\mathbf{a}^{(n,p)})}{b^{k}}\right)
       +\lambda^{n}W^{\phi}_{\lambda,b}(x).
 \end{aligned}
\]

Let
\(
 c_{n,p}=\sum_{k=1}^{n}\lambda^{n-k}
 \phi\left(\frac{J_{k}(\mathbf{a}^{(n,p)})}{b^{k}}\right).
\)
Then
\begin{equation}\label{eq:cell-scaling}
\begin{aligned}
 W^{\phi}_{\lambda,b}\left(\frac{p+x}{b^{n}}\right)
 &=c_{n,p}+\lambda^{n} W^{\phi}_{\lambda,b}(x)
 \\
 &\quad+\lambda^{n}\sum_{k=1}^{n}\lambda^{-k}
 \left[\phi\left(\frac{x+J_{k}(\mathbf{a}^{(n,p)})}{b^{k}}\right)
       -\phi\left(\frac{J_{k}(\mathbf{a}^{(n,p)})}{b^{k}}\right)\right]\\
 &=c_{n,p}+\lambda^{n}(W^{\phi}_{\lambda,b}(x)+R_{\phi,\mathbf{a}^{(n,p)}}^{(n)}(x)),
 \quad x\in[0,1].
\end{aligned}
\end{equation}

For any \(v\in\mathbb{R}\) and \(x\in[0,1]\),
by \eqref{eq:Rtail} and \eqref{eq:criterion-constants},
\[
\begin{aligned}
 &\left|W^{\phi}_{\lambda,b}(x)+R_{\phi,\mathbf{a}^{(n,p)}}(x)-\lambda^{-n}(v-c_{n,p})\right|\\
 &\quad\leq\left|W^{\phi}_{\lambda,b}(x)+R_{\phi,\mathbf{a}^{(n,p)}}^{(n)}(x)
                      -\lambda^{-n}(v-c_{n,p})\right|
           +\lVert R_{\phi,\mathbf{a}^{(n,p)}}-R_{\phi,\mathbf{a}^{(n,p)}}^{(n)}\rVert_{u}\\
 &\quad\leq\left|W^{\phi}_{\lambda,b}(x)+R_{\phi,\mathbf{a}^{(n,p)}}^{(n)}(x)
                      -\lambda^{-n}(v-c_{n,p})\right|
           +K_{\phi}(b\lambda)^{-n},
\end{aligned}
\]
and hence
\[
\begin{aligned}
 &\left\{x\in[0,1]:
 \left|W^{\phi}_{\lambda,b}(x)+R_{\phi,\mathbf{a}^{(n,p)}}^{(n)}(x)
          -\lambda^{-n}(v-c_{n,p})\right|\leq(b\lambda)^{-n}\right\}\\
 &\quad\subseteq\left\{x\in[0,1]:
 \left|W^{\phi}_{\lambda,b}(x)+R_{\phi,\mathbf{a}^{(n,p)}}(x)
          -\lambda^{-n}(v-c_{n,p})\right|\leq(1+K_{\phi})(b\lambda)^{-n}\right\}.
\end{aligned}
\]
Since $\nu_{\phi,\mathbf{a}^{(n,p)}}\ll\mathcal{L}^{1}$,
this, together with \eqref{eq:cell-scaling} with
\(u=\frac{p+x}{b^{n}}\), \eqref{eq:occupation-measure},
and
\(\operatorname*{ess\,sup}_{y\in\mathbb{R}}
\left|\frac{\mathrm{d}\nu_{\phi,\mathbf{a}^{(n,p)}}}{\mathrm{d}\mathcal{L}^{1}}(y)\right|\leq M\),
implies that, for any $n\in\mathbb{Z}_{+}$,
any $p\in\{0,\ldots,b^{n}-1\}$,
and any $v\in\mathbb{R}$,\enlargethispage{\baselineskip}
\begin{equation}\label{eq:cell-strip-bound}
\begin{aligned}
 &\mathcal{L}^{1}\left(\left\{u\in[pb^{-n},(p+1)b^{-n}]:
       |W^{\phi}_{\lambda,b}(u)-v|\leq b^{-n}\right\}\right)\\
 &=b^{-n}\mathcal{L}^{1}\left(\left\{x\in[0,1]:
 \left|W^{\phi}_{\lambda,b}(x)+R_{\phi,\mathbf{a}^{(n,p)}}^{(n)}(x)
       -\lambda^{-n}(v-c_{n,p})\right|\leq(b\lambda)^{-n}\right\}\right)\\
 &\leq b^{-n}\mathcal{L}^{1}\left(\left\{\begin{gathered}x\in[0,1]:\\
 \left|W^{\phi}_{\lambda,b}(x)+R_{\phi,\mathbf{a}^{(n,p)}}(x)
       -\lambda^{-n}(v-c_{n,p})\right|\leq(1+K_{\phi})(b\lambda)^{-n}\end{gathered}\right\}\right)\\
 &=b^{-n}\nu_{\phi,\mathbf{a}^{(n,p)}}(
 [\lambda^{-n}(v-c_{n,p})-(1+K_{\phi})(b\lambda)^{-n},
 \lambda^{-n}(v-c_{n,p})+(1+K_{\phi})(b\lambda)^{-n}])\\
 &=b^{-n}\!\int_{\lambda^{-n}(v-c_{n,p})-(1+K_{\phi})(b\lambda)^{-n}}
            ^{\lambda^{-n}(v-c_{n,p})+(1+K_{\phi})(b\lambda)^{-n}}
       \frac{\mathrm{d}\nu_{\phi,\mathbf{a}^{(n,p)}}}{\mathrm{d}\mathcal{L}^{1}}(y)\,\mathrm{d}y
     \enspace\text{\footnotesize (by the Radon--Nikodym theorem)}\\
 &\leq b^{-n}\cdot2M(1+K_{\phi})(b\lambda)^{-n}
 =2M(1+K_{\phi})b^{-n(2+\log_{b}\lambda)}.
\end{aligned}
\end{equation}

Fix any \(\mathbf{z}=(z_{1},z_{2})\in\mathbb{R}^{2}\) and any \(0<r\leq1\).
To estimate \(\mu_{\phi}(B(\mathbf{z},r))\), we consider the following two cases:

\smallskip
\textbf{Case 1:} \(0<r\leq b^{-1}\).
Choose \(n'\in\mathbb{Z}_{+}\) with \(b^{-(n'+1)}<r\leq b^{-{n'}}\).
Since \(r\leq b^{-{n'}}\) and
\(\lfloor b^{n'} z_{1}\rfloor\leq b^{n'} z_{1}<\lfloor b^{n'} z_{1}\rfloor+1\), we obtain
\[
\begin{aligned}
 (z_{1}-r,z_{1}+r)
 &\subseteq[(\lfloor b^{n'} z_{1}\rfloor-1)b^{-{n'}},
                  (\lfloor b^{n'} z_{1}\rfloor+2)b^{-{n'}}]\\
 &=\bigcup_{p=\lfloor b^{n'} z_{1}\rfloor-1}^{\lfloor b^{n'} z_{1}\rfloor+1}
 [pb^{-{n'}},(p+1)b^{-{n'}}],
\end{aligned}
\]
and thus
\[
\begin{aligned}
 &[0,1]\cap\mathbf{G}_{\phi}^{-1}(B(\mathbf{z},r))
 =\left\{u\in[0,1]:(u-z_{1})^{2}+
          (W^{\phi}_{\lambda,b}(u)-z_{2})^{2}<r^{2}\right\}\\
 &\quad\subseteq\left\{u\in[0,1]\cap(z_{1}-r,z_{1}+r):
          |W^{\phi}_{\lambda,b}(u)-z_{2}|\leq b^{-{n'}}\right\}\quad\text{(by \(r\leq b^{-{n'}}\))}\\
 &\quad\subseteq
 \bigcup_{\substack{p=\lfloor b^{n'} z_{1}\rfloor-1\\0\leq p\leq b^{n'}-1}}
            ^{\lfloor b^{n'} z_{1}\rfloor+1}
 \left\{u\in[pb^{-{n'}},(p+1)b^{-{n'}}]:
          |W^{\phi}_{\lambda,b}(u)-z_{2}|\leq b^{-{n'}}\right\}.
\end{aligned}
\]
This, together with the definition of \(\mu_{\phi}\),
\eqref{eq:cell-strip-bound} with \(n=n'\) and $v=z_{2}$\enlargethispage{\baselineskip}, and \eqref{eq:criterion-constants},
implies that
\begin{align*}
 \mu_{\phi}(B(\mathbf{z},r))
 &=\mathcal{L}^{1}([0,1]\cap\mathbf{G}_{\phi}^{-1}(B(\mathbf{z},r)))\\
 &\leq\sum_{\substack{p=\lfloor b^{n'} z_{1}\rfloor-1\\0\leq p\leq b^{n'}-1}}
            ^{\lfloor b^{n'} z_{1}\rfloor+1}
 \mathcal{L}^{1}\left(\left\{u\in[pb^{-{n'}},(p+1)b^{-{n'}}]:
             |W^{\phi}_{\lambda,b}(u)-z_{2}|\leq b^{-{n'}}\right\}\right)\\
 &\leq3\cdot2M(1+K_{\phi})b^{-{n'}(2+\log_{b}\lambda)}\\
 &\leq6M(1+K_{\phi})b^{2+\log_{b}\lambda}r^{2+\log_{b}\lambda}
       \quad\text{(by }b^{-{n'}}<br\text{ and }2+\log_{b}\lambda>1\text{)}\\
 &\leq C_{\phi} r^{2+\log_{b}\lambda}.
\end{align*}

\smallskip
\textbf{Case 2:} \(b^{-1}<r\leq1\).
Since \(\mu_{\phi}(\mathbb{R}^{2})=1\), \(br>1\), and \(2+\log_{b}\lambda>1\),
it follows from \eqref{eq:criterion-constants} that
\[
 \mu_{\phi}(B(\mathbf{z},r))\leq1
 \leq b^{2+\log_{b}\lambda}r^{2+\log_{b}\lambda}
 \leq C_{\phi} r^{2+\log_{b}\lambda}.
\]

Cases 1 and 2 prove \eqref{eq:criterion-frostman}.

\smallskip
\textup{(ii)} Fix any \(0<\delta\leq\frac{1}{2}\). For any countable $\delta$-cover \(\{U_{j}\}\) of
\(\mathbf{G}_{\phi}([0,1])\), choose \(\mathbf{z}_{j}\in U_{j}\).
Then \(U_{j}\subseteq B(\mathbf{z}_{j},2\operatorname{diam}U_{j})\)
and \(2\operatorname{diam}U_{j}\leq2\delta\leq1\), so
\eqref{eq:criterion-frostman} gives
\[
 1=\mu_{\phi}(\mathbf{G}_{\phi}([0,1]))
 \leq\sum_{j}\mu_{\phi}(B(\mathbf{z}_{j},2\operatorname{diam}U_{j}))
 \leq2^{2+\log_{b}\lambda}C_{\phi}
          \sum_{j}(\operatorname{diam}U_{j})^{2+\log_{b}\lambda}.
\]
Taking the infimum over all such covers and letting \(\delta\to0^{+}\), we obtain
\[
 \mathcal{H}^{2+\log_{b}\lambda}
 (\mathbf{G}_{\phi}([0,1]))
 \geq\frac{1}{2^{2+\log_{b}\lambda}C_{\phi}}>0.\qedhere
\]

\end{proof}

\section{Positive and finite Hausdorff measure}\label{sec:densities}
We first construct the trigonometric polynomials needed for Theorem~\ref{thm:main}. We then apply Proposition~\ref{prop:criterion} by proving that, for Lebesgue-a.e. parameter vector, the associated occupation measures are absolutely continuous with uniformly essentially bounded densities.

\subsection{Two-sided estimates for Weierstrass functions}\label{sec:embedding}

\begin{lemma}\label{lem:embedding}
Let $b\geq 2$ be an integer and $\lambda\in(b^{-1},1)$.
Then there exist \(d\in\mathbb{Z}_{+}\) and \(\mathbb{Z}\)-periodic real-valued
trigonometric polynomials \(p_{1},\ldots,p_{d}:\mathbb{R}\rightarrow\mathbb{R}\)
such that the map
\[
 \boldsymbol{\Phi}(x)=(W^{p_{1}}_{\lambda,b}(x),\ldots,W^{p_{d}}_{\lambda,b}(x))
 ,\quad x\in\mathbb{R},
\]
satisfies, for some \(c,C>0\),
\[
 c\,|x-y|^{-\log_{b}\lambda}\leq \lVert \boldsymbol{\Phi}(x)-\boldsymbol{\Phi}(y)\rVert_{2}
 \leq C\,|x-y|^{-\log_{b}\lambda}
 \quad(x,y\in\mathbb{R},\ |x-y|\leq\tfrac{1}{2}).
\]
\end{lemma}

\begin{proof}
Define \(\chi:\mathbb{R}\to[0,1]\) by
\[
 \chi(x)=
 \begin{cases}
  1,& |x|\leq\frac{1}{8},\\[4pt]
  \dfrac{1}{1+\exp\left(\frac{1}{3-16|x|}
                       -\frac{1}{16|x|-2}\right)},
    & \frac{1}{8}<|x|<\frac{3}{16},\\[8pt]
  0,& |x|\geq\frac{3}{16}.
 \end{cases}
\]
Then \(\chi\in\mathscr{C}^{\infty}(\mathbb{R})\),
$\operatorname{supp}\chi=\left[-\frac{3}{16},\frac{3}{16}\right]$,
and
\[
0<c_{0}:=\int_{\mathbb{R}}\chi(x)\,\mathrm{d}x=
 \int_{-\frac{3}{16}}^{\frac{3}{16}}\chi(x)\,\mathrm{d}x
 \leq\int_{-\frac{3}{16}}^{\frac{3}{16}}1\,\mathrm{d}x
 =\frac{3}{8}<\frac{1}{2}.
\]
For any integer \(A\geq2\), define
\[
 v_{A}(x)=\sum_{j\in\mathbb{Z}}A\cdot \chi(A(x-j))-c_{0}.
\]
The sum is locally finite, so \(v_{A}\in\mathscr{C}^{\infty}(\mathbb{R})\).
Moreover, it can be verified that
\begin{enumerate}[label={\normalfont(V\arabic*)},ref=V\arabic*,leftmargin=*]
\item\label{it:v-periodic}
\(v_{A}(x+1)=v_{A}(x)\) \((x\in\mathbb{R})\);
\item\label{it:v-mean-zero}
\(\displaystyle
 \int_{0}^{1}v_{A}(x)\,\mathrm{d}x
 =\sum_{j\in\mathbb{Z}}\int_{-Aj}^{A(1-j)}\chi(u)\,\mathrm{d}u-c_{0}
 =\int_{\mathbb{R}}\chi(u)\,\mathrm{d}u-c_{0}=0;\)
\item\label{it:v-l1}
\(\displaystyle
 \int_{0}^{1}|v_{A}(x)|\,\mathrm{d}x
 \leq\int_{0}^{1}\left(\sum_{j\in\mathbb{Z}}A\cdot\chi(A(x-j))+c_{0}\right)
       \,\mathrm{d}x=\int_{0}^{1}(v_{A}(x)+2c_{0})\,\mathrm{d}x
 =2c_{0}<1\)
 (by \textup{(\ref{it:v-mean-zero})}).
\end{enumerate}

Define \(\tilde{q}_{A}:\mathbb{R}\to\mathbb{R}\) by
\[
 \tilde{q}_{A}(x)=\int_{0}^{x}v_{A}(u)\,\mathrm{d}u
       -\min_{y\in[0,1]}\int_{0}^{y}v_{A}(u)\,\mathrm{d}u.
\]
Then \(\tilde{q}_{A}\in\mathscr{C}^{\infty}(\mathbb{R})\)
and \(\tilde{q}_{A}'=v_{A}\).
By \textup{(\ref{it:v-periodic})} and
\textup{(\ref{it:v-mean-zero})},
\[
 \tilde{q}_{A}(x+1)-\tilde{q}_{A}(x)
 =\int_{x}^{x+1}v_{A}(u)\,\mathrm{d}u
 =\int_{0}^{1}v_{A}(u)\,\mathrm{d}u=0
 \quad(x\in\mathbb{R}),
\]
i.e., \(\tilde{q}_{A}\) is a
\(\mathbb{Z}\)-periodic function.
Moreover, it can be verified that
\begin{enumerate}[label={\normalfont(Q\arabic*)},ref=Q\arabic*,leftmargin=*]
\item\label{it:q-sup}
Choose \(y_{A}\in[0,1]\) such that
\[
 \int_{0}^{y_{A}}v_{A}(u)\,\mathrm{d}u
 =\min_{y\in[0,1]}\int_{0}^{y}v_{A}(u)\,\mathrm{d}u,
\]
i.e., \(\tilde{q}_{A}(y_{A})=0\).
By the definition of \(\tilde{q}_{A}\) and
\textup{(\ref{it:v-l1})},
\[
 0\leq\tilde{q}_{A}(x)
 =\int_{y_{A}}^{x}v_{A}(u)\,\mathrm{d}u
 \leq\int_{0}^{1}|v_{A}(u)|\,\mathrm{d}u\leq1
 \quad(x\in[0,1]).
\]
Thus, by the \(\mathbb{Z}\)-periodicity of
\(\tilde{q}_{A}\),
\(\lVert\tilde{q}_{A}\rVert_{u}\leq1\).
\item\label{it:q-derivative-lower}
By the definition of \(v_{A}\),
\(\chi\geq0\), and \(c_{0}\leq\frac{1}{2}\),
\[
 \tilde{q}_{A}'(x)=v_{A}(x)\geq-c_{0}\geq-1
 \quad(x\in\mathbb{R}).
\]
\item\label{it:q-derivative-local}
For any \(x\in\mathbb{R}\) with
\(\operatorname{dist}(x,\mathbb{Z})\leq\frac{1}{8A}\),
choose \(j_{0}\in\mathbb{Z}\) such that
\(|x-j_{0}|=\operatorname{dist}(x,\mathbb{Z})\). Then
\[
 |A(x-j_{0})|\leq\frac{1}{8}
 \quad\text{and}\quad |A(x-j)|\geq A\left(1-\frac{1}{8A}\right)=A-\frac{1}{8}>\frac{3}{16}
 \quad(j\in\mathbb{Z}\setminus\{j_{0}\}).
\]
This, together with the definition of \(\chi\), implies that
\[
 \chi\left(A(x-j_{0})\right)=1
 \quad\text{and}\quad
 \chi\left(A(x-j)\right)=0
 \quad(j\in\mathbb{Z}\setminus\{j_{0}\}).
\]
Since \(c_{0}\leq\frac{1}{2}\) and
\(A\geq2\), the definition of \(v_{A}\) yields
\[
 \tilde{q}_{A}^{\prime}(x)
 =v_{A}(x)
 =\sum_{j\in\mathbb{Z}}A\cdot\chi\left(A(x-j)\right)-c_{0}
 =A-c_{0}\geq A-\frac{1}{2}\geq\frac{A}{2}.
\]
\end{enumerate}

Since $\lim_{L\rightarrow\infty}\lambda^{L+1}=0$,
there exists \(L_{0}\in\mathbb{N}\) such that
\begin{equation}\label{eq:Lchoice}
 \frac{2\lambda^{L_{0}+1}}{1-\lambda}\leq \frac{1}{128b}.
\end{equation}
Then fix an integer \(A_{0}\geq2\) such that
\begin{equation}\label{eq:Achoice}
 A_{0}\geq \frac{8(b\lambda)^{L_{0}+1}}{b\lambda-1},
\end{equation}
and set
\[
 c_{1}=\min\left\{
 \frac{A_{0}}{4}\left(\frac{1}{16A_{0}b}\right)^{1+\log_{b}\lambda},
 4\left(\frac{1}{16A_{0}}\right)^{1+\log_{b}\lambda}\right\}>0.
\]
Let \(d=16A_{0}+2\) and define \(q_{1},\ldots,q_{d}:\mathbb{R}\to\mathbb{R}\) by
\begin{equation}\label{eq:auxiliary-q-functions}
 \begin{cases}
 q_{i}(x)=\tilde{q}_{A_{0}}(x-\frac{i}{16A_{0}})
       \quad(1\leq i\leq16A_{0}),\\
 q_{d-1}(x)=\cos(2\pi x)-\lambda\cos(2\pi b x),\\
 q_{d}(x)=\sin(2\pi x)-\lambda\sin(2\pi b x).
 \end{cases}
\end{equation}
Clearly, $q_{1},\ldots,q_{d}$ are real-valued
\(\mathbb{Z}\)-periodic \(\mathscr{C}^{\infty}\)-functions.

With \(C_{b,\lambda}\) as in Lemma~\ref{lem:holder}, choose
\(\varepsilon_{0}>0\) such that
\begin{equation}\label{eq:approximation-epsilon}
 \sqrt{d}\,C_{b,\lambda}\varepsilon_{0}<\frac{c_{1}}{2}.
\end{equation}
For any $1\leq j\leq d$ and any $n\in\mathbb{Z}$, let $\widehat{q_j}(n)$ and $\widehat{q_j'}(n)$ be the $n$-th Fourier coefficients of $q_j$ and $q_j'$, respectively.
For this \(\varepsilon_{0}\), since $q_j$ and $q_j'$ are $\mathbb{Z}$-periodic $\mathscr{C}^{\infty}$-functions for $1\leq j\leq d$, by \cite[Corollary~2.4]{SteinShakarchi03}, there exists $N_0\in\mathbb{N}$ such that the polynomials
\(p_{1},\ldots,p_{d}\) defined by
\[
 p_{j}(x)=\sum_{|n|\leq N_{0}}\widehat{q_j}(n)e^{2\pi inx}
 \quad(x\in\mathbb{R},\ 1\leq j\leq d)
\]
satisfy
\[
 \lVert p_{j}-q_{j}\rVert_{u}
 +\lVert p_{j}'-q_{j}'\rVert_{u}
 \leq\varepsilon_{0}\quad(1\leq j\leq d).
\]
This, together with
\(\operatorname{Lip}(p_{j}-q_{j})\leq\lVert p_{j}'-q_{j}'\rVert_{u}\)
for \(1\leq j\leq d\), implies that
\begin{equation}\label{eq:trigonometric-approximation}
 \lVert p_{j}-q_{j}\rVert_{u}
 +\operatorname{Lip}(p_{j}-q_{j})
 \leq\varepsilon_{0}\quad(1\leq j\leq d).
\end{equation}
Since $q_{1},\ldots,q_{d}$ are real-valued,
\(\widehat{q_j}(-n)=\overline{\widehat{q_j}(n)}\) for all $1\leq j\leq d$ and \(n\in\mathbb{Z}\).
Thus $p_{1},\ldots,p_{d}$ are real-valued trigonometric polynomials.
Define \(\boldsymbol{\Phi}:\mathbb{R}\to\mathbb{R}^{d}\) by
\[
 \boldsymbol{\Phi}(x)=(W^{p_{1}}_{\lambda,b}(x),\ldots,W^{p_{d}}_{\lambda,b}(x)).
\]

For any \(x,y\in\mathbb{R}\) with \(x<y\) and
\(h:=y-x\leq\frac{1}{2}\), to estimate \(\lVert \boldsymbol{\Phi}(x)-\boldsymbol{\Phi}(y)\rVert_{2}\)
from below, we first prove that
\begin{equation}\label{eq:smooth-vector-lower}
 \left(\sum_{j=1}^{d}
       \left|W^{q_{j}}_{\lambda,b}(y)-W^{q_{j}}_{\lambda,b}(x)\right|^{2}\right)^{1/2}
 \geq c_{1} h^{-\log_{b}\lambda}.
\end{equation}
Consider the following two cases:

\smallskip
\textbf{Case 1:} \(0<h<\frac{1}{16A_{0}}\). Let
\(
 k_{0}=\min\left\{n\in\mathbb{N}:b^{n}h\geq\frac{1}{16A_{0}b}\right\}.
\)
If \(k_{0}\geq1\), its minimality gives
\(b^{k_{0}-1}h<\frac{1}{16A_{0}b}\), and hence
\(b^{k_{0}}h<\frac{1}{16A_{0}}\). If \(k_{0}=0\), then
\(b^{k_{0}}h=h<\frac{1}{16A_{0}}\) by assumption. Thus
\begin{equation}\label{eq:chosen-scale-bounds}
 \frac{1}{16A_{0}b}\leq b^{k_{0}}h<\frac{1}{16A_{0}}.
\end{equation}
Choose \(i_{0}\in\{1,\ldots,16A_{0}\}\) such that
\[
\operatorname{dist}\left(\frac{b^{k_{0}}x+b^{k_{0}}y}{2}
                         -\frac{i_{0}}{16A_{0}},\mathbb{Z}\right)
=\min_{1\leq j\leq16A_{0}}
 \operatorname{dist}\left(\frac{b^{k_{0}}x+b^{k_{0}}y}{2}
                         -\frac{j}{16A_{0}},\mathbb{Z}\right).
\]
Then
\begin{equation}\label{eq:chosen-midpoint-distance}
 \begin{aligned}
 &\operatorname{dist}\left(\frac{b^{k_{0}}x+b^{k_{0}}y}{2}
                         -\frac{i_{0}}{16A_{0}},\mathbb{Z}\right)\\
 &\quad=\min_{1\leq j\leq16A_{0}}\min_{m\in\mathbb{Z}}
 \left|\frac{b^{k_{0}}x+b^{k_{0}}y}{2}
       -\frac{j+16A_{0}m}{16A_{0}}\right|\\
 &\quad=\min_{m\in\mathbb{Z}}
 \left|\frac{b^{k_{0}}x+b^{k_{0}}y}{2}-\frac{m}{16A_{0}}\right|
 \quad\text{(by $\bigcup_{j=1}^{16A_{0}}
 \left(\frac{j}{16A_{0}}+\mathbb{Z}\right)
 =\frac{1}{16A_{0}}\mathbb{Z}$)}\\
 &\quad=\frac{1}{16A_{0}}\min_{m\in\mathbb{Z}}
 \left|8A_{0}(b^{k_{0}}x+b^{k_{0}}y)-m\right|\\
 &\quad=\frac{1}{16A_{0}}
 \operatorname{dist}\left(8A_{0}(b^{k_{0}}x+b^{k_{0}}y),\mathbb{Z}\right)\\
 &\quad\leq\frac{1}{32A_{0}}
 \quad\text{(by }\operatorname{dist}(t,\mathbb{Z})\leq\frac{1}{2}
 \text{ for all }t\in\mathbb{R}\text{)}.
 \end{aligned}
\end{equation}

For any \(u\in[b^{k_{0}}x,b^{k_{0}}y]\), we have
\(\left|u-\frac{b^{k_{0}}x+b^{k_{0}}y}{2}\right|\leq\frac{b^{k_{0}}h}{2}\).
By \eqref{eq:chosen-scale-bounds} and \eqref{eq:chosen-midpoint-distance},
\[
 \begin{aligned}
 &\operatorname{dist}\left(u-\frac{i_{0}}{16A_{0}},\mathbb{Z}\right)
 =\min_{m\in\mathbb{Z}}\left|u-\frac{i_{0}}{16A_{0}}-m\right|\\
 &\quad\leq\left|u-\frac{b^{k_{0}}x+b^{k_{0}}y}{2}\right|
 +\min_{m\in\mathbb{Z}}
 \left|\frac{b^{k_{0}}x+b^{k_{0}}y}{2}-\frac{i_{0}}{16A_{0}}-m\right|\\
 &\quad=\left|u-\frac{b^{k_{0}}x+b^{k_{0}}y}{2}\right|
 +\operatorname{dist}\left(\frac{b^{k_{0}}x+b^{k_{0}}y}{2}
                         -\frac{i_{0}}{16A_{0}},\mathbb{Z}\right)\\
 &\quad\leq\frac{b^{k_{0}}h}{2}+\frac{1}{32A_{0}}
 <\frac{1}{32A_{0}}+\frac{1}{32A_{0}}<\frac{1}{8A_{0}}.
 \end{aligned}
\]
Thus, by \textup{(\ref{it:q-derivative-local})} and
\eqref{eq:auxiliary-q-functions}, we obtain
\[
 \begin{aligned}
 &\lambda^{k_{0}}(q_{i_{0}}(b^{k_{0}}y)-q_{i_{0}}(b^{k_{0}}x))
 =\lambda^{k_{0}}\int_{b^{k_{0}}x}^{b^{k_{0}}y}q_{i_{0}}'(u)\,\mathrm{d}u\\
 &\quad=\lambda^{k_{0}}\int_{b^{k_{0}}x}^{b^{k_{0}}y}
 \tilde{q}_{A_{0}}'\left(u-\frac{i_{0}}{16A_{0}}\right)\,\mathrm{d}u\\
 &\quad\geq\lambda^{k_{0}}\int_{b^{k_{0}}x}^{b^{k_{0}}y}\frac{A_{0}}{2}\,\mathrm{d}u
 =\frac{A_{0}}{2}h(b\lambda)^{k_{0}}.
 \end{aligned}
\]
By \textup{(\ref{it:q-derivative-lower})}, \eqref{eq:auxiliary-q-functions}, and \eqref{eq:Achoice},
\[
 \begin{aligned}
 &\sum_{\substack{0\leq n\leq k_{0}+L_{0}\\n\ne k_{0}}}
       \lambda^{n}(q_{i_{0}}(b^{n}y)-q_{i_{0}}(b^{n}x))
 =\sum_{\substack{0\leq n\leq k_{0}+L_{0}\\n\ne k_{0}}}
       \lambda^{n}\int_{b^{n}x}^{b^{n}y}q_{i_{0}}'(u)\,\mathrm{d}u\\
 &\quad=\sum_{\substack{0\leq n\leq k_{0}+L_{0}\\n\ne k_{0}}}
 \lambda^{n}\int_{b^{n}x}^{b^{n}y}
 \tilde{q}_{A_{0}}'\left(u-\frac{i_{0}}{16A_{0}}\right)\,\mathrm{d}u\\
 &\quad\geq-\sum_{\substack{0\leq n\leq k_{0}+L_{0}\\n\ne k_{0}}}(b\lambda)^{n}h
 \geq-\sum_{n=0}^{k_{0}+L_{0}}(b\lambda)^{n}h\\
 &\quad\geq-\frac{h(b\lambda)^{k_{0}+L_{0}+1}}{b\lambda-1}
 \geq-\frac{A_{0}}{8}h(b\lambda)^{k_{0}}.
 \end{aligned}
\]
Also, \textup{(\ref{it:q-sup})}, \eqref{eq:auxiliary-q-functions}, \eqref{eq:Lchoice}, and
\eqref{eq:chosen-scale-bounds} give
\[
 \begin{aligned}
 &\sum_{n=k_{0}+L_{0}+1}^{\infty}\lambda^{n}
       (q_{i_{0}}(b^{n}y)-q_{i_{0}}(b^{n}x))
 \geq-\sum_{n=k_{0}+L_{0}+1}^{\infty}\lambda^{n}
 \left(\left|q_{i_{0}}(b^{n}y)\right|+\left|q_{i_{0}}(b^{n}x)\right|\right)\\
 &\quad=-\sum_{n=k_{0}+L_{0}+1}^{\infty}\lambda^{n}
 \left(\left|\tilde{q}_{A_{0}}\left(b^{n}y-\frac{i_{0}}{16A_{0}}\right)\right|
 +\left|\tilde{q}_{A_{0}}\left(b^{n}x-\frac{i_{0}}{16A_{0}}\right)\right|\right)\\
 &\quad\geq-2\sum_{n=k_{0}+L_{0}+1}^{\infty}\lambda^{n}
 =-\frac{2\lambda^{k_{0}+L_{0}+1}}{1-\lambda}
 \geq-\frac{\lambda^{k_{0}}}{128b}\geq-\frac{A_{0}}{8}h(b\lambda)^{k_{0}}.
 \end{aligned}
\]
Adding the preceding three estimates yields
\[
 \begin{aligned}
 &W^{q_{i_{0}}}_{\lambda,b}(y)-W^{q_{i_{0}}}_{\lambda,b}(x)\\
 &\quad=\lambda^{k_{0}}(q_{i_{0}}(b^{k_{0}}y)-q_{i_{0}}(b^{k_{0}}x))
 +\sum_{\substack{0\leq n\leq k_{0}+L_{0}\\n\neq k_{0}}}
 \lambda^{n}(q_{i_{0}}(b^{n}y)-q_{i_{0}}(b^{n}x))\\
 &\qquad\quad+\sum_{n=k_{0}+L_{0}+1}^{\infty}
 \lambda^{n}(q_{i_{0}}(b^{n}y)-q_{i_{0}}(b^{n}x))\\
 &\quad\geq\left(\frac{A_{0}}{2}-\frac{A_{0}}{8}-\frac{A_{0}}{8}\right)
 h(b\lambda)^{k_{0}}\\
 &\quad=\frac{A_{0}}{4}
 (b^{k_{0}}h)^{1+\log_{b}\lambda}h^{-\log_{b}\lambda}\\
 &\quad\geq\frac{A_{0}}{4}\left(\frac{1}{16A_{0}b}\right)^{1+\log_{b}\lambda}
 h^{-\log_{b}\lambda}
 \quad\text{(by \eqref{eq:chosen-scale-bounds} and }1+\log_{b}\lambda>0\text{)}.
 \end{aligned}
\]
This, together with the choice of \(c_{1}\), implies that
\[
 \left(\sum_{j=1}^{d}
       \left|W^{q_{j}}_{\lambda,b}(y)-W^{q_{j}}_{\lambda,b}(x)\right|^{2}\right)^{1/2}
\geq\left|W^{q_{i_{0}}}_{\lambda,b}(y)-W^{q_{i_{0}}}_{\lambda,b}(x)\right|
\geq c_{1} h^{-\log_{b}\lambda}.
\]

\smallskip
\textbf{Case 2:} \(\frac{1}{16A_{0}}\leq h\leq\frac{1}{2}\).
By the definitions of \(q_{d-1}\) and \(q_{d}\),
\[
 W^{q_{d-1}}_{\lambda,b}(x)
 =\sum_{n=0}^{\infty}\lambda^{n}\cos(2\pi b^{n}x)
   -\sum_{n=1}^{\infty}\lambda^{n}\cos(2\pi b^{n}x)
 =\cos(2\pi x),
\]
and
\[
 W^{q_{d}}_{\lambda,b}(x)
 =\sum_{n=0}^{\infty}\lambda^{n}\sin(2\pi b^{n}x)
   -\sum_{n=1}^{\infty}\lambda^{n}\sin(2\pi b^{n}x)
 =\sin(2\pi x).
\]
Hence, by the choice of \(c_{1}\) and
\(\sin(\pi h)\geq2h\) (\(0\leq h\leq\frac{1}{2}\)),
\[
 \begin{aligned}
 &\left(\sum_{j=1}^{d}
       \left|W^{q_{j}}_{\lambda,b}(y)-W^{q_{j}}_{\lambda,b}(x)\right|^{2}\right)^{1/2}\\
 &\quad\geq\left(
       \left|W^{q_{d-1}}_{\lambda,b}(y)-W^{q_{d-1}}_{\lambda,b}(x)\right|^{2}
       +\left|W^{q_{d}}_{\lambda,b}(y)-W^{q_{d}}_{\lambda,b}(x)\right|^{2}
       \right)^{1/2}\\
 &\quad=((\cos(2\pi y)-\cos(2\pi x))^{2}
       +(\sin(2\pi y)-\sin(2\pi x))^{2})^{1/2}\\
 &\quad=2\sin(\pi h)
 \geq4h
 =4h^{1+\log_{b}\lambda}h^{-\log_{b}\lambda}\\
 &\quad\geq4\left(\frac{1}{16A_{0}}\right)^{1+\log_{b}\lambda}h^{-\log_{b}\lambda}
       \quad\text{(by }h\geq\frac{1}{16A_{0}}\text{ and }1+\log_{b}\lambda>0\text{)}\\
 &\quad\geq c_{1} h^{-\log_{b}\lambda}.
 \end{aligned}
\]

Cases 1 and 2 prove \eqref{eq:smooth-vector-lower}.

\smallskip
 By Lemma~\ref{lem:holder} and
\eqref{eq:trigonometric-approximation},
\[
 \begin{aligned}
 &\left(\sum_{j=1}^{d}
 \left|W^{p_{j}-q_{j}}_{\lambda,b}(x)-W^{p_{j}-q_{j}}_{\lambda,b}(y)\right|^{2}
 \right)^{1/2}\\
 &\quad\leq\left(\sum_{j=1}^{d}
 \left[C_{b,\lambda}\left(\lVert p_{j}-q_{j}\rVert_{u}
       +\operatorname{Lip}(p_{j}-q_{j})\right)
 h^{-\log_{b}\lambda}\right]^{2}\right)^{1/2}\\
 &\quad\leq\sqrt{d}\,C_{b,\lambda}\varepsilon_{0} h^{-\log_{b}\lambda}.
 \end{aligned}
\]
This, together with \eqref{eq:smooth-vector-lower} and
\eqref{eq:approximation-epsilon}, implies that
\[
 \begin{aligned}
 &\lVert \boldsymbol{\Phi}(x)-\boldsymbol{\Phi}(y)\rVert_{2}=\left(\sum_{j=1}^{d}
 \left|W^{p_{j}}_{\lambda,b}(x)-W^{p_{j}}_{\lambda,b}(y)\right|^{2}\right)^{1/2}\\
 &\quad=\left(\sum_{j=1}^{d}
 \left|(W^{q_{j}}_{\lambda,b}(x)
 +W^{p_{j}-q_{j}}_{\lambda,b}(x))-(W^{q_{j}}_{\lambda,b}(y)
 +W^{p_{j}-q_{j}}_{\lambda,b}(y))\right|^{2}
 \right)^{1/2}\\
 &\quad\geq\left(\sum_{j=1}^{d}
 \left|W^{q_{j}}_{\lambda,b}(x)-W^{q_{j}}_{\lambda,b}(y)\right|^{2}\right)^{1/2}
 -\left(\sum_{j=1}^{d}
 \left|W^{p_{j}-q_{j}}_{\lambda,b}(x)-W^{p_{j}-q_{j}}_{\lambda,b}(y)\right|^{2}
 \right)^{1/2}\\
 &\quad\geq(c_{1}-\sqrt{d}\,C_{b,\lambda}\varepsilon_{0})h^{-\log_{b}\lambda}
 \geq\frac{c_{1}}{2}h^{-\log_{b}\lambda}.
 \end{aligned}
\]
Also, Lemma~\ref{lem:holder} gives
\[
 \begin{aligned}
 &\lVert \boldsymbol{\Phi}(x)-\boldsymbol{\Phi}(y)\rVert_{2}
 =\left(\sum_{j=1}^{d}\left|W^{p_{j}}_{\lambda,b}(x)-W^{p_{j}}_{\lambda,b}(y)\right|^{2}\right)^{1/2}\\
 &\quad\leq\left(\sum_{j=1}^{d}\left[C_{b,\lambda}\left(\lVert p_{j}\rVert_{u}+\operatorname{Lip}(p_{j})\right)h^{-\log_{b}\lambda}\right]^{2}\right)^{1/2}\\
 &\quad=C_{b,\lambda}
 \left(\sum_{j=1}^{d}
 \left(\lVert p_{j}\rVert_{u}+\operatorname{Lip}(p_{j})\right)^{2}
 \right)^{1/2}h^{-\log_{b}\lambda}.
 \end{aligned}
\]
Symmetry gives the same estimates for \(x>y\), and the assertion is immediate when \(x=y\).
This proves the lemma with
\[c=\frac{c_{1}}{2}\quad\text{and}\quad C=C_{b,\lambda}
 \left(\sum_{j=1}^{d}
 \left(\lVert p_{j}\rVert_{u}+\operatorname{Lip}(p_{j})\right)^{2}
 \right)^{1/2}.\qedhere\]
\end{proof}

\subsection{\texorpdfstring{Proof of Theorem~\ref{thm:main}}{Proof of Theorem B}}\label{subsec:proof-main}
\begin{proof}[Proof of Theorem~\ref{thm:main}]
Take \(p_{1},\ldots,p_{d}\), \(\boldsymbol{\Phi}\), and
\(c>0\) as in Lemma~\ref{lem:embedding}.

For any \(\mathbf{t}=(t_{1},\ldots,t_{d})\in\mathbb{R}^{d}\), let \(\phi_{\mathbf{t}}=\sum_{j=1}^{d} t_{j}p_{j}\).
For any \(\mathbf{a}\in\Sigma(b)\), let
\(R_{p_{j},\mathbf{a}}\) be given by \eqref{eq:Rdef} with
\(\phi=p_{j}\), \(1\leq j\leq d\), and define
\(\mathbf{R}_{\mathbf{a}},\boldsymbol{\Psi}_{\mathbf{a}}:[0,1]\rightarrow\mathbb{R}^{d}\) by
\[
 \mathbf{R}_{\mathbf{a}}(x)=(R_{p_{1},\mathbf{a}}(x),\ldots,R_{p_{d},
 \mathbf{a}}(x))\quad\text{and}\quad
 \boldsymbol{\Psi}_{\mathbf{a}}(x)=\boldsymbol{\Phi}(x)+\mathbf{R}_{\mathbf{a}}(x).
\]
By \eqref{eq:general-series} and
\eqref{eq:Rdef}, for any \(x\in[0,1]\),
\[
 W^{\phi_{\mathbf{t}}}_{\lambda,b}(x)+R_{\phi_{\mathbf{t}},\mathbf{a}}(x)
 =\sum_{j=1}^{d} t_{j}\left(W^{p_{j}}_{\lambda,b}(x)+R_{p_{j},\mathbf{a}}(x)\right)
 =\langle\mathbf{t},\boldsymbol{\Psi}_{\mathbf{a}}(x)\rangle.
\]
Hence, by the definition of \(\nu_{\phi_{\mathbf{t}},\mathbf{a}}\),
\begin{equation}\label{eq:parameter-measure}
 \nu_{\phi_{\mathbf{t}},\mathbf{a}}=(W^{\phi_{\mathbf{t}}}_{\lambda,b}+R_{\phi_{\mathbf{t}},\mathbf{a}})_{*}(\mathcal{L}^{1}|_{[0,1]})
 =(\langle\mathbf{t},\boldsymbol{\Psi}_{\mathbf{a}}\rangle)_{*}(\mathcal{L}^{1}|_{[0,1]}).
\end{equation}

To apply Proposition~\ref{prop:criterion}, we first prove that there
exists \(\mathscr{N}\subseteq\mathbb{R}^{d}\) with \(\mathcal{L}^{d}(\mathscr{N})=0\)
such that, for any \(\mathbf{t}\in\mathbb{R}^{d}\setminus\mathscr{N}\), there exists \(M_{\mathbf{t}}>0\)
such that
\begin{equation}\label{eq:uniform-density}
 \nu_{\phi_{\mathbf{t}},\mathbf{a}}\ll\mathcal{L}^{1}\quad(\mathbf{a}\in\Sigma(b))
 \quad\text{and}\quad\sup_{\mathbf{a}\in\Sigma(b)}
 {\displaystyle\operatorname*{ess\,sup}_{y\in\mathbb{R}}\left|\frac{\mathrm{d}\nu_{\phi_{\mathbf{t}},\mathbf{a}}}{\mathrm{d}\mathcal{L}^{1}}(y)\right|}
 \leq M_{\mathbf{t}}.
\end{equation}

Set
\(K_{0}=\frac{2b\lambda}{b\lambda-1}
       \left(\sum_{j=1}^{d}\lVert p_{j}'\rVert_{u}^{2}\right)^{1/2}<\infty.\)
By \eqref{eq:Rlip} and \(b\lambda>b^{3/4}>1\), for any \(\mathbf{a}\in\Sigma(b)\) and any \(x,y\in[0,1]\),
\[
 \begin{aligned}
 \lVert \mathbf{R}_{\mathbf{a}}(x)-\mathbf{R}_{\mathbf{a}}(y)\rVert_{2}^{2}
 &=\sum_{j=1}^{d}|R_{p_{j},\mathbf{a}}(x)-R_{p_{j},\mathbf{a}}(y)|^{2}\\
 &\leq\sum_{j=1}^{d}\left(\frac{\lVert p_{j}'\rVert_{u}}{b\lambda-1}|x-y|\right)^{2}\\
 &\leq K_{0}^{2}|x-y|^{2},
 \end{aligned}
\]
implying that
\begin{equation}\label{eq:vector-lipschitz}
 \operatorname{Lip}(\mathbf{R}_{\mathbf{a}})\leq K_{0}\quad(\mathbf{a}\in\Sigma(b)).
\end{equation}
For any \(m\in\mathbb{N}\) and any \(\mathbf{a},\mathbf{a}'\in\Sigma(b)\) satisfying
\(a_{j}=a_{j}'\) for \(1\leq j\leq m\), by \eqref{eq:Rprefix},
\begin{equation}\label{eq:vector-tail}
\begin{aligned}
 \lVert \mathbf{R}_{\mathbf{a}}-\mathbf{R}_{\mathbf{a}'}\rVert_{u}
 &\leq\left(\sum_{j=1}^{d}
             \lVert R_{p_{j},\mathbf{a}}-R_{p_{j},\mathbf{a}'}\rVert_{u}^{2}\right)^{1/2}\\
 &\leq\left(\sum_{j=1}^{d}\left[\frac{2\lVert p_{j}'\rVert_{u}}{b\lambda-1}(b\lambda)^{-m}\right]^{2}\right)^{1/2}\\
 &=K_{0}(b\lambda)^{-(m+1)}.
\end{aligned}
\end{equation}

Since \(1+\log_{b}\lambda>0\)
(by \(\lambda>b^{-1/4}\)), there exists
\(\eta_{0}\in(0,\frac{1}{2})\) such that
\(K_{0}\eta_{0}^{1+\log_{b}\lambda}\leq\frac{c}{2}\).
For any $\mathbf{a},\mathbf{a}'\in\Sigma(b)$ and any $0\leq \theta\leq 1$, put
$\mathbf{R}_{\theta}^{(\mathbf{a},\mathbf{a}')}=(1-\theta)\mathbf{R}_{\mathbf{a}'}+\theta \mathbf{R}_{\mathbf{a}}$.
By~\eqref{eq:vector-lipschitz},

\[
 \operatorname{Lip}(\mathbf{R}_{\theta}^{(\mathbf{a},\mathbf{a}')})
 \leq(1-\theta)\operatorname{Lip}(\mathbf{R}_{\mathbf{a}'})+\theta\operatorname{Lip}(\mathbf{R}_{\mathbf{a}})
 \leq(1-\theta)K_{0}+\theta K_{0}=K_{0}.
\]
This, together with Lemma~\ref{lem:embedding},
implies that, for any \(x,y\in[0,1]\) with
\(0<|x-y|\leq\eta_{0}<\frac{1}{2}\),
\begin{equation}\label{eq:local-trans}
 \begin{aligned}
 &\lVert \boldsymbol{\Phi}(x)+\mathbf{R}_{\theta}^{(\mathbf{a},\mathbf{a}')}(x)-\boldsymbol{\Phi}(y)-\mathbf{R}_{\theta}^{(\mathbf{a},\mathbf{a}')}(y)\rVert_{2}\\
 &\quad\geq\lVert \boldsymbol{\Phi}(x)-\boldsymbol{\Phi}(y)\rVert_{2}-\lVert \mathbf{R}_{\theta}^{(\mathbf{a},\mathbf{a}')}(x)-\mathbf{R}_{\theta}^{(\mathbf{a},\mathbf{a}')}(y)\rVert_{2}\\
 &\quad\geq c|x-y|^{-\log_{b}\lambda}-K_{0}|x-y|\\
 &\quad=|x-y|^{-\log_{b}\lambda}
          (c-K_{0}|x-y|^{1+\log_{b}\lambda})\\
 &\quad\geq|x-y|^{-\log_{b}\lambda}(c-K_{0}\eta_{0}^{1+\log_{b}\lambda})\\
 &\quad\geq \frac{c}{2}|x-y|^{-\log_{b}\lambda}.
 \end{aligned}
\end{equation}
Clearly, this holds when \(x=y\).
Fix an integer \(\ell_{0}\geq\eta_{0}^{-1}\) and let
\(I_{j}=\left[\frac{j-1}{\ell_{0}},\frac{j}{\ell_{0}}\right]\), \(1\leq j\leq\ell_{0}\).
For any \(q\in\mathbb{Z}_{+}\), choose a nonnegative
\(\psi_{q}\in\mathscr{C}_{c}^{\infty}(\mathbb{R}^{d})\) with
\(\psi_{q}=1\) on \(B(\mathbf{0},q)\).

For any \(I\in\{I_{1},\ldots,I_{\ell_{0}}\}\),
\(\mathbf{a}\in\Sigma(b)\), \(\mathbf{t}\in\mathbb{R}^{d}\), and
\(\xi\in\mathbb{R}\), define
\begin{equation}\label{eq:interval-fourier-transform}
 F(\xi;\mathbf{a},I,\mathbf{t})=\int_{I}e^{-2\pi i\xi \langle\mathbf{t},\boldsymbol{\Psi}_{\mathbf{a}}(x)\rangle}\,\mathrm{d}x.
\end{equation}

Since \(\boldsymbol{\Psi}_{\mathbf{a}}\) is continuous, the occupation measure
\((\langle\mathbf{t},\boldsymbol{\Psi}_{\mathbf{a}}\rangle)_{*}
(\mathcal{L}^{1}|_I)\) is a finite Borel measure of total mass \(|I|\).
By the integral formula for a pushforward measure, we have
\[
 F(\xi;\mathbf{a},I,\mathbf{t})
 =\int_{\mathbb{R}}e^{-2\pi i\xi y}\,
 \mathrm{d}[(\langle\mathbf{t},\boldsymbol{\Psi}_{\mathbf{a}}\rangle)_{*}
 (\mathcal{L}^{1}|_I)](y)
 \quad(\xi\in\mathbb{R}),
\]
i.e., \(F(\cdot;\mathbf{a},I,\mathbf{t})\) is the Fourier transform of this
occupation measure.

\begin{mainclaim}\label{claim:parameter-averages}
For any \(q\in\mathbb{Z}_{+}\), there exists \(C^{\ast}>0\) such that, for any
\(I\in\{I_{1},\ldots,I_{\ell_{0}}\}\) and any \(\mathbf{a},\mathbf{a}'\in\Sigma(b)\),
\begin{equation}\label{eq:base-average}
 \int_{\mathbb{R}^{d}}\psi_{q}(\mathbf{t})
 \lVert F(\cdot;\mathbf{a},I,\mathbf{t})\rVert_{L^{1}(\mathbb{R})}^{2}
 \,\mathrm{d}\mathbf{t}\leq C^{\ast},
\end{equation}
and
\begin{equation}\label{eq:increment-average}
 \int_{\mathbb{R}^{d}}\psi_{q}(\mathbf{t})
 \lVert F(\cdot;\mathbf{a},I,\mathbf{t})-F(\cdot;\mathbf{a}',I,\mathbf{t})\rVert_{L^{1}(\mathbb{R})}^{2}
 \,\mathrm{d}\mathbf{t}
 \leq C^{\ast}\lVert \mathbf{R}_{\mathbf{a}}-\mathbf{R}_{\mathbf{a}'}\rVert_{u}^{2}.
\end{equation}
\end{mainclaim}

\begin{proof}[Proof of Claim~\ref{claim:parameter-averages}]
Choose an integer \(N_{0}>-\frac{1}{\log_{b}\lambda}\) (i.e., \(N_{0}\log_{b}\lambda<-1\)). Fix $q\in\mathbb{Z}_{+}$ and let
\(
 \mathscr{F}_{q}=\{\psi_{q}\}\cup\{t_{j}t_{l}\psi_{q}:1\leq j,l\leq d\}.
\)
Take
\[
 \begin{aligned}
 C_{q}&=2^{N_{0}}\max_{h\in\mathscr{F}_{q}}
 \left\{\lVert h\rVert_{L^{1}(\mathbb {R}^{d})}+
 \frac{d^{N_{0}/2}}{(2\pi)^{N_{0}}}
 \max_{1\leq r\leq d}\left\lVert\frac{\partial^{N_{0}}h}{\partial t_{r}^{N_{0}}}\right\rVert_{L^{1}(\mathbb {R}^{d})}\right\},\\
 D_{q}&=C_{q}\max\left\{1,\frac{2}{c}\right\}^{N_{0}}
 2^{-1/(\log_{b}\lambda)}
 \max\left\{\frac{1}{\ell_{0}^{2}},\frac{2}{\ell_{0}}
 \left(1+\frac{1}{-N_{0}\log_{b}\lambda-1}\right)\right\},\\
 C^{\ast}&=\frac{16\pi^{2}d^{2}D_{q}}
 {\left(2+\frac{1}{2\log_{b}\lambda}\right)^{2}}.
 \end{aligned}
\]
These constants are finite and positive since
\(\mathscr{F}_{q}\) is a finite subset of \(\mathscr {C}_{c}^{\infty}(\mathbb {R}^{d})\),
\(N_{0}\log_{b}\lambda<-1\), and
\(1+\frac{1}{2\log_{b}\lambda}<-1\)
(by \(\lambda>b^{-1/4}\)).
For any \(I\in\{I_{1},\ldots,I_{\ell_{0}}\}\), we verify
\eqref{eq:base-average} and \eqref{eq:increment-average}
with this constant \(C^{\ast}\) in the following four steps:

\textbf{Step 1:} For any \(h\in\mathscr {F}_{q}\) and any
\(\boldsymbol{\zeta}\in\mathbb {R}^{d}\),
\begin{equation}\label{eq:parameter-fourier-decay}
 \left|\int_{\mathbb {R}^{d}}h(\mathbf{t})e^{-2\pi i\langle\mathbf{t},\boldsymbol{\zeta}\rangle}\,\mathrm{d}\mathbf{t}\right|
 \leq C_{q}(1+\lVert \boldsymbol{\zeta}\rVert_{2})^{-N_{0}}.
\end{equation}

For any \(h\in\mathscr {F}_{q}\) and any
\(\boldsymbol{\zeta}=(\zeta_{1},\ldots,\zeta_{d})\in\mathbb {R}^{d}\), consider the following two cases:

\textbf{Case 1.1:} \(\lVert \boldsymbol{\zeta}\rVert_{2}\geq1\).
There exists \(r(\boldsymbol{\zeta})\in\{1,\ldots,d\}\) such that
\(|\zeta_{r(\boldsymbol{\zeta})}|=\max_{1\leq r\leq d}|\zeta_{r}|\geq\frac{\lVert \boldsymbol{\zeta}\rVert_{2}}{\sqrt {d}}\).
Since \(h\) has compact support,
integration by parts \(N_{0}\) times with respect to \(t_{r(\boldsymbol{\zeta})}\)
and the definition of \(C_{q}\) give
\begin{align*}
 \left|\int_{\mathbb{R}^{d}}h(\mathbf{t})e^{-2\pi i\langle\mathbf{t},\boldsymbol{\zeta}\rangle}\,\mathrm{d}\mathbf{t}\right|
 &=\frac{1}{(2\pi|\zeta_{r(\boldsymbol{\zeta})}|)^{N_{0}}}
   \left|\int_{\mathbb{R}^{d}}\frac{\partial^{N_{0}}h}{\partial t_{r(\boldsymbol{\zeta})}^{N_{0}}}(\mathbf{t})e^{-2\pi i\langle\mathbf{t},\boldsymbol{\zeta}\rangle}\,\mathrm{d}\mathbf{t}\right|\\
 &\leq\frac{1}{(2\pi|\zeta_{r(\boldsymbol{\zeta})}|)^{N_{0}}}
   \int_{\mathbb{R}^{d}}\left|\frac{\partial^{N_{0}}h}{\partial t_{r(\boldsymbol{\zeta})}^{N_{0}}}(\mathbf{t})\right|\,\mathrm{d}\mathbf{t}\\
 &=\frac{1}{(2\pi|\zeta_{r(\boldsymbol{\zeta})}|)^{N_{0}}}
   \left\lVert\frac{\partial^{N_{0}}h}{\partial t_{r(\boldsymbol{\zeta})}^{N_{0}}}\right\rVert_{L^{1}(\mathbb{R}^{d})}\\
 &\leq\frac{d^{N_{0}/2}}{(2\pi\lVert \boldsymbol{\zeta}\rVert_{2})^{N_{0}}}
       \max_{1\leq r\leq d}\left\lVert\frac{\partial^{N_{0}}h}{\partial t_{r}^{N_{0}}}\right\rVert_{L^{1}(\mathbb{R}^{d})}\\
 &\leq C_{q}(2\lVert\boldsymbol{\zeta}\rVert_{2})^{-N_{0}}.
\end{align*}

\textbf{Case 1.2:} \(\lVert \boldsymbol{\zeta}\rVert_{2}<1\).
By the definition of \(C_{q}\),
\[
 \left|\int_{\mathbb{R}^{d}}h(\mathbf{t})e^{-2\pi i\langle\mathbf{t},\boldsymbol{\zeta}\rangle}\,\mathrm{d}\mathbf{t}\right|
 \leq\int_{\mathbb{R}^{d}}|h(\mathbf{t})|\,\mathrm{d}\mathbf{t}
 =\lVert h\rVert_{L^{1}(\mathbb{R}^{d})}\leq C_{q}2^{-N_{0}}.
\]

Combining Cases 1.1 and 1.2 and using \(1+\lVert \boldsymbol{\zeta}\rVert_{2}\leq2\lVert \boldsymbol{\zeta}\rVert_{2}\) when \(\lVert \boldsymbol{\zeta}\rVert_{2}\geq1\)
and \(1+\lVert \boldsymbol{\zeta}\rVert_{2}\leq2\) when \(\lVert \boldsymbol{\zeta}\rVert_{2}<1\), we obtain
\eqref{eq:parameter-fourier-decay}.

\textbf{Step 2:} For any \(\mathbf{a}\in\Sigma(b)\) and any
\(\xi\in\mathbb {R}\),
\begin{equation}\label{eq:kernel-bound}
 \int_{\mathbb {R}^{d}}\psi_{q}(\mathbf{t})|F(\xi;\mathbf{a},I,\mathbf{t})|^{2}\,\mathrm{d}\mathbf{t}
 \leq D_{q}(1+|\xi|)^{1/(\log_{b}\lambda)}.
\end{equation}

For any \(\xi\in\mathbb {R}\), consider the following two cases:

\textbf{Case 2.1:} \(|\xi|\geq1\).
Splitting the integral at \(1\) and using \(N_{0}\log_{b}\lambda<-1\), we obtain
\begin{align*}
 &\int_{0}^{\infty}(1+u^{-\log_{b}\lambda})^{-N_{0}}\,\mathrm{d}u\\
 &\quad=\int_{0}^{1}(1+u^{-\log_{b}\lambda})^{-N_{0}}\,\mathrm{d}u
       +\int_{1}^{\infty}(1+u^{-\log_{b}\lambda})^{-N_{0}}\,\mathrm{d}u\\
 &\quad\leq\int_{0}^{1} 1\,\mathrm{d}u
       +\int_{1}^{\infty} u^{N_{0}\log_{b}\lambda}\,\mathrm{d}u
 =1+\frac{1}{-N_{0}\log_{b}\lambda-1}<\infty,
\end{align*}
implying that
\begin{equation}\label{eq:parameter-kernel-integral}
\begin{aligned}
 &\int_{I}\int_{I}(1+|\xi|\cdot|x-y|^{-\log_{b}\lambda})^{-N_{0}}\,\mathrm{d}x\,\mathrm{d}y\\
 &\quad=2\int_{0}^{|I|}(|I|-h)(1+|\xi|h^{-\log_{b}\lambda})^{-N_{0}}\,\mathrm{d}h\\
 &\quad\leq2\int_{0}^{|I|}|I|(1+|\xi|h^{-\log_{b}\lambda})^{-N_{0}}\,\mathrm{d}h\\
 &\quad=2|I|\cdot|\xi|^{1/(\log_{b}\lambda)}
 \int_{0}^{|I|\cdot|\xi|^{-1/(\log_{b}\lambda)}}
              (1+u^{-\log_{b}\lambda})^{-N_{0}}\,\mathrm{d}u
 \quad(\text{by }u=|\xi|^{-1/(\log_{b}\lambda)}h)\\
 &\quad\leq\frac{2}{\ell_{0}}\,|\xi|^{1/(\log_{b}\lambda)}\left(1+\frac{1}{-N_{0}\log_{b}\lambda-1}\right)
 \quad (\text{by $|I|=\frac{1}{\ell_{0}}$}).
\end{aligned}
\end{equation}

\textbf{Case 2.2:} \(|\xi|<1\). Since the integrand is at most \(1\)
and $|I|=\frac{1}{\ell_{0}}$, we have
\[
 \int_{I}\int_{I}(1+|\xi|\cdot|x-y|^{-\log_{b}\lambda})^{-N_{0}}\,\mathrm{d}x\,\mathrm{d}y
 \leq\int_{I}\int_{I} 1\,\mathrm{d}x\,\mathrm{d}y=|I|^{2}
 =\frac{1}{\ell_{0}^{2}}.
\]

Since $1+|\xi|\leq 2\max\{1,|\xi|\}$ and
$\log_{b}\lambda<0$, we have
\[
 (\max\{1,|\xi|\})^{1/(\log_{b}\lambda)}
 \leq 2^{-1/(\log_{b}\lambda)}
 (1+|\xi|)^{1/(\log_{b}\lambda)}
 \quad(\xi\in\mathbb{R}).
\]
Combining Cases 2.1 and 2.2 and using
this inequality
and the definition of \(D_{q}\), we obtain
\begin{equation}\label{eq:uniform-parameter-kernel}
 \int_{I}\int_{I} C_{q}\max\left\{1,\frac{2}{c}\right\}^{N_{0}}
 (1+|\xi|\cdot|x-y|^{-\log_{b}\lambda})^{-N_{0}}\,\mathrm{d}x\,\mathrm{d}y
 \leq D_{q}(1+|\xi|)^{1/(\log_{b}\lambda)}
 \;(\xi\in\mathbb {R}).
\end{equation}

For any \(\mathbf{a}\in\Sigma(b)\) and any \(x,y\in I\), we have
\(|x-y|\leq|I|=\frac{1}{\ell_{0}}\leq\eta_{0}\).
Taking \(\theta=1\) in \eqref{eq:local-trans} and using
\(\boldsymbol{\Psi}_{\mathbf{a}}=\boldsymbol{\Phi}+\mathbf{R}_{\mathbf{a}}\), we obtain
\begin{equation}\label{eq:psi-lower-bound}
 \lVert \boldsymbol{\Psi}_{\mathbf{a}}(x)
 -\boldsymbol{\Psi}_{\mathbf{a}}(y)\rVert_{2}\geq\frac{c}{2}|x-y|^{-\log_{b}\lambda}.
\end{equation}
We also have
\begin{equation}\label{eq:kernel-comparison}
 1+\frac{c}{2}|\xi|\cdot|x-y|^{-\log_{b}\lambda}
 \geq\min\left\{1,\frac{c}{2}\right\}
 \left(1+|\xi|\cdot|x-y|^{-\log_{b}\lambda}\right).
\end{equation}
Estimates \eqref{eq:uniform-parameter-kernel}, \eqref{eq:psi-lower-bound}, and \eqref{eq:kernel-comparison}, together with
\eqref{eq:interval-fourier-transform}, Fubini's Theorem (\cite[Theorem~2.37~(b)]{Folland99}),
and \eqref{eq:parameter-fourier-decay} with \(h=\psi_{q}\in\mathscr{F}_{q}\) and
\(\boldsymbol{\zeta}=\xi(\boldsymbol{\Psi}_{\mathbf{a}}(x)-\boldsymbol{\Psi}_{\mathbf{a}}(y))\), imply~that

\begin{align*}
 &\int_{\mathbb{R}^{d}}\psi_{q}(\mathbf{t})|F(\xi;\mathbf{a},I,\mathbf{t})|^{2}\,\mathrm{d}\mathbf{t}\\
 &\quad=\int_{\mathbb {R}^{d}}\psi_{q}(\mathbf{t})
 \left|\int_{I} e^{-2\pi i\xi \langle\mathbf{t},\boldsymbol{\Psi}_{\mathbf{a}}(x)\rangle}\,\mathrm{d}x\right|^{2}\,\mathrm{d}\mathbf{t}\\
 &\quad=\int_{\mathbb {R}^{d}}\psi_{q}(\mathbf{t})
 \left(\int_{I} e^{-2\pi i\xi \langle\mathbf{t},\boldsymbol{\Psi}_{\mathbf{a}}(x)\rangle}\,\mathrm{d}x\right)
 \left(\int_{I} e^{2\pi i\xi \langle\mathbf{t},\boldsymbol{\Psi}_{\mathbf{a}}(y)\rangle}\,\mathrm{d}y\right)\,\mathrm{d}\mathbf{t}\\
 &\quad=\int_{I}\int_{I}\int_{\mathbb{R}^{d}}\psi_{q}(\mathbf{t})
 e^{-2\pi i\xi \langle\mathbf{t},\boldsymbol{\Psi}_{\mathbf{a}}(x)-\boldsymbol{\Psi}_{\mathbf{a}}(y)\rangle}\,\mathrm{d}\mathbf{t}\,\mathrm{d}x\,\mathrm{d}y
 \quad\text{(by Fubini's Theorem)}\\
 &\quad\leq\int_{I}\int_{I} C_{q}(1+|\xi|\cdot\lVert \boldsymbol{\Psi}_{\mathbf{a}}(x)-\boldsymbol{\Psi}_{\mathbf{a}}(y)\rVert_{2})^{-N_{0}}\,\mathrm{d}x\,\mathrm{d}y
 \quad\text{(by \eqref{eq:parameter-fourier-decay})}\\
 &\quad\leq\int_{I}\int_{I} C_{q}
 \left(1+\frac{c}{2}|\xi|\cdot|x-y|^{-\log_{b}\lambda}\right)^{-N_{0}}\,\mathrm{d}x\,\mathrm{d}y
 \quad\text{(by \eqref{eq:psi-lower-bound})}\\
 &\quad\leq\int_{I}\int_{I} C_{q}\max\left\{1,\frac{2}{c}\right\}^{N_{0}}
       (1+|\xi|\cdot|x-y|^{-\log_{b}\lambda})^{-N_{0}}\,\mathrm{d}x\,\mathrm{d}y
 \quad\text{(by \eqref{eq:kernel-comparison})}\\
 &\quad\leq D_{q}(1+|\xi|)^{1/(\log_{b}\lambda)}\quad\text{(by \eqref{eq:uniform-parameter-kernel})}.
\end{align*}

\textbf{Step 3:} For any \(\mathbf{a},\mathbf{a}'\in\Sigma(b)\) and any
\(\xi\in\mathbb {R}\),
\begin{equation}\label{eq:difference-kernel}
 \int_{\mathbb {R}^{d}}\psi_{q}(\mathbf{t})|F(\xi;\mathbf{a},I,\mathbf{t})-F(\xi;\mathbf{a}',I,\mathbf{t})|^{2}\,\mathrm{d}\mathbf{t}
 \leq4\pi^{2}d^{2}D_{q}\lVert \mathbf{R}_{\mathbf{a}}-\mathbf{R}_{\mathbf{a}'}\rVert_{u}^{2}
 \xi^{2}(1+|\xi|)^{1/(\log_{b}\lambda)}.
\end{equation}

For any \(\mathbf{a},\mathbf{a}'\in\Sigma(b)\), put
\[
 \boldsymbol{\Psi}_{\theta}^{(\mathbf{a},\mathbf{a}')}=\boldsymbol{\Phi}+\mathbf{R}_{\theta}^{(\mathbf{a},\mathbf{a}')}
 =\boldsymbol{\Phi}+(1-\theta)\mathbf{R}_{\mathbf{a}'}+\theta \mathbf{R}_{\mathbf{a}}
 \quad(0\leq\theta\leq1).
\]
Then
\[
 \begin{gathered}
 \boldsymbol{\Psi}_{0}^{(\mathbf{a},\mathbf{a}')}=\boldsymbol{\Psi}_{\mathbf{a}'},\quad
 \boldsymbol{\Psi}_{1}^{(\mathbf{a},\mathbf{a}')}=\boldsymbol{\Psi}_{\mathbf{a}},\\
 \text{and}\quad
 \frac{\partial}{\partial\theta}\boldsymbol{\Psi}_{\theta}^{(\mathbf{a},\mathbf{a}')}(x)
 =\mathbf{R}_{\mathbf{a}}(x)-\mathbf{R}_{\mathbf{a}'}(x)\quad(x\in [0,1]).
 \end{gathered}
\]
For any \(\mathbf{t}\in\mathbb {R}^{d}\), any \(\xi\in\mathbb {R}\), and any \(x\in I\),
by the chain rule, we have
\[
 \frac{\partial}{\partial\theta}
 e^{-2\pi i\xi \langle\mathbf{t},\boldsymbol{\Psi}_{\theta}^{(\mathbf{a},\mathbf{a}')}(x)\rangle}
 =-2\pi i\xi\langle\mathbf{t},\mathbf{R}_{\mathbf{a}}(x)-\mathbf{R}_{\mathbf{a}'}(x)\rangle
 e^{-2\pi i\xi \langle\mathbf{t},\boldsymbol{\Psi}_{\theta}^{(\mathbf{a},\mathbf{a}')}(x)\rangle}.
\]
This, together with \eqref{eq:interval-fourier-transform}
and Fubini's Theorem (\cite[Theorem~2.37~(b)]{Folland99}), implies that
\begin{align*}
 &F(\xi;\mathbf{a},I,\mathbf{t})-F(\xi;\mathbf{a}',I,\mathbf{t})\\
 &\quad=\int_{I}\left(
 e^{-2\pi i\xi \langle\mathbf{t},\boldsymbol{\Psi}_{1}^{(\mathbf{a},\mathbf{a}')}(x)\rangle}
 -e^{-2\pi i\xi \langle\mathbf{t},\boldsymbol{\Psi}_{0}^{(\mathbf{a},\mathbf{a}')}(x)\rangle}
 \right)\,\mathrm{d}x\\
 &\quad=\int_{I}\int_{0}^{1}
 \frac{\partial}{\partial\theta}
 e^{-2\pi i\xi \langle\mathbf{t},\boldsymbol{\Psi}_{\theta}^{(\mathbf{a},\mathbf{a}')}(x)\rangle}
 \,\mathrm{d}\theta\,\mathrm{d}x\\
 &\quad=-2\pi i\xi\int_{0}^{1}\int_{I}\langle\mathbf{t},\mathbf{R}_{\mathbf{a}}(x)-\mathbf{R}_{\mathbf{a}'}(x)\rangle
 e^{-2\pi i\xi \langle\mathbf{t},\boldsymbol{\Psi}_{\theta}^{(\mathbf{a},\mathbf{a}')}(x)\rangle}
 \,\mathrm{d}x\,\mathrm{d}\theta,
\end{align*}
and thus, by the Cauchy--Schwarz inequality,
\begin{equation}\label{eq:fourier-difference-cs}
 \begin{aligned}
 &|F(\xi;\mathbf{a},I,\mathbf{t})-F(\xi;\mathbf{a}',I,\mathbf{t})|^{2}\\
 &\quad=4\pi^{2}\xi^{2}
 \left|\int_{0}^{1}\left(\int_{I}\langle\mathbf{t},\mathbf{R}_{\mathbf{a}}(x)-\mathbf{R}_{\mathbf{a}'}(x)\rangle
 e^{-2\pi i\xi \langle\mathbf{t},\boldsymbol{\Psi}_{\theta}^{(\mathbf{a},\mathbf{a}')}(x)\rangle}\,\mathrm{d}x\right)
 \,\mathrm{d}\theta\right|^{2}\\
 &\quad\leq4\pi^{2}\xi^{2}\left(\int_{0}^{1} 1^{2}\,\mathrm{d}\theta\right)
 \int_{0}^{1}\left|\int_{I}\langle\mathbf{t},\mathbf{R}_{\mathbf{a}}(x)-\mathbf{R}_{\mathbf{a}'}(x)\rangle
 e^{-2\pi i\xi \langle\mathbf{t},\boldsymbol{\Psi}_{\theta}^{(\mathbf{a},\mathbf{a}')}(x)\rangle}\,\mathrm{d}x\right|^{2}
 \,\mathrm{d}\theta\\
 &\quad=4\pi^{2}\xi^{2}\int_{0}^{1}
 \left|\int_{I}\langle\mathbf{t},\mathbf{R}_{\mathbf{a}}(x)-\mathbf{R}_{\mathbf{a}'}(x)\rangle
 e^{-2\pi i\xi \langle\mathbf{t},\boldsymbol{\Psi}_{\theta}^{(\mathbf{a},\mathbf{a}')}(x)\rangle}\,\mathrm{d}x\right|^{2}
 \,\mathrm{d}\theta.
 \end{aligned}
\end{equation}
Noting that
\[
 \langle\mathbf{t},\mathbf{R}_{\mathbf{a}}(x)-\mathbf{R}_{\mathbf{a}'}(x)\rangle
 =\sum_{j=1}^{d}t_{j}(R_{p_{j},\mathbf{a}}(x)-R_{p_{j},\mathbf{a}'}(x))
 \quad(\mathbf{t}\in\mathbb {R}^{d},\ x\in I)
\]
and using Fubini's Theorem (\cite[Theorem~2.37(b)]{Folland99}), \eqref{eq:parameter-fourier-decay} with
\(h=t_{j}t_{l}\psi_{q}\in\mathscr{F}_{q}\), \(1\leq j,l\leq d\), and
\(\boldsymbol{\zeta}=\xi(\boldsymbol{\Psi}_{\theta}^{(\mathbf{a},\mathbf{a}')}(x)
-\boldsymbol{\Psi}_{\theta}^{(\mathbf{a},\mathbf{a}')}(y))\),
\eqref{eq:local-trans}, and \eqref{eq:uniform-parameter-kernel},
we obtain, for any \(\theta\in[0,1]\),
\begin{equation}\label{eq:theta-kernel-bound}
\begin{aligned}
 &\int_{\mathbb{R}^{d}}\psi_{q}(\mathbf{t})
 \left|\int_{I}\langle\mathbf{t},\mathbf{R}_{\mathbf{a}}(x)-\mathbf{R}_{\mathbf{a}'}(x)\rangle e^{-2\pi i\xi \langle\mathbf{t},\boldsymbol{\Psi}_{\theta}^{(\mathbf{a},\mathbf{a}')}(x)\rangle}\,\mathrm{d}x\right|^{2}\,\mathrm{d}\mathbf{t}\\
 &\quad=\int_{\mathbb {R}^{d}}\psi_{q}(\mathbf{t})
 \left(\int_{I}\langle\mathbf{t},\mathbf{R}_{\mathbf{a}}(x)-\mathbf{R}_{\mathbf{a}'}(x)\rangle
 e^{-2\pi i\xi \langle\mathbf{t},\boldsymbol{\Psi}_{\theta}^{(\mathbf{a},\mathbf{a}')}(x)\rangle}\,\mathrm{d}x\right)\\*
 &\qquad\quad\times\left(\int_{I}\langle\mathbf{t},\mathbf{R}_{\mathbf{a}}(y)-\mathbf{R}_{\mathbf{a}'}(y)\rangle
 e^{2\pi i\xi \langle\mathbf{t},\boldsymbol{\Psi}_{\theta}^{(\mathbf{a},\mathbf{a}')}(y)\rangle}\,\mathrm{d}y\right)
 \,\mathrm{d}\mathbf{t}\\
 &\quad=\int_{\mathbb {R}^{d}}\psi_{q}(\mathbf{t})\int_{I}\int_{I}
 \sum_{j,l=1}^{d} t_{j}t_{l}(R_{p_{j},\mathbf{a}}(x)-R_{p_{j},\mathbf{a}'}(x))(R_{p_{l},\mathbf{a}}(y)-R_{p_{l},\mathbf{a}'}(y))\\*
 &\qquad\quad\times e^{-2\pi i\xi \langle\mathbf{t},\boldsymbol{\Psi}_{\theta}^{(\mathbf{a},\mathbf{a}')}(x)-\boldsymbol{\Psi}_{\theta}^{(\mathbf{a},\mathbf{a}')}(y)\rangle}
 \,\mathrm{d}x\,\mathrm{d}y\,\mathrm{d}\mathbf{t}\\
 &\quad=\int_{I}\int_{I}\sum_{j,l=1}^{d}
 (R_{p_{j},\mathbf{a}}(x)-R_{p_{j},\mathbf{a}'}(x))(R_{p_{l},\mathbf{a}}(y)-R_{p_{l},\mathbf{a}'}(y))\\*
 &\qquad\quad\times\left(\int_{\mathbb{R}^{d}}\psi_{q}(\mathbf{t})t_{j}t_{l}
 e^{-2\pi i\xi \langle\mathbf{t},\boldsymbol{\Psi}_{\theta}^{(\mathbf{a},\mathbf{a}')}(x)-\boldsymbol{\Psi}_{\theta}^{(\mathbf{a},\mathbf{a}')}(y)\rangle}\,\mathrm{d}\mathbf{t}\right)
 \,\mathrm{d}x\,\mathrm{d}y\\
 &\quad\leq\int_{I}\int_{I}\sum_{j,l=1}^{d}
 |R_{p_{j},\mathbf{a}}(x)-R_{p_{j},\mathbf{a}'}(x)|\cdot|R_{p_{l},\mathbf{a}}(y)-R_{p_{l},\mathbf{a}'}(y)|\\*
 &\qquad\quad\times C_{q}(1+|\xi|\cdot\lVert \boldsymbol{\Psi}_{\theta}^{(\mathbf{a},\mathbf{a}')}(x)-\boldsymbol{\Psi}_{\theta}^{(\mathbf{a},\mathbf{a}')}(y)\rVert_{2})^{-N_{0}}\,\mathrm{d}x\,\mathrm{d}y\quad\text{(by \eqref{eq:parameter-fourier-decay})}\\
 &\quad\leq\int_{I}\int_{I}d^{2} C_{q}\max\left\{1,\frac{2}{c}\right\}^{N_{0}}\lVert \mathbf{R}_{\mathbf{a}}-\mathbf{R}_{\mathbf{a}'}\rVert_{u}^{2}\\*
 &\qquad\quad\times(1+|\xi|\cdot|x-y|^{-\log_{b}\lambda})^{-N_{0}}\,\mathrm{d}x\,\mathrm{d}y\quad\text{(by \eqref{eq:local-trans} and \eqref{eq:kernel-comparison})}\\
 &\quad\leq d^{2}D_{q}\lVert \mathbf{R}_{\mathbf{a}}-\mathbf{R}_{\mathbf{a}'}\rVert_{u}^{2}(1+|\xi|)^{1/(\log_{b}\lambda)}\quad\text{(by \eqref{eq:uniform-parameter-kernel})}.
\end{aligned}
\end{equation}
By Fubini's Theorem (\cite[Theorem~2.37~(b)]{Folland99}), after multiplying \eqref{eq:fourier-difference-cs}
by \(\psi_{q}(\mathbf{t})\geq0\) and integrating over \(\mathbf{t}\in\mathbb {R}^{d}\),
\begin{align*}
 &\int_{\mathbb {R}^{d}}\psi_{q}(\mathbf{t})
 |F(\xi;\mathbf{a},I,\mathbf{t})-F(\xi;\mathbf{a}',I,\mathbf{t})|^{2}\,\mathrm{d}\mathbf{t}\\
 &\quad\leq4\pi^{2}\xi^{2}\int_{\mathbb {R}^{d}}\psi_{q}(\mathbf{t})\int_{0}^{1}
 \left|\int_{I}\langle\mathbf{t},\mathbf{R}_{\mathbf{a}}(x)-\mathbf{R}_{\mathbf{a}'}(x)\rangle
 e^{-2\pi i\xi \langle\mathbf{t},\boldsymbol{\Psi}_{\theta}^{(\mathbf{a},\mathbf{a}')}(x)\rangle}\,\mathrm{d}x\right|^{2}
 \,\mathrm{d}\theta\,\mathrm{d}\mathbf{t}\\
 &\quad=4\pi^{2}\xi^{2}\int_{0}^{1}
 \left(\int_{\mathbb {R}^{d}}\psi_{q}(\mathbf{t})
 \left|\int_{I}\langle\mathbf{t},\mathbf{R}_{\mathbf{a}}(x)-\mathbf{R}_{\mathbf{a}'}(x)\rangle
 e^{-2\pi i\xi \langle\mathbf{t},\boldsymbol{\Psi}_{\theta}^{(\mathbf{a},\mathbf{a}')}(x)\rangle}\,\mathrm{d}x\right|^{2}
 \,\mathrm{d}\mathbf{t}\right)\,\mathrm{d}\theta\\
 &\quad\leq4\pi^{2}\xi^{2}\int_{0}^{1}
 d^{2}D_{q}\lVert \mathbf{R}_{\mathbf{a}}-\mathbf{R}_{\mathbf{a}'}\rVert_{u}^{2}
 (1+|\xi|)^{1/(\log_{b}\lambda)}\,\mathrm{d}\theta
 \quad\text{(by \eqref{eq:theta-kernel-bound})}\\
 &\quad=4\pi^{2}d^{2}D_{q}\lVert \mathbf{R}_{\mathbf{a}}-\mathbf{R}_{\mathbf{a}'}\rVert_{u}^{2}
 \xi^{2}(1+|\xi|)^{1/(\log_{b}\lambda)}.
\end{align*}

\textbf{Step 4:} Since \(\lambda>b^{-1/4}\), we have
\(1+\frac{1}{2\log_{b}\lambda}<-1\), and hence
\[
 \int_{\mathbb{R}}(1+|\xi|)^{1+1/(2\log_{b}\lambda)}\,\mathrm{d}\xi
 =\frac{2}{-2-\frac{1}{2\log_{b}\lambda}}<\infty.
\]
This, together with Minkowski's Inequality for Integrals
(\cite[Theorem~6.19~(a)]{Folland99}) and the definition of $C^{\ast}$, implies that,
for any \(n\in\mathbb {Z}_{+}\),
\begin{equation}\label{eq:truncated-base-l1}
\begin{aligned}
 &\left(\int_{\mathbb {R}^{d}}\psi_{q}(\mathbf{t})
 \left(\int_{-n}^{n}|F(\xi;\mathbf{a},I,\mathbf{t})|\,\mathrm{d}\xi\right)^{2}
 \,\mathrm{d}\mathbf{t}\right)^{1/2}\\
 &\quad=\left(\int_{\mathbb {R}^{d}}
 \left(\int_{-n}^{n}\sqrt{\psi_{q}(\mathbf{t})}\,|F(\xi;\mathbf{a},I,\mathbf{t})|\,\mathrm{d}\xi\right)^{2}
 \,\mathrm{d}\mathbf{t}\right)^{1/2}\\
 &\quad\leq\int_{-n}^{n}
 \left(\int_{\mathbb {R}^{d}}
 \left(\sqrt{\psi_{q}(\mathbf{t})}\,|F(\xi;\mathbf{a},I,\mathbf{t})|\right)^{2}
 \,\mathrm{d}\mathbf{t}\right)^{1/2}\,\mathrm{d}\xi\\
 &\quad=\int_{-n}^{n}
 \left(\int_{\mathbb {R}^{d}}\psi_{q}(\mathbf{t})|F(\xi;\mathbf{a},I,\mathbf{t})|^{2}\,\mathrm{d}\mathbf{t}\right)^{1/2}
 \,\mathrm{d}\xi\\
 &\quad\leq\int_{-n}^{n}\sqrt{D_{q}}
 (1+|\xi|)^{1/(2\log_{b}\lambda)}\,\mathrm{d}\xi
 \quad\text{(by \eqref{eq:kernel-bound})}\\
 &\quad\leq\sqrt{D_{q}}\int_{\mathbb {R}}
 (1+|\xi|)^{1+1/(2\log_{b}\lambda)}\,\mathrm{d}\xi\\
 &\quad=\frac{\sqrt{C^{\ast}}}{2\pi d}\leq\sqrt{C^{\ast}},
\end{aligned}
\end{equation}
and
\begin{equation}\label{eq:truncated-increment-l1}
\begin{aligned}
 &\left(\int_{\mathbb {R}^{d}}\psi_{q}(\mathbf{t})
 \left(\int_{-n}^{n}|F(\xi;\mathbf{a},I,\mathbf{t})-F(\xi;\mathbf{a}',I,\mathbf{t})|\,\mathrm{d}\xi\right)^{2}
 \,\mathrm{d}\mathbf{t}\right)^{1/2}\\
 &\quad=\left(\int_{\mathbb {R}^{d}}
 \left(\int_{-n}^{n}\sqrt{\psi_{q}(\mathbf{t})}\,
 |F(\xi;\mathbf{a},I,\mathbf{t})-F(\xi;\mathbf{a}',I,\mathbf{t})|\,\mathrm{d}\xi\right)^{2}
 \,\mathrm{d}\mathbf{t}\right)^{1/2}\\
 &\quad\leq\int_{-n}^{n}
 \left(\int_{\mathbb {R}^{d}}
 \left(\sqrt{\psi_{q}(\mathbf{t})}\,|F(\xi;\mathbf{a},I,\mathbf{t})-F(\xi;\mathbf{a}',I,\mathbf{t})|\right)^{2}
 \,\mathrm{d}\mathbf{t}\right)^{1/2}\,\mathrm{d}\xi\\
 &\quad=\int_{-n}^{n}
 \left(\int_{\mathbb {R}^{d}}\psi_{q}(\mathbf{t})|F(\xi;\mathbf{a},I,\mathbf{t})-F(\xi;\mathbf{a}',I,\mathbf{t})|^{2}\,\mathrm{d}\mathbf{t}
 \right)^{1/2}\,\mathrm{d}\xi\\
 &\quad\leq\int_{-n}^{n}2\pi d\sqrt{D_{q}}\lVert \mathbf{R}_{\mathbf{a}}-\mathbf{R}_{\mathbf{a}'}\rVert_{u}\cdot
 |\xi|(1+|\xi|)^{1/(2\log_{b}\lambda)}\,\mathrm{d}\xi
 \quad\text{(by \eqref{eq:difference-kernel})}\\
 &\quad\leq2\pi d\sqrt{D_{q}}\lVert \mathbf{R}_{\mathbf{a}}-\mathbf{R}_{\mathbf{a}'}\rVert_{u}
 \int_{\mathbb {R}}(1+|\xi|)^{1+1/(2\log_{b}\lambda)}\,\mathrm{d}\xi\\
 &\quad=\sqrt{C^{\ast}}\lVert \mathbf{R}_{\mathbf{a}}-\mathbf{R}_{\mathbf{a}'}\rVert_{u}.
\end{aligned}
\end{equation}
Since \(\psi_{q}\geq0\), for any \(\mathbf{t}\in\mathbb {R}^{d}\), we have, as \(n\to\infty\),
\[
 \psi_{q}(\mathbf{t})\left(\int_{-n}^{n}|F(\xi;\mathbf{a},I,\mathbf{t})|\,\mathrm{d}\xi\right)^{2}
 \nearrow\psi_{q}(\mathbf{t})\lVert F(\cdot;\mathbf{a},I,\mathbf{t})\rVert_{L^{1}(\mathbb {R})}^{2}
\]
and
\[
 \begin{aligned}
 &\psi_{q}(\mathbf{t})\left(\int_{-n}^{n}|F(\xi;\mathbf{a},I,\mathbf{t})-F(\xi;\mathbf{a}',I,\mathbf{t})|\,\mathrm{d}\xi\right)^{2}\\
 &\quad\nearrow\psi_{q}(\mathbf{t})\lVert F(\cdot;\mathbf{a},I,\mathbf{t})-F(\cdot;\mathbf{a}',I,\mathbf{t})\rVert_{L^{1}(\mathbb {R})}^{2}.
 \end{aligned}
\]
Applying the Monotone Convergence Theorem (\cite[Theorem~2.14]{Folland99})
to these nonnegative increasing sequences of integrable functions and
using \eqref{eq:truncated-base-l1} and
\eqref{eq:truncated-increment-l1} yields
\begin{align*}
 &\int_{\mathbb {R}^{d}}\psi_{q}(\mathbf{t})
 \lVert F(\cdot;\mathbf{a},I,\mathbf{t})\rVert_{L^{1}(\mathbb {R})}^{2}\,\mathrm{d}\mathbf{t}\\
 &\quad=\lim_{n\to\infty}\int_{\mathbb {R}^{d}}\psi_{q}(\mathbf{t})
 \left(\int_{-n}^{n}|F(\xi;\mathbf{a},I,\mathbf{t})|\,\mathrm{d}\xi\right)^{2}
 \,\mathrm{d}\mathbf{t}\leq C^{\ast},
\end{align*}
and
\begin{align*}
 &\int_{\mathbb {R}^{d}}\psi_{q}(\mathbf{t})
 \lVert F(\cdot;\mathbf{a},I,\mathbf{t})-F(\cdot;\mathbf{a}',I,\mathbf{t})\rVert_{L^{1}(\mathbb {R})}^{2}\,\mathrm{d}\mathbf{t}\\
 &\quad=\lim_{n\to\infty}\int_{\mathbb {R}^{d}}\psi_{q}(\mathbf{t})
 \left(\int_{-n}^{n}|F(\xi;\mathbf{a},I,\mathbf{t})-F(\xi;\mathbf{a}',I,\mathbf{t})|\,\mathrm{d}\xi\right)^{2}
 \,\mathrm{d}\mathbf{t}\\
 &\quad \leq C^{\ast}\lVert \mathbf{R}_{\mathbf{a}}-\mathbf{R}_{\mathbf{a}'}\rVert_{u}^{2}.\qedhere
\end{align*}
\end{proof}

\begin{mainclaim}\label{claim:uniform-fourier}
For any \(I\in\{I_{1},\ldots,I_{\ell_{0}}\}\) and any \(q\in\mathbb{Z}_{+}\),
there exist \(\mathscr{N}_{I,q}\subseteq B(\mathbf{0},q)\) with
\(\mathcal{L}^{d}(\mathscr{N}_{I,q})=0\) and a function
\(
 M_{I,q}:B(\mathbf{0},q)\setminus \mathscr{N}_{I,q}\rightarrow(0,\infty)
\)
such that, for any \(\mathbf{t}\in B(\mathbf{0},q)\setminus \mathscr{N}_{I,q}\),
\begin{equation}\label{eq:uniform-fourier-l1}
 \sup_{\mathbf{a}\in\Sigma(b)}\int_{\mathbb{R}}|F(\xi;\mathbf{a},I,\mathbf{t})|\,\mathrm{d}\xi
 \leq M_{I,q}(\mathbf{t})<\infty.
\end{equation}
\end{mainclaim}
\begin{proof}[Proof of Claim~\ref{claim:uniform-fourier}]
Fix any \(I\in\{I_{1},\ldots,I_{\ell_{0}}\}\) and any \(q\in\mathbb {Z}_{+}\).
For any finite word \(w\) over \(\{0,\ldots,b-1\}\), write \(|w|\) for its length and
\(w0^{\infty}\) for the sequence obtained by appending zeros to \(w\).
For the empty word \(w\), we have \(w0^{\infty}=0^{\infty}=(0,0,\ldots)\).
For any nonempty word \(w\), the sequences
\(w0^{\infty}\) and \(w_{1}\cdots w_{|w|-1}0^{\infty}\) have the same first
\(|w|-1\) symbols. By \eqref{eq:vector-tail} and
\eqref{eq:increment-average},
\begin{equation}\label{eq:word-increment-bound}
 \begin{aligned}
 &\int_{\mathbb {R}^{d}}\psi_{q}(\mathbf{t})
 \left(\int_{\mathbb {R}}|F(\xi;w0^{\infty},I,\mathbf{t})
 -F(\xi;w_{1}\cdots w_{|w|-1}0^{\infty},I,\mathbf{t})|\,\mathrm{d}\xi\right)^{2}
 \,\mathrm{d}\mathbf{t}
 \\
 &\quad\leq C^{\ast} K_{0}^{2}(b\lambda)^{-2|w|}.
 \end{aligned}
\end{equation}
For any \(\mathbf{a}\in\Sigma(b)\), by \eqref{eq:interval-fourier-transform}
and the inequality
\(|e^{ix}-e^{iy}|\leq|x-y|\)
(\(x,y\in\mathbb {R}\)), we obtain
\[
\begin{aligned}
 &|F(\xi';\mathbf{a},I,\mathbf{t}')-F(\xi;\mathbf{a},I,\mathbf{t})|\\
 &\quad\leq\int_{I}
 \left|e^{-2\pi i\xi'\langle\mathbf{t}',\boldsymbol{\Psi}_{\mathbf{a}}(x)\rangle}-e^{-2\pi i\xi \langle\mathbf{t},\boldsymbol{\Psi}_{\mathbf{a}}(x)\rangle}\right|
 \,\mathrm{d}x\\
 &\quad\leq2\pi\int_{I}| \langle\xi'\mathbf{t}'-\xi \mathbf{t},\boldsymbol{\Psi}_{\mathbf{a}}(x)\rangle|\,\mathrm{d}x\\
 &\quad\leq2\pi\int_{I}\lVert\xi'\mathbf{t}'-\xi\mathbf{t}\rVert_{2}\cdot\lVert\boldsymbol{\Psi}_{\mathbf{a}}(x)\rVert_{2}\,\mathrm{d}x
 \enspace\text{\small(by the Cauchy--Schwarz inequality)}\\
 &\quad\leq2\pi|I|\cdot\lVert\boldsymbol{\Psi}_{\mathbf{a}}\rVert_{u}\cdot\lVert \xi'\mathbf{t}'-\xi \mathbf{t}\rVert_{2}\\
 &\quad\leq2\pi\lVert\boldsymbol{\Psi}_{\mathbf{a}}
 \rVert_{u}\cdot\lVert \xi'\mathbf{t}'-\xi \mathbf{t}\rVert_{2}
 \rightarrow0\quad((\mathbf{t}',\xi')\to(\mathbf{t},\xi))
 \quad\text{(by \(|I|\leq1\))},
\end{aligned}
\]
implying that \((\mathbf{t},\xi)\mapsto F(\xi;\mathbf{a},I,\mathbf{t})\) is continuous.

For any \(\mathbf{t}\in\mathbb {R}^{d}\), define
\[
\left\{\begin{aligned}
 V_{0}(\mathbf{t})&=\int_{\mathbb {R}}|F(\xi;0^{\infty},I,\mathbf{t})|\,\mathrm{d}\xi,\\
  V_{m}(\mathbf{t})&=\max_{w\in\{0,\ldots,b-1\}^{m}}
       \int_{\mathbb {R}}\left|\begin{aligned}&F(\xi;w0^{\infty},I,\mathbf{t})\\
       &-F(\xi;w_{1}{\cdots} w_{|w|-1}0^{\infty},I,\mathbf{t})\end{aligned}\right|\,\mathrm{d}\xi
 \quad (m\in\mathbb {Z}_{+}).
\end{aligned}\right.
\]
For any nonempty word \(w\), the functions
\((\mathbf{t},\xi)\mapsto |F(\xi;0^{\infty},I,\mathbf{t})|\) and
\((\mathbf{t},\xi)\mapsto
 |F(\xi;w0^{\infty},I,\mathbf{t})\allowbreak-F(\xi;w_{1}\cdots w_{|w|-1}0^{\infty},I,\mathbf{t})|\)
are nonnegative and continuous on \(\mathbb {R}^{d}\times\mathbb {R}\).
By Tonelli's Theorem (\cite[Theorem~2.37~(a)]{Folland99}) and the
measurability of finite maxima,
\(V_{0},V_{m}:\mathbb {R}^{d}\rightarrow[0,\infty]\) are Borel measurable.
By the definition of \(V_{m}\) and
\eqref{eq:word-increment-bound}, for any \(m\in\mathbb {Z}_{+}\),
\[
\begin{aligned}
 &\int_{\mathbb {R}^{d}}\psi_{q}(\mathbf{t})V_{m}(\mathbf{t})^{2}\,\mathrm{d}\mathbf{t}\\
 &\quad=\int_{\mathbb {R}^{d}}\psi_{q}(\mathbf{t})
 \max_{w\in\{0,\ldots,b-1\}^{m}}
 \left(\int_{\mathbb {R}}
 \left|\begin{aligned}&F(\xi;w0^{\infty},I,\mathbf{t})\\&-F(\xi;w_{1}{\cdots} w_{|w|-1}0^{\infty},I,\mathbf{t})\end{aligned}\right|
 \,\mathrm{d}\xi\right)^{2}
 \,\mathrm{d}\mathbf{t}\\
 &\quad\leq\sum_{w\in\{0,\ldots,b-1\}^{m}}
 \int_{\mathbb{R}^{d}}\psi_{q}(\mathbf{t})
 \left(\int_{\mathbb {R}}
 \left|\begin{aligned}&F(\xi;w0^{\infty},I,\mathbf{t})\\&-F(\xi;w_{1}{\cdots} w_{|w|-1}0^{\infty},I,\mathbf{t})\end{aligned}\right|
 \,\mathrm{d}\xi\right)^{2}\,\mathrm{d}\mathbf{t}\\
 &\quad\leq\sum_{w\in\{0,\ldots,b-1\}^{m}}C^{\ast} K_{0}^{2}(b\lambda)^{-2m}
 =b^{m}C^{\ast} K_{0}^{2}(b\lambda)^{-2m},
\end{aligned}
\]
implying that
\begin{equation}\label{eq:tree-sum}
 \left(\int_{\mathbb {R}^{d}}\psi_{q}(\mathbf{t})V_{m}(\mathbf{t})^{2}\,\mathrm{d}\mathbf{t}\right)^{1/2}
 \leq \sqrt{C^{\ast}}K_{0}(\sqrt{b}\,\lambda)^{-m}.
\end{equation}

Let \(V(\mathbf{t})=V_{0}(\mathbf{t})+\sum_{m=1}^{\infty} V_{m}(\mathbf{t})\).
By the Monotone Convergence Theorem (\cite[Theorem~2.14]{Folland99}),
Minkowski's Inequality (\cite[Theorem~6.5]{Folland99}),
and \eqref{eq:tree-sum}, we obtain
\begin{equation}\label{eq:majorant-square-integrable}
\begin{aligned}
 &\left(\int_{\mathbb {R}^{d}}\psi_{q}(\mathbf{t})V(\mathbf{t})^{2}\,\mathrm{d}\mathbf{t}\right)^{1/2}
 =\lim_{M\to\infty}
       \left(\int_{\mathbb {R}^{d}}\psi_{q}(\mathbf{t})\left(V_{0}(\mathbf{t})+\sum_{m=1}^{M} V_{m}(\mathbf{t})\right)^{2}\,\mathrm{d}\mathbf{t}\right)^{1/2}\\
 &\;=\lim_{M\to\infty}
       \left(\int_{\mathbb {R}^{d}}
       \left(\sqrt{\psi_{q}(\mathbf{t})}V_{0}(\mathbf{t})
       +\sum_{m=1}^{M}\sqrt{\psi_{q}(\mathbf{t})}V_{m}(\mathbf{t})\right)^{2}
       \,\mathrm{d}\mathbf{t}\right)^{1/2}\\
 &\;\leq\lim_{M\to\infty}\left[
       \left(\int_{\mathbb {R}^{d}}
       \left(\sqrt{\psi_{q}(\mathbf{t})}V_{0}(\mathbf{t})\right)^{2}\,\mathrm{d}\mathbf{t}\right)^{1/2}
       +\sum_{m=1}^{M}
       \left(\int_{\mathbb {R}^{d}}
       \left(\sqrt{\psi_{q}(\mathbf{t})}V_{m}(\mathbf{t})\right)^{2}\,\mathrm{d}\mathbf{t}\right)^{1/2}
       \right]\\
 &\;=\lim_{M\to\infty}\left[
       \left(\int_{\mathbb {R}^{d}}\psi_{q}(\mathbf{t})V_{0}(\mathbf{t})^{2}\,\mathrm{d}\mathbf{t}\right)^{1/2}
       +\sum_{m=1}^{M}
       \left(\int_{\mathbb {R}^{d}}\psi_{q}(\mathbf{t})V_{m}(\mathbf{t})^{2}\,\mathrm{d}\mathbf{t}\right)^{1/2}
       \right]\\
 &\;\leq\left(\int_{\mathbb {R}^{d}}\psi_{q}(\mathbf{t})V_{0}(\mathbf{t})^{2}\,\mathrm{d}\mathbf{t}\right)^{1/2}
       +\sum_{m=1}^{\infty}\sqrt{C^{\ast}}K_{0}(\sqrt{b}\,\lambda)^{-m}\\
 &\;\;\leq\sqrt{C^{\ast}}+\frac{\sqrt{C^{\ast}}K_{0}}{\sqrt{b}\,\lambda-1}<\infty
 \quad\text{(by \eqref{eq:base-average} and \(\sqrt{b}\,\lambda>1\))}.
\end{aligned}
\end{equation}

Let
\(
 \mathscr{N}_{I,q}=\{\mathbf{t}\in B(\mathbf{0},q):V(\mathbf{t})=\infty\}.
\)
Since \(\psi_{q}=1\) on \(B(\mathbf{0},q)\),
\eqref{eq:majorant-square-integrable} implies that
\(\mathcal{L}^{d}(\mathscr{N}_{I,q})=0\).
For any finite word \(w\) and any \(\mathbf{t}\in B(\mathbf{0},q)\setminus \mathscr{N}_{I,q}\),
noting that, for any \(\xi\in\mathbb {R}\),
\[
\begin{aligned}
F(\xi;w0^{\infty},I,\mathbf{t})
 &=F(\xi;0^{\infty},I,\mathbf{t})\\
 &\quad+\sum_{r=1}^{|w|}\left(F(\xi;w_{1}\cdots w_{r}0^{\infty},I,\mathbf{t})
                  -F(\xi;w_{1}\cdots w_{r-1}0^{\infty},I,\mathbf{t})\right),
\end{aligned}
\]
we obtain, by the triangle inequality and the definitions of
\(V_{0},\ldots,V_{|w|}\),
\begin{equation}\label{eq:finite-word-integral-bound}
\begin{aligned}
 &\int_{\mathbb {R}}|F(\xi;w0^{\infty},I,\mathbf{t})|\,\mathrm{d}\xi\\
 &\quad\leq\int_{\mathbb {R}}|F(\xi;0^{\infty},I,\mathbf{t})|\,\mathrm{d}\xi\\
 &\qquad\quad+\sum_{r=1}^{|w|}\int_{\mathbb {R}}
 |F(\xi;w_{1}\cdots w_{r}0^{\infty},I,\mathbf{t})
 -F(\xi;w_{1}\cdots w_{r-1}0^{\infty},I,\mathbf{t})|\,\mathrm{d}\xi\\
 &\quad\leq V_{0}(\mathbf{t})+\sum_{r=1}^{|w|}V_{r}(\mathbf{t})\leq V(\mathbf{t}).
\end{aligned}
\end{equation}
By \eqref{eq:interval-fourier-transform}, the definition of \(\boldsymbol{\Psi}_{\mathbf{a}}\),
and the inequality \(|e^{ix}-e^{iy}|\leq|x-y|\) (\(x, y\in\mathbb {R}\)),
we obtain,
for any \(\mathbf{a}\in\Sigma(b)\), any \(\xi\in\mathbb {R}\), and any \(m\in\mathbb {Z}_{+}\),
\begin{align*}
 &|F(\xi;a_{1}\cdots a_{m}0^{\infty},I,\mathbf{t})-F(\xi;\mathbf{a},I,\mathbf{t})|\\
 &\quad=\left|\int_{I}
 \left(e^{-2\pi i\xi \langle\mathbf{t},\boldsymbol{\Psi}_{a_{1}\cdots a_{m}0^{\infty}}(x)\rangle}
       -e^{-2\pi i\xi \langle\mathbf{t},\boldsymbol{\Psi}_{\mathbf{a}}(x)\rangle}\right)\,\mathrm{d}x\right|\\
 &\quad\leq\int_{I}
 \left|e^{-2\pi i\xi \langle\mathbf{t},\boldsymbol{\Psi}_{a_{1}\cdots a_{m}0^{\infty}}(x)\rangle}
       -e^{-2\pi i\xi \langle\mathbf{t},\boldsymbol{\Psi}_{\mathbf{a}}(x)\rangle}\right|\,\mathrm{d}x\\
 &\quad\leq2\pi|\xi|\int_{I}
       \left|\langle\mathbf{t},\boldsymbol{\Psi}_{a_{1}\cdots a_{m}0^{\infty}}(x)-\boldsymbol{\Psi}_{\mathbf{a}}(x)\rangle\right|
       \,\mathrm{d}x\\
 &\quad=2\pi|\xi|\int_{I}
       \left|\langle\mathbf{t},\mathbf{R}_{a_{1}\cdots a_{m}0^{\infty}}(x)-\mathbf{R}_{\mathbf{a}}(x)\rangle\right|
       \,\mathrm{d}x\\
 &\quad\leq2\pi|\xi|\int_{I}\lVert \mathbf{t}\rVert_{2}\cdot
       \lVert \mathbf{R}_{a_{1}\cdots a_{m}0^{\infty}}(x)-\mathbf{R}_{\mathbf{a}}(x)\rVert_{2}\,\mathrm{d}x
 \enspace\text{\small(by the Cauchy--Schwarz inequality)}\\
 &\quad\leq2\pi|\xi|\cdot \lVert \mathbf{t}\rVert_{2}\cdot |I|\cdot \lVert \mathbf{R}_{a_{1}\cdots a_{m}0^{\infty}}-\mathbf{R}_{\mathbf{a}}\rVert_{u}\\
 &\quad\leq2\pi|\xi|\cdot \lVert \mathbf{t}\rVert_{2}\cdot\lVert \mathbf{R}_{a_{1}\cdots a_{m}0^{\infty}}-\mathbf{R}_{\mathbf{a}}\rVert_{u}
 \quad\text{(by \(|I|\leq1\))}\\
 &\quad\leq2\pi|\xi|\cdot\lVert \mathbf{t}\rVert_{2}K_{0}(b\lambda)^{-(m+1)}
 \rightarrow0\quad(m\to\infty)
 \quad\text{(by \eqref{eq:vector-tail})}.
\end{align*}
Fatou's Lemma (\cite[Lemma~2.18]{Folland99}) therefore gives
\begin{align*}
 \int_{\mathbb {R}}|F(\xi;\mathbf{a},I,\mathbf{t})|\,\mathrm{d}\xi
 &=\int_{\mathbb{R}}\lim_{m\to\infty}
 |F(\xi;a_{1}\cdots a_{m}0^{\infty},I,\mathbf{t})|\,\mathrm{d}\xi\\
 &\leq\liminf_{m\to\infty}
 \int_{\mathbb {R}}|F(\xi;a_{1}\cdots a_{m}0^{\infty},I,\mathbf{t})|\,\mathrm{d}\xi\\
 &\leq V(\mathbf{t})\quad\text{(by \eqref{eq:finite-word-integral-bound})}.
\end{align*}
This proves \eqref{eq:uniform-fourier-l1} with \(M_{I,q}(\mathbf{t})=V(\mathbf{t})\).
\end{proof}
For any \(I\in\{I_{1},\ldots,I_{\ell_{0}}\}\), any \(\mathbf{a}\in\Sigma(b)\),
and any \(\mathbf{t}\in\mathbb{R}^{d}\) such that
\(F(\cdot;\mathbf{a},I,\mathbf{t})\in L^{1}(\mathbb{R})\),
Lemma~\ref{lem:measure-fourier-inversion} and \eqref{eq:interval-fourier-transform} imply that the occupation measure
\((\langle\mathbf{t},\boldsymbol{\Psi}_{\mathbf{a}}\rangle)_{*}
(\mathcal{L}^{1}|_I)\) is absolutely continuous with respect to
\(\mathcal{L}^{1}\) and has the bounded continuous nonnegative density
\[
 H(y;\mathbf{a},I,\mathbf{t})
 =\int_{\mathbb{R}}e^{2\pi i\xi y}F(\xi;\mathbf{a},I,\mathbf{t})\,\mathrm{d}\xi
 \quad(y\in\mathbb{R}).
\]
In particular, by Claim~\ref{claim:uniform-fourier}, for any \(q\in\mathbb{Z}_{+}\) and any
\(\mathbf{t}\in B(\mathbf{0},q)\setminus\mathscr{N}_{I,q}\),
\begin{equation}\label{eq:interval-density-bound}
 \sup_{y\in\mathbb {R}}|H(y;\mathbf{a},I,\mathbf{t})|
 \leq\int_{\mathbb {R}}|F(\xi;\mathbf{a},I,\mathbf{t})|\,\mathrm{d}\xi
 \leq M_{I,q}(\mathbf{t})<\infty,
\end{equation}
and, for any Borel set \(E\subseteq\mathbb{R}\),
\begin{equation}\label{eq:interval-pushforward-density}
 (\langle\mathbf{t},\boldsymbol{\Psi}_{\mathbf{a}}\rangle)_{*}
 (\mathcal{L}^{1}|_I)(E)
 =\int_E H(y;\mathbf{a},I,\mathbf{t})\,\mathrm{d}y.
\end{equation}

\smallskip
 Let
\[
 \mathscr{N}=\bigcup_{q=1}^{\infty}\bigcup_{j=1}^{\ell_{0}}\mathscr{N}_{I_{j},q}.
\]
Then
\(
 \mathcal {L}^{d}(\mathscr {N})
 \leq\sum_{q=1}^{\infty}\sum_{j=1}^{\ell_{0}}
       \mathcal {L}^{d}(\mathscr {N}_{I_{j},q})=0.\)
Fix any \(\mathbf{t}\in\mathbb{R}^{d}\setminus\mathscr{N}\) and set
\(q(\mathbf{t})=\lfloor\lVert \mathbf{t}\rVert_{2}\rfloor+1\in\mathbb{Z}_{+}\).
Since \(q(\mathbf{t})>\lVert \mathbf{t}\rVert_{2}\) and \(\mathscr{N}_{I_{j},q(\mathbf{t})}\subseteq\mathscr{N}\), we have
\[
 \mathbf{t}\in B(\mathbf{0},q(\mathbf{t}))\setminus\mathscr{N}_{I_{j},q(\mathbf{t})}
 \quad(1\leq j\leq\ell_{0}).
\]
This, together with
\(\mathcal{L}^{1}|_{[0,1]}=\sum_{j=1}^{\ell_{0}}\mathcal{L}^{1}|_{I_{j}}\)
(by the decomposition of \([0,1]\) into \(I_{1},\ldots,I_{\ell_{0}}\)),
\eqref{eq:parameter-measure}, and \eqref{eq:interval-pushforward-density}, implies that,
for any \(\mathbf{a}\in\Sigma(b)\) and any Borel set \(E\subseteq\mathbb {R}\),
\[
 \nu_{\phi_{\mathbf{t}},\mathbf{a}}(E)
 =\sum_{j=1}^{\ell_{0}}(\langle\mathbf{t},\boldsymbol{\Psi}_{\mathbf{a}}\rangle)_{*}(\mathcal {L}^{1}|_{I_{j}})(E)
 =\int_{E}\sum_{j=1}^{\ell_{0}}H(y;\mathbf{a},I_{j},\mathbf{t})\,\mathrm{d}y,
\]
and thus \(\nu_{\phi_{\mathbf{t}},\mathbf{a}}\ll\mathcal{L}^{1}\) and
\[
 \frac{\mathrm{d}\nu_{\phi_{\mathbf{t}},\mathbf{a}}}{\mathrm{d}\mathcal{L}^{1}}(y)
 =\sum_{j=1}^{\ell_{0}}H(y;\mathbf{a},I_{j},\mathbf{t})
 \quad\text{for }\mathcal{L}^{1}\text{-a.e. }y\in\mathbb {R}.
\]
Therefore, by \eqref{eq:interval-density-bound},
\[
 \sup_{\mathbf{a}\in\Sigma(b)}
 {\displaystyle\operatorname*{ess\,sup}_{y\in\mathbb{R}}\left|\frac{\mathrm{d}\nu_{\phi_{\mathbf{t}},\mathbf{a}}}{\mathrm{d}\mathcal{L}^{1}}(y)\right|}
 \leq\sum_{j=1}^{\ell_{0}}M_{I_{j},q(\mathbf{t})}(\mathbf{t})=:M_{\mathbf{t}}<\infty,
\]
which proves \eqref{eq:uniform-density}.
This, together with Proposition~\ref{prop:criterion}~\textup{(ii)}, implies that
\begin{equation}\label{eq:unit-interval-critical-measure}
 \mathcal{H}^{2+\log_{b}\lambda}(\mathbf{G}_{\phi_{\mathbf{t}}}([0,1]))>0.
\end{equation}

For any nondegenerate bounded interval \(J\),
\[
 0<\mathcal{L}^{1}(J)=\sum_{k\in\mathbb{Z}}
             \mathcal{L}^{1}((J-k)\cap[0,1]).
\]
Thus there exists \(k_{0}\in\mathbb{Z}\) such that
\(
 \mathcal{L}^{1}((J-k_{0})\cap[0,1])>0.
\)
Set \(E=(J-k_{0})\cap[0,1]\).
With \(\mathbf{G}_{\phi_{\mathbf{t}}}\) and \(\mu_{\phi_{\mathbf{t}}}\) as in
Proposition~\ref{prop:criterion}, let
\(\mu_{\phi_{\mathbf{t}},E}=(\mathbf{G}_{\phi_{\mathbf{t}}})_{*}(\mathcal{L}^{1}|_{E})\).
By the definition of \(\mu_{\phi_{\mathbf{t}},E}\),
\begin{equation}\label{eq:restricted-graph-mass}
\mu_{\phi_{\mathbf{t}},E}(\mathbf{G}_{\phi_{\mathbf{t}}}(E))
=\mathcal{L}^{1}(\{x\in E:\mathbf{G}_{\phi_{\mathbf{t}}}(x)\in\mathbf{G}_{\phi_{\mathbf{t}}}(E)\})
=\mathcal{L}^{1}(E)>0,
\end{equation}
and, by the definition of $\mu_{\phi_{\mathbf{t}}}$,
$E\subseteq[0,1]$, and Proposition~\ref{prop:criterion}~\textup{(i)},
\begin{equation}\label{eq:restricted-graph-ball}
\begin{aligned}
 &\mu_{\phi_{\mathbf{t}},E}(B(\mathbf{z},r))
 =\mathcal{L}^{1}(\{x\in E:\mathbf{G}_{\phi_{\mathbf{t}}}(x)\in B(\mathbf{z},r)\})\\
 &\quad\leq\mathcal{L}^{1}(\{x\in[0,1]:\mathbf{G}_{\phi_{\mathbf{t}}}(x)\in B(\mathbf{z},r)\})\\
 &\quad=\mu_{\phi_{\mathbf{t}}}(B(\mathbf{z},r))
 \leq C_{\phi_{\mathbf{t}}} r^{2+\log_{b}\lambda}\quad(\mathbf{z}\in\mathbb{R}^{2},\ 0<r\leq1).
\end{aligned}
\end{equation}
Since \(b\) is an integer and \(\phi_{\mathbf{t}}\) is
\(\mathbb{Z}\)-periodic, \eqref{eq:general-series} shows that
\(W^{\phi_{\mathbf{t}}}_{\lambda,b}\) is \(\mathbb{Z}\)-periodic.
Thus, using \(E+k_{0}=J\cap[k_{0},k_{0}+1]\subseteq J\), we have
\begin{equation}\label{eq:restricted-graph-translation}
\begin{aligned}
 &(k_{0},0)+\mathbf{G}_{\phi_{\mathbf{t}}}(E)\\
 &\quad=\{(x+k_{0},W^{\phi_{\mathbf{t}}}_{\lambda,b}(x)):x\in E\}\\
 &\quad=\{(x+k_{0},W^{\phi_{\mathbf{t}}}_{\lambda,b}(x+k_{0})):x\in E\}\\
 &\quad=\mathbf{G}_{\phi_{\mathbf{t}}}(E+k_{0})\subseteq\mathbf{G}_{\phi_{\mathbf{t}}}(J).
\end{aligned}
\end{equation}
Fix any \(0<\delta\leq\frac{1}{2}\). For any countable $\delta$-cover \(\{U_{i}\}\)
of \(\mathbf{G}_{\phi_{\mathbf{t}}}(E)\), choose \(\mathbf{z}_{i}\in U_{i}\).
Then
\(U_{i}\subseteq B(\mathbf{z}_{i},2\operatorname{diam}U_{i})\)
and \(0<2\operatorname{diam}U_{i}\leq1.\)
By \eqref{eq:restricted-graph-mass} and \eqref{eq:restricted-graph-ball},
\[
\begin{aligned}
 0&<\mathcal{L}^{1}(E)
 =\mu_{\phi_{\mathbf{t}},E}(\mathbf{G}_{\phi_{\mathbf{t}}}(E))\\
 &\leq\mu_{\phi_{\mathbf{t}},E}\left(\bigcup_{i} B(\mathbf{z}_{i},2\operatorname{diam}U_{i})\right)\\
 &\leq\sum_{i}\mu_{\phi_{\mathbf{t}},E}(B(\mathbf{z}_{i},2\operatorname{diam}U_{i}))\\
 &\leq \sum_{i}C_{\phi_{\mathbf{t}}}(2\operatorname{diam}U_{i})^{2+\log_{b}\lambda}\\
 &=2^{2+\log_{b}\lambda}C_{\phi_{\mathbf{t}}}
       \sum_{i}(\operatorname{diam}U_{i})^{2+\log_{b}\lambda}.
\end{aligned}
\]
Taking the infimum over all such covers yields
\[
 \mathcal{H}^{2+\log_{b}\lambda}_{\delta}(\mathbf{G}_{\phi_{\mathbf{t}}}(E))
 \geq\frac{\mathcal{L}^{1}(E)}{2^{2+\log_{b}\lambda}C_{\phi_{\mathbf{t}}}}>0.
\]
Letting \(\delta\to0^{+}\) and using \eqref{eq:restricted-graph-translation},
we obtain
\begin{equation}\label{eq:interval-critical-positive}
\begin{aligned}
 &\mathcal{H}^{2+\log_{b}\lambda}(\mathbf{G}_{\phi_{\mathbf{t}}}(J))
 \geq\mathcal{H}^{2+\log_{b}\lambda}((k_{0},0)+\mathbf{G}_{\phi_{\mathbf{t}}}(E))\\
 &\quad =\mathcal{H}^{2+\log_{b}\lambda}(\mathbf{G}_{\phi_{\mathbf{t}}}(E))
 \geq\frac{\mathcal{L}^{1}(E)}{2^{2+\log_{b}\lambda}C_{\phi_{\mathbf{t}}}}>0.
\end{aligned}
\end{equation}

Since $J$ is bounded, it follows from Lemma~\ref{lem:holder} and \cite[Proposition~1]{PU89}~that
\begin{equation}\label{eq:interval-critical-finite}
 \mathcal{H}^{2+\log_{b}\lambda}(\mathbf{G}_{\phi_{\mathbf{t}}}(J))
 <\infty.
\end{equation}
By the definition of $\mathbf{G}_{\phi_{\mathbf{t}}}$ in Proposition~\ref{prop:criterion},
\[
 \mathbf{G}_{\phi_{\mathbf{t}}}(J)
 =\operatorname{graph}
 (W^{\phi_{\mathbf{t}}}_{\lambda,b}|_{J}).
\]
The bounds \eqref{eq:interval-critical-positive} and \eqref{eq:interval-critical-finite} therefore prove \eqref{eq:main}.
\end{proof}


\begin{thebibliography}{99}
\bibitem{ABK25}

R.~Anttila, B.~B\'ar\'any, and A.~K\"{a}enm\"{a}ki,
\emph{Level sets of prevalent H\"{o}lder functions},
Proc. Amer. Math. Soc. \textbf{153} (2025), no.~5, 2023--2035.

\par

\bibitem{BBR14}

K.~Bara\'nski, B.~B\'ar\'any, and J.~Romanowska,
\emph{On the dimension of the graph of the classical Weierstrass function},
Adv. Math. \textbf{265} (2014), 32--59.

\par

\bibitem{BHR19}

B.~B\'ar\'any, M.~Hochman, and A.~Rapaport,
\emph{Hausdorff dimension of planar self-affine sets and measures},
Invent. Math. \textbf{216} (2019), no.~3, 601--659.

\par

\bibitem{BSSS22}

B.~B\'ar\'any, K.~Simon, B.~Solomyak, and A.~\'Spiewak,
\emph{Typical absolute continuity for classes of dynamically defined measures},
Adv. Math. \textbf{399} (2022), 108258.

\par

\bibitem{BU37}
A.~S.~Besicovitch and H.~D.~Ursell,
\emph{Sets of fractional dimensions (V): On dimensional numbers of some continuous curves},
J. London Math. Soc. \textbf{12} (1937), no.~1, 18--25.

\bibitem{BP17}

C.~J.~Bishop and Y.~Peres,
\emph{Fractals in Probability and Analysis},
Cambridge Studies in Advanced Mathematics, vol.~162,
Cambridge University Press, Cambridge, 2017.

\par

\bibitem{BKM26}
Z.~Buczolich, A.~K\"{a}enm\"{a}ki, and B.~Maga,
\emph{Level sets of prevalent Weierstrass functions},
J. Lond. Math. Soc. (2) \textbf{114} (2026), no.~4, e70749.

\bibitem{Falconer85}
K.~J.~Falconer,
\emph{The Geometry of Fractal Sets},
Cambridge Tracts in Mathematics, vol.~85,
Cambridge University Press, Cambridge, 1985.

\bibitem{Fed69}
H.~Federer,
\emph{Geometric Measure Theory},
Die Grundlehren der mathematischen Wissenschaften, vol.~153,
Springer-Verlag, Berlin, 1969.

\bibitem{Folland99}
G.~B.~Folland,
\emph{Real Analysis: Modern Techniques and Their Applications},
2nd ed., Pure and Applied Mathematics,
John Wiley \& Sons, New York, 1999.

\bibitem{Hardy16}
G.~H.~Hardy,
\emph{Weierstrass's non-differentiable function},
Trans. Amer. Math. Soc. \textbf{17} (1916), no.~3, 301--325.

\par

\bibitem{Hochman14}
M. Hochman,
On self-similar sets with overlaps and inverse theorems for entropy,
\emph{Ann. of Math. (2)} \textbf{180} (2014), no.~2, 773--822.

\bibitem{Hunt98}
B.~R.~Hunt,
\emph{The Hausdorff dimension of graphs of Weierstrass functions},
Proc. Amer. Math. Soc. \textbf{126} (1998), no.~3, 791--800.

\bibitem{KMPY84}

J.~L.~Kaplan, J.~Mallet-Paret, and J.~A.~Yorke,
\emph{The Lyapunov dimension of a nowhere differentiable attracting torus},
Ergodic Theory Dynam. Systems \textbf{4} (1984), no.~2, 261--281.

\par

\bibitem{Kempton16}

T.~Kempton,
\emph{Sets of $\beta$-expansions and the Hausdorff measure of slices through fractals},
J. Eur. Math. Soc. \textbf{18} (2016), no.~2, 327--351.

\par

\bibitem{Kwapisz06}
J.~Kwapisz,
\emph{A dynamical proof of Pisot's theorem},
Canad. Math. Bull. \textbf{49} (2006), no.~1, 108--112.

\bibitem{Lalley16}
S.~Lalley,
\emph{Fourier Transforms},
lecture notes for Statistics 381: Measure-Theoretic Probability 1,
University of Chicago, 2016.

\bibitem{LPTX26}
J.~Li, W.~Pan, Y.~Tong, and D.~Xu,
\emph{Dimensions of surface repellers and attractors of non-linear planar IFSs},
preprint, 2026.
\href{https://arxiv.org/pdf/2608.30744v1}{arXiv:2608.30744v1}.

\bibitem{Mandelbrot77}
B.~B.~Mandelbrot,
\emph{Fractals: Form, Chance, and Dimension},
W.~H.~Freeman and Company, San Francisco, 1977.

\bibitem{Marcus18}

D.~A.~Marcus,
\emph{Number Fields},
2nd ed., Universitext, Springer, Cham, 2018.
\par

\bibitem{MW86}
R.~D.~Mauldin and S.~C.~Williams,
\emph{On the Hausdorff dimension of some graphs},
Trans. Amer. Math. Soc. \textbf{298} (1986), no.~2, 793--803.

\bibitem{Pisot38}
C.~Pisot,
\emph{La r\'{e}partition modulo 1 et les nombres alg\'{e}briques},
Ann. Scuola Norm. Sup. Pisa Cl. Sci. (2) \textbf{7} (1938),
no.~3--4, 205--248.

\bibitem{PU89}
F.~Przytycki and M.~Urba\'nski,
\emph{On the Hausdorff dimension of some fractal sets},
Studia Math. \textbf{93} (1989), no.~2, 155--186.

\bibitem{RS21}
H.~Ren and W.~Shen,
\emph{A Dichotomy for the Weierstrass-type functions},
Invent. Math. \textbf{226} (2021), no.~3, 1057--1100.

\bibitem{RS24}
H.~Ren and W.~Shen,
\emph{The high-dimensional Weierstrass functions},
preprint, 2024.
\href{https://arxiv.org/abs/2404.06778v1}{arXiv:2404.06778v1}.

\bibitem{Rudin76}
W.~Rudin,
\emph{Principles of Mathematical Analysis},
3rd ed., McGraw-Hill, New York, 1976.

\bibitem{Salem63}
R.~Salem,
\emph{Algebraic Numbers and Fourier Analysis},
Heath Mathematical Monographs,
D.~C.~Heath and Company, Boston, MA, 1963.

\bibitem{SZ24}
A.~Schied and Z.~Zhang,
\emph{Weierstrass bridges},
Trans. Amer. Math. Soc. \textbf{377} (2024), no.~4, 2947--2989.

\bibitem{Shen18}
W.~Shen,
\emph{Hausdorff dimension of the graphs of the classical Weierstrass functions},
Math. Z. \textbf{289} (2018), no.~1--2, 223--266.

\bibitem{SteinShakarchi03}
E.~M.~Stein and R.~Shakarchi,
\emph{Fourier Analysis: An Introduction},
Princeton Lectures in Analysis, vol.~1,
Princeton University Press, Princeton, NJ, 2003.

\bibitem{TaoVu06}
T. Tao and V. H. Vu,
\emph{Additive Combinatorics},
Cambridge Studies in Advanced Mathematics, vol.~105,
Cambridge University Press, Cambridge, 2006.

\bibitem{Weierstrass1886}

K.~Weierstrass,
\emph{Abhandlungen aus der Functionenlehre},
Julius Springer, Berlin, 1886.
\par

\end{thebibliography}
\end{document}